\documentclass[pdflatex,sn-mathphys-num]{sn-jnl}
\usepackage[utf8]{inputenc}
\usepackage[english]{babel}
\usepackage[symbol]{footmisc}
\usepackage{amssymb,amsmath,amsthm,amsfonts,xcolor,enumerate,hyperref,comment,longtable,cleveref}

\usepackage{times}

\usepackage{pdflscape}
\usepackage{ulem}
\usepackage[mathcal]{euscript}
\usepackage{caption}
\usepackage{booktabs}
\usepackage{tikz}
\newcommand{\Der}{\mathrm{Der}}
\newcommand{\LocDer}{\mathrm{LocDer}}
\usepackage{array}
\usepackage{hyperref}
\usepackage{cancel}
\usepackage{stmaryrd}

\usetikzlibrary{arrows}

\newcommand{\Z}{{\mathbb Z}}

\newcommand{\CC}{\mathbb{C}}

\theoremstyle{plain}
\newtheorem{Th}{Theorem}
\newtheorem{Lem}[Th]{Lemma}
\newtheorem{defn}[Th]{Definition}
\newtheorem{Remark}[Th]{Remark}
\newtheorem{Proposition}[Th]{Proposition}

\newtheorem*{corollaryA}{Corollary}

\newenvironment{Proof}[1][Proof.]{\begin{trivlist}
\item[\hskip \labelsep {\bfseries #1}]}{\flushright
$\Box$\end{trivlist}}

\usepackage{stmaryrd}
\usepackage{xcolor}

\DeclareMathOperator{\im}{Im}

 \newcommand{\ad}{\mathrm{ad}}
\begin{document}

\title[$n$-dimensional totally graded filiform Lie algebras]{Local and 2-local anti-derivations of totally graded filiform Lie algebras}

\author*[1]{\fnm{Mirzobek} \sur{Shodiev}}\email{mirzobekshodiyev7@gmail.com}

\author[2,3,4]{\fnm{Farkhodzhon} \sur{Arzikulov}}\email{arzikulovfn@gmail.com}

\equalcont{These authors contributed equally to this work.}

\affil[1]{\orgdiv{Mathematics}, \orgname{Bukhara State University}, \orgaddress{\street{Mirzo Iqbol street 11}, \city{Bukhara}, \postcode{160107}, \country{Uzbekistan}}}

\affil*[2]{\orgdiv{V.I. Romanovskiy Institute of Mathematics}, \orgname{Uzbekistan Academy of Sciences}, \orgaddress{\street{Olmazor district, University street 9}, \city{Tashkent}, \postcode{100174}, \country{Uzbekistan}}}

\affil[3]{\orgdiv{Mathematics}, \orgname{Andijan State University}, \orgaddress{\street{University 129}, \city{Andijan}, \postcode{170100}, \country{Uzbekistan}}}

\affil[4]{\orgdiv{Mathematics}, \orgname{Namangan State University}, \orgaddress{\street{Boburshox 161}, \city{Namangan}, \postcode{160107}, \country{Uzbekistan}}}

\abstract{This paper gives a complete algebraic description of anti-derivations, local anti-derivations, and $2$-local anti-derivations on all $n$-dimensional totally graded complex filiform Lie algebras of maximum length---namely, the six infinite sequences $\mathfrak{m}_0(n)$ ($n \ge 3$), $\mathfrak{m}_2(n)$ ($n \ge 5$), $W^+(n)$ ($n \ge 12$), $\mathfrak{m}_{0,1}(2k+1)$, $\mathfrak{m}_{0,2}(2k+2)$, $\mathfrak{m}_{0,3}(2k+3)$ ($k \ge 3$), and the five one-parameter families $\mathfrak{g}_{k,\alpha}$ ($k = 7, \dots, 11$) of Bernik's classification---as well as on solvable Lie algebras whose nilradical belongs to this class. For the nilpotent algebras we determine $\Der_{-1}(\mathfrak{g})$ explicitly in all dimensions, including the low-dimensional cases $\mathfrak{m}_0(3)$, $\mathfrak{m}_2(5)$, $\mathfrak{m}_2(6)$, $W^+(7\text{--}11)$, and the exceptional parameter values of $\mathfrak{g}_{k,\alpha}$: specifically, $\dim \Der_{-1}(\mathfrak{m}_0(3)) = 6$ and $\dim \Der_{-1}(\mathfrak{m}_0(n)) = 2n - 1$ ($n \ge 4$); $\dim \Der_{-1}(\mathfrak{m}_2(5)) = \dim \Der_{-1}(\mathfrak{m}_2(6)) = 8$ and $\dim \Der_{-1}(\mathfrak{m}_2(n)) = n + 1$ ($n \ge 7$); $\dim \Der_{-1}(W^+(n)) = 8$ ($n \ge 12$); $\dim \Der_{-1}(\mathfrak{m}_{0,1}(2k+1)) = 4k$; $\dim \Der_{-1}(\mathfrak{m}_{0,2}(2k+2)) = \dim \Der_{-1}(\mathfrak{m}_{0,3}(2k+3)) = 2k + 3$; and $\dim \Der_{-1}(\mathfrak{g}_{k,\alpha}) = 8$ for generic $\alpha$, while at exceptional parameter values (such as $\alpha \in \{-1,-2\}$, $k=10$ with $\alpha=-9/2$, and $k=11$ with $\alpha=3$, among other roots of the rank equations) the dimension increases and explicit bases are given. Furthermore, we describe the anti-derivations of the solvable extensions $\mathfrak{s}_{n,1}^1(\alpha)$, $\mathfrak{s}_{n,1}^2$, $\mathfrak{s}_{n,1}^3$, $\mathfrak{s}_{n,1}^4(\alpha_3, \dots, \alpha_{n-1})$, $\mathfrak{s}_{n,2}$ with nilradical $\mathfrak{m}_0(n)$ and the rank-$1$ solvable extensions $\mathfrak{s}(\mathfrak{g}) = \mathfrak{g} \rtimes \mathbb{C}h$, showing that $\dim \Der_{-1}(\mathfrak{s}(\mathfrak{g})) = 3$ for generic parameters while additional anti-derivations appear at exceptional parameter values (such as $\mathfrak{s}(\mathfrak{g}_{7,22/5})$). We then characterize $\LocDer_{-1}$ by explicit matrix forms, showing that every nilpotent algebra and every codimension-$1$ solvable extension (outside exceptional parameter values) admits proper local anti-derivations, whereas $\LocDer_{-1}(\mathfrak{s}_{n,2}) = \Der_{-1}(\mathfrak{s}_{n,2})$. Moreover, we prove that $(\LocDer_{-1}(\mathfrak{g}), [\cdot,\cdot])$ is a finite-dimensional Lie algebra in every case, and we determine when the external $\mathbb{Z}_2$-graded sum $\LocDer(\mathfrak{g}) \oplus_{\mathrm{ext}} \LocDer_{-1}(\mathfrak{g})$ forms a $\mathbb{Z}_2$-graded Lie algebra. Finally, we establish a dichotomy for $2$-local anti-derivations: every nilpotent totally graded filiform Lie algebra admits a homogeneous non-additive $2$-local anti-derivation, whereas every $2$-local anti-derivation on the solvable extensions $\mathfrak{s}_{n,1}^1(\alpha)$, $\mathfrak{s}_{n,1}^2$, $\mathfrak{s}_{n,1}^3$, $\mathfrak{s}_{n,1}^4$, $\mathfrak{s}_{n,2}$, and $\mathfrak{s}(\mathfrak{g})$ is an anti-derivation for generic $\alpha$ outside explicitly identified exceptional values.}



\maketitle

\section{Introduction}\label{sec1}
The theory of local and $2$-local mappings measures how much of the structure of an algebra is determined by its pointwise behaviour. Local derivations and local automorphisms were introduced independently by Kadison \cite{Kadison} and by Larson and Sourour \cite{Larson}, and $2$-local derivations and $2$-local automorphisms were introduced by \v{S}emrl \cite{Semrl}. The central problem for a given class of algebras is to decide whether every local (respectively $2$-local) derivation or automorphism is automatically a derivation (respectively an automorphism), or to construct examples of proper local and $2$-local maps. Kadison proved that every continuous local derivation of a von Neumann algebra into a dual Banach bimodule is a derivation, and Johnson \cite{Johnson} showed that local derivations of $C^{*}$-algebras are derivations. \v{S}emrl proved that every $2$-local automorphism (respectively $2$-local derivation) on the algebra $B(H)$ is an automorphism (respectively a derivation).

For non-associative algebras the systematic study of these notions was initiated by Ayupov and Kudaybergenov. In \cite{AyupovKudayb} they proved that every local derivation on a finite-dimensional semisimple Lie algebra over an algebraically closed field of characteristic zero is a derivation, and that finite-dimensional nilpotent Lie algebras of dimension greater than two admit local derivations which are not derivations. In \cite{AyupovKudaybRakhimov} it was proved that every $2$-local derivation on a semisimple Lie algebra is a derivation, and in \cite{AyupovKudayb2local} the analogous result was obtained for $2$-local automorphisms. Similar problems for simple Leibniz algebras were solved in \cite{AyupovKudaybOmirov}, for locally simple Lie algebras in \cite{AyupovKudaybYusupovLocSimple}, and for Witt type algebras in \cite{ChenZhao}.

A natural generalization of the notion of derivation is the notion of a $\delta$-derivation introduced by Filippov \cite{Filippov1,Filippov2}: a linear map $\varphi$ is a $\delta$-derivation if $\varphi([x,y])=\delta([\varphi(x),y]+[x,\varphi(y)])$. For $\delta=1$ one obtains ordinary derivations, and $(-1)$-derivations are called anti-derivations. Anti-derivations are exactly the reverse derivations studied by Herstein \cite{Herstein}: a linear map $\varphi$ is an anti-derivation if and only if
$$\varphi([x,y])=-[\varphi(x),y]-[x,\varphi(y)]\quad\text{for all }x,y.$$
Filippov proved that prime Lie algebras, as a rule, have no non-trivial $\delta$-derivations for $\delta\neq 1,-1,0,\frac12$; thus the values $\delta=1$, $\delta=-1$ and $\delta=\frac12$ are the exceptional ones. Local and $2$-local $\delta$-derivations were introduced by Khudoyberdiyev and Yusupov \cite{KhudoyberdiyevYusupov}, where local and $2$-local $\frac12$-derivations of solvable Lie algebras with filiform, Heisenberg and abelian nilradicals were described. Local and $2$-local anti-derivations of solvable Lie algebras with filiform, Heisenberg and abelian nilradicals were studied in \cite{AyupovAtajonovYusupov}; in particular it was shown that the maximal solvable extensions $W_n^{+}$ and $R_n^{+}$ of the Witt and the special filiform Lie algebra admit local anti-derivations which are not anti-derivations, whereas every $2$-local anti-derivation on them is an anti-derivation; a metabelian filiform Lie algebra admitting a $2$-local anti-derivation which is not an anti-derivation was also exhibited. Local and $2$-local anti-derivations of filiform associative algebras were described in \cite{AtajonovMadrakhimovYusupov}. We also mention the recent works \cite{ArzikulovShodievAut,ArzikulovShodievHalf} devoted to local and $2$-local automorphisms and $\frac12$-derivations of totally graded filiform Lie algebras.

The class of filiform Lie algebras of maximum length, i.e.\ $\mathbb{N}$-graded filiform Lie algebras with one-dimensional homogeneous components, was completely classified by Bernik \cite{Bernik} (revisiting and correcting earlier lists): every such algebra is isomorphic to one of six infinite sequences
$$\mathfrak{m}_0(n),\quad \mathfrak{m}_2(n),\quad W^{+}(n),\quad \mathfrak{m}_{0,1}(2k+1),\quad \mathfrak{m}_{0,2}(2k+2),\quad \mathfrak{m}_{0,3}(2k+3),$$
or to one of the five one-parameter families $\mathfrak{g}_{k,\alpha}$ ($k=7,\ldots,11$).

The aim of the present paper is to give, within a unified framework, a complete description of anti-derivations, local anti-derivations, and $2$-local anti-derivations for all eleven classes in Bernik's classification as well as for their solvable extensions. The paper is organized as follows. In Section~\ref{sec2} we recall the necessary definitions and the classification \cite{Bernik}. In Section~\ref{sec3} we determine explicitly the space $\Der_{-1}(\mathfrak{g})$ of all anti-derivations for each nilpotent algebra in the list---including the low-dimensional cases and exceptional parameter values of $\mathfrak{g}_{k,\alpha}$ (in particular, $\dim\Der_{-1}$ equals $2n-1$ for $\mathfrak{m}_0(n)$ ($n\ge 4$), $n+1$ for $\mathfrak{m}_2(n)$ ($n\ge 7$), $8$ for $W^{+}(n)$ ($n\ge 12$), $4k$ for $\mathfrak{m}_{0,1}(2k+1)$, $2k+3$ for $\mathfrak{m}_{0,2}(2k+2)$ and $\mathfrak{m}_{0,3}(2k+3)$, and $8$ for generic $\mathfrak{g}_{k,\alpha}$)---and for their solvable extensions $\mathfrak{s}_{n,1}^1(\alpha)$, $\mathfrak{s}_{n,1}^2$, $\mathfrak{s}_{n,1}^3$, $\mathfrak{s}_{n,1}^4$, $\mathfrak{s}_{n,2}$, and $\mathfrak{s}(\mathfrak{g})$. In Section~\ref{sec4} we describe $\LocDer_{-1}$ by explicit matrix forms, show that proper local anti-derivations exist on all nilpotent algebras and on codimension-$1$ solvable extensions (for generic parameters) while $\LocDer_{-1}(\mathfrak{s}_{n,2}) = \Der_{-1}(\mathfrak{s}_{n,2})$, and investigate the Lie algebra structure of $\LocDer_{-1}(\mathfrak{g})$ together with the external $\mathbb{Z}_2$-graded sum $\LocDer(\mathfrak{g}) \oplus_{\mathrm{ext}} \LocDer_{-1}(\mathfrak{g})$. Finally, in Section~\ref{sec5} we prove that every nilpotent totally graded filiform Lie algebra admits a homogeneous non-additive $2$-local anti-derivation, whereas every $2$-local anti-derivation on the solvable extensions is an anti-derivation for generic parameter values outside explicitly identified exceptional cases.
\section{Preliminaries}\label{sec2}

In this section we recall the definitions and preliminary results which will be used in the sequel. All algebras are considered over the field $\mathbb{C}$ of complex numbers, and all linear maps are $\mathbb{C}$-linear.

\begin{defn}
A vector space $\mathfrak{g}$ over $\mathbb{C}$ equipped with a bilinear bracket $[\cdot,\cdot]:\mathfrak{g}\times\mathfrak{g}\to\mathfrak{g}$ is called a Lie algebra if for all $x,y,z\in\mathfrak{g}$ the following identities hold:
$$[x,y]=-[y,x],\qquad [x,[y,z]]+[y,[z,x]]+[z,[x,y]]=0 \text{ (Jacobi identity)}.$$
\end{defn}

The lower central series of a Lie algebra $\mathfrak{g}$ is defined recursively by
$$\mathfrak{g}^{1}=\mathfrak{g},\qquad \mathfrak{g}^{k+1}=[\mathfrak{g}^{k},\mathfrak{g}],\quad k\geq 1.$$

\begin{defn}
An $n$-dimensional nilpotent Lie algebra $\mathfrak{g}$ is called filiform if its index of nilpotency is $n$ (i.e. $\mathfrak{g}^{n}=0$ but $\mathfrak{g}^{n-1}\neq 0$). A Lie algebra $\mathfrak{g}$ is said to be $\mathbb{Z}$-graded if $\mathfrak{g}=\bigoplus_{i\in\mathbb{Z}}V_i$ with $[V_i,V_j]\subseteq V_{i+j}$ for all $i,j$.
\end{defn}

\begin{defn}[\cite{Bernik}]
Let $\mathfrak{g}$ be an $n$-dimensional nilpotent Lie algebra. The algebra $\mathfrak{g}$ is called a totally graded filiform Lie algebra (or a filiform Lie algebra of maximum length) if the following two conditions hold:
\begin{enumerate}
    \item \textbf{Filiform Property:} Its nilpotency class is maximal, meaning that for the lower central series defined by $C^1\mathfrak{g} = \mathfrak{g}$ and $C^{i+1}\mathfrak{g} = [\mathfrak{g}, C^i\mathfrak{g}]$ for $i \ge 1$, the dimensions satisfy:
    \[ \dim C^i\mathfrak{g} = n - i \quad \text{for } 2 \le i \le n \]
    Consequently, $C^{n-1}\mathfrak{g} \neq \{0\}$ and $C^n\mathfrak{g} = \{0\}$.

    \item \textbf{Total Grading Property:} It admits an $\mathbb{N}$-grading as a direct sum of 1-dimensional homogeneous vector subspaces:
    \[ \mathfrak{g} = \mathfrak{g}_1 \oplus \mathfrak{g}_2 \oplus \dots \oplus \mathfrak{g}_n \]
    such that $[\mathfrak{g}_i, \mathfrak{g}_j] \subseteq \mathfrak{g}_{i+j}$ for all $i, j \in \{1, \dots, n\}$, where $\dim \mathfrak{g}_i = 1$ for each $1 \le i \le n$, and $\mathfrak{g}_i = \{0\}$ for all $i > n$.
\end{enumerate}

\end{defn}

The following classification theorem was proved by Bernik \cite{Bernik}.

\begin{Th}[\cite{Bernik}]\label{BernikTh}
Let $\mathfrak{g}=\bigoplus_{i=1}^{n}\mathfrak{g}_i$ be a totally graded filiform Lie algebra. Then $\mathfrak{g}$ is isomorphic to a Lie algebra from the following list:
\begin{enumerate}
\item filiform Lie algebras belonging to the six sequences $\mathfrak{m}_0(n)$, $\mathfrak{m}_2(n)$, $W^{+}(n)$, $\mathfrak{m}_{0,1}(2k+1)$, $\mathfrak{m}_{0,2}(2k+2)$, $\mathfrak{m}_{0,3}(2k+3)$, defined by the homogeneous basis $\{e_1,\ldots,e_n\}$ and the commutation relations given in Table~\eqref{tab:filiformn};
\item filiform Lie algebras of the five one-parameter families $\mathfrak{g}_{n,\alpha}$ of dimensions $n=7,\ldots,11$, defined by their homogeneous bases and commutation relations given in Table~\eqref{tab:filiform}.
\end{enumerate}
\end{Th}

\begin{table}[htbp]
\centering
\caption{The six infinite sequences of complex totally graded filiform Lie algebras}\label{tab:filiformn}
\renewcommand{\arraystretch}{1.35}
\footnotesize
\begin{tabular}{@{}lll@{}}
\toprule
\textbf{Algebra} & \textbf{Dimension} & \textbf{Non-zero commutation relations ($1 \le i < j \le n$)} \\
\midrule
$\mathfrak{m}_0(n)$ & $n \ge 3$ & $[e_1, e_i] = e_{i+1}$, \quad $2 \le i \le n-1$ \\
\addlinespace
$\mathfrak{m}_2(n)$ & $n \ge 5$ & $[e_1, e_i] = e_{i+1}$ ($2 \le i \le n-1$), \quad $[e_2, e_i] = e_{i+2}$ ($3 \le i \le n-2$) \\
\addlinespace
$W^+(n)$ & $n \ge 12$ & $[e_i, e_j] = (j - i)e_{i+j}$, \quad $1 \le i < j$, \ $i + j \le n$ \\
\addlinespace
$\mathfrak{m}_{0,1}(2k+1)$ & $n = 2k+1$, $k \ge 3$ & $[e_1, e_i] = e_{i+1}$ ($2 \le i \le 2k$), \quad $[e_l, e_{2k-l+1}] = (-1)^{l+1}e_{2k+1}$ ($2 \le l \le k$) \\
\addlinespace
$\mathfrak{m}_{0,2}(2k+2)$ & $n = 2k+2$, $k \ge 3$ & $[e_1, e_i] = e_{i+1}$ ($2 \le i \le 2k+1$), \quad $[e_l, e_{2k-l+1}] = (-1)^{l+1}e_{2k+1}$ ($2 \le l \le k$), \\
& & $[e_j, e_{2k-j+2}] = (-1)^{j+1}(k - j + 1)e_{2k+2}$ ($2 \le j \le k$) \\
\addlinespace
$\mathfrak{m}_{0,3}(2k+3)$ & $n = 2k+3$, $k \ge 3$ & $[e_1, e_i] = e_{i+1}$ ($2 \le i \le 2k+2$), \quad $[e_l, e_{2k-l+1}] = (-1)^{l+1}e_{2k+1}$ ($2 \le l \le k$), \\
& & $[e_j, e_{2k-j+2}] = (-1)^{j+1}(k - j + 1)e_{2k+2}$ ($2 \le j \le k$), \\
& & $[e_m, e_{2k-m+3}] = (-1)^m\frac{(m-2)(2k-m+1)}{2}e_{2k+3}$ ($3 \le m \le k+1$) \\
\bottomrule
\end{tabular}
\end{table}

\begin{table}[htbp]
\centering
\caption{The five exceptional one-parameter families $\mathfrak{g}_{k,\alpha}$ ($k \in \{7, 8, 9, 10, 11\}$)}\label{tab:filiform}
\renewcommand{\arraystretch}{1.45}
\footnotesize
\begin{tabular}{@{}lll@{}}
\toprule
\textbf{Algebra} & \textbf{Conditions} & \textbf{Non-zero commutation relations ($[e_1, e_j] = e_{j+1}$ for $2 \le j \le k-1$)} \\
\midrule
$\mathfrak{g}_{7,\alpha}$ & $k = 7$, $\alpha \in \mathbb{C}$ & $[e_2, e_3] = (2 + \alpha)e_5$, \ $[e_2, e_4] = (2 + \alpha)e_6$, \ $[e_2, e_5] = (1 + \alpha)e_7$, \ $[e_3, e_4] = e_7$ \\
\addlinespace
$\mathfrak{g}_{8,\alpha}$ & $k = 8$, $\alpha \in \mathbb{C}$ & Relations of $\mathfrak{g}_{7,\alpha}$, and $[e_1, e_7] = e_8$, \ $[e_2, e_6] = \alpha e_8$, \ $[e_3, e_5] = e_8$ \\
\addlinespace
$\mathfrak{g}_{9,\alpha}$ & $k = 9$, $\alpha \neq -\frac{5}{2}$ & Relations of $\mathfrak{g}_{8,\alpha}$, and $[e_1, e_8] = e_9$, \ $[e_2, e_7] = \dfrac{2\alpha^2+3\alpha-2}{2\alpha+5}e_9$, \\
& & $[e_3, e_6] = \dfrac{2\alpha+2}{2\alpha+5}e_9$, \ $[e_4, e_5] = \dfrac{3}{2\alpha+5}e_9$ \\
\addlinespace
$\mathfrak{g}_{10,\alpha}$ & $k = 10$, $\alpha \neq -\frac{5}{2}$ & Relations of $\mathfrak{g}_{9,\alpha}$, and $[e_1, e_9] = e_{10}$, \ $[e_2, e_8] = \dfrac{2\alpha^2+\alpha-1}{2\alpha+5}e_{10}$, \\
& & $[e_3, e_7] = \dfrac{2\alpha-1}{2\alpha+5}e_{10}$, \ $[e_4, e_6] = \dfrac{3}{2\alpha+5}e_{10}$ \\
\addlinespace
$\mathfrak{g}_{11,\alpha}$ & $k = 11$, $\alpha \notin \{-\frac{5}{2}, -1, -3\}$ & Relations of $\mathfrak{g}_{10,\alpha}$, and $[e_1, e_{10}] = e_{11}$, \ $[e_2, e_9] = \dfrac{2\alpha^3+2\alpha^2+3}{2(\alpha^2+4\alpha+3)}e_{11}$, \\
& & $[e_3, e_8] = \dfrac{4\alpha^3+8\alpha^2-8\alpha-21}{2(\alpha^2+4\alpha+3)(2\alpha+5)}e_{11}$, \ $[e_4, e_7] = \dfrac{3(2\alpha^2+4\alpha+5)}{2(\alpha^2+4\alpha+3)(2\alpha+5)}e_{11}$, \\
& & $[e_5, e_6] = \dfrac{3(4\alpha+1)}{2(\alpha^2+4\alpha+3)(2\alpha+5)}e_{11}$ \\
\bottomrule
\end{tabular}
\end{table}

\newpage

\begin{Remark}
The algebras listed in Tables \eqref{tab:filiformn} and \eqref{tab:filiform} are pairwise non-isomorphic apart from the isomorphisms $\mathfrak{g}_{7,-2}\simeq\mathfrak{m}_{0,1}(7)$, $\mathfrak{g}_{8,-2}\simeq\mathfrak{m}_{0,2}(8)$ and $\mathfrak{g}_{9,-2}\simeq\mathfrak{m}_{0,3}(9)$, see \cite{Bernik}.
\end{Remark}

\begin{defn}[\cite{Filippov1}]
Let $\mathfrak{g}$ be a Lie algebra and let $\delta\in\mathbb{C}$ be fixed. A linear map $\varphi:\mathfrak{g}\to\mathfrak{g}$ is called a $\delta$-derivation if
$$\varphi([x,y])=\delta\big([\varphi(x),y]+[x,\varphi(y)]\big)\quad\text{for all }x,y\in\mathfrak{g}.$$
The case $\delta=1$ gives ordinary derivations; a $(-1)$-derivation is called an anti-derivation. The space of all $\delta$-derivations of $\mathfrak{g}$ is denoted by $\Der_{\delta}(\mathfrak{g})$.
\end{defn}

Anti-derivations are exactly the reverse derivations in the sense of Herstein \cite{Herstein}:
$$\varphi([x,y])=-[\varphi(x),y]-[x,\varphi(y)]\quad\text{for all }x,y\in\mathfrak{g}.$$
Note that the commutator of an anti-derivation and a derivation is an anti-derivation, while the commutator of two anti-derivations is a derivation. Consequently, the sum $\Der(\mathfrak{g})+\Der_{-1}(\mathfrak{g})\subseteq \mathrm{End}(\mathfrak{g})$ is a Lie subalgebra; however, in general $\Der(\mathfrak{g})\cap\Der_{-1}(\mathfrak{g}) = \{\varphi\in\mathrm{End}(\mathfrak{g}) : \varphi([\mathfrak{g},\mathfrak{g}])=0,\ \im\varphi \subseteq Z(\mathfrak{g})\}\neq\{0\}$ (for instance, on the filiform algebras considered below, any linear map sending $e_1$ or $e_2$ into the center $\mathbb{C}e_n$ and vanishing on the remaining basis elements lies in both $\Der(\mathfrak{g})$ and $\Der_{-1}(\mathfrak{g})$). Thus, to obtain a $\mathbb{Z}_2$-graded Lie algebra structure, one forms the external direct sum $\Der(\mathfrak{g})\oplus_{\mathrm{ext}}\Der_{-1}(\mathfrak{g})$ equipped with the Lie bracket
$$[(D_1,\varphi_1),(D_2,\varphi_2)] = \big([D_1,D_2]+[\varphi_1,\varphi_2],\; [D_1,\varphi_2]+[\varphi_1,D_2]\big),$$
for $D_1,D_2\in\Der(\mathfrak{g})$ and $\varphi_1,\varphi_2\in\Der_{-1}(\mathfrak{g})$.

\begin{defn}[\cite{KhudoyberdiyevYusupov}]
Let $\mathfrak{g}$ be a Lie algebra and let $\delta\in\mathbb{C}$ be fixed.
\begin{enumerate}
\item[(i)] A linear map $\Delta:\mathfrak{g}\to\mathfrak{g}$ is called a local $\delta$-derivation if for every $x\in\mathfrak{g}$ there exists a $\delta$-derivation $\varphi_x\in\Der_{\delta}(\mathfrak{g})$ (depending on $x$) such that $\Delta(x)=\varphi_x(x)$. The space of all local $\delta$-derivations of $\mathfrak{g}$ is denoted by $\LocDer_{\delta}(\mathfrak{g})$.
\item[(ii)] A map $\nabla:\mathfrak{g}\to\mathfrak{g}$ (not assumed to be linear) is called a $2$-local $\delta$-derivation if for every pair $x,y\in\mathfrak{g}$ there exists a $\delta$-derivation $\varphi_{x,y}\in\Der_{\delta}(\mathfrak{g})$ such that
$$\nabla(x)=\varphi_{x,y}(x),\qquad \nabla(y)=\varphi_{x,y}(y).$$
\end{enumerate}
In the present paper we consider the case $\delta=-1$, i.e. local and 2-local anti-derivations; we write $\Der_{-1}(\mathfrak{g})$ and $Loc\Der_{-1}(\mathfrak{g})$ for the corresponding spaces.
\end{defn}

Note that every $\delta$-derivation is a local and a 2-local $\delta$-derivation, and a 2-local $\delta$-derivation is homogeneous: $\nabla(\lambda x)=\lambda\nabla(x)$ for all $x\in\mathfrak{g}$, $\lambda\in\mathbb{C}$.

The following simple observation is the basis of all computations in Section~\eqref{sec3}.

\begin{Lem}\label{LemRec}
Let $\varphi:\mathfrak{g}\to\mathfrak{g}$ be a linear map, where $\mathfrak{g}$ is one of the algebras listed in Tables \eqref{tab:filiformn} and \eqref{tab:filiform}. Then $\varphi$ is an anti-derivation if and only if for all basis pairs
\begin{equation}\label{eq01}
\varphi([e_i,e_j])=-[\varphi(e_i),e_j]-[e_i,\varphi(e_j)],\qquad 1\leq i<j\leq n.
\end{equation}
\end{Lem}

\begin{Proof}
The necessity follows from the definition. Conversely, if $x=\sum\limits_i x_i e_i$ and $y=\sum\limits_j y_j e_j$, then by bilinearity and \eqref{eq01},
$$\varphi([x,y])=\sum\limits_{i,j}x_i y_j\varphi([e_i,e_j])=-\sum\limits_{i,j}x_i y_j\big([\varphi(e_i),e_j]+[e_i,\varphi(e_j)]\big)=-[\varphi(x),y]-[x,\varphi(y)].$$
\end{Proof}

\begin{Remark}\label{RemRec}
In all algebras of Tables~\ref{tab:filiformn} and \ref{tab:filiform} except $W^+(n)$, one has $[e_1,e_i]=e_{i+1}$ for $2\leq i\leq n-1$; therefore the relations \eqref{eq01} with $i=1$ give the recursion
\begin{equation}\label{eq02}
\varphi(e_{i+1})=-[\varphi(e_1),e_i]-[e_1,\varphi(e_i)],\qquad 2\leq i\leq n-1.
\end{equation}
For $W^+(n)$, one has $[e_1,e_i]=(i-1)e_{i+1}$ ($2\leq i\leq n-1$), so \eqref{eq01} with $i=1$ yields the scaled recursion
\[
\varphi(e_{i+1})=-\frac{1}{i-1}\big([\varphi(e_1),e_i]+[e_1,\varphi(e_i)]\big),\qquad 2\leq i\leq n-1
\]
(see Subsection~\ref{subsec:Wpn} for the explicit $W^+(n)$-recursion). In every case, $\varphi$ is completely determined by the two vectors
$$\varphi(e_1)=\sum\limits_{r=1}^{n}a_r e_r,\qquad \varphi(e_2)=\sum\limits_{r=1}^{n}b_r e_r,$$
and the remaining relations \eqref{eq01} (with $i\geq 2$) form a homogeneous linear system in the parameters $\{a_r,b_r\}$. The solution space of this system is exactly $\Der_{-1}(\mathfrak{g})$.
\end{Remark}

\section{Anti-derivations of totally graded filiform Lie algebras}\label{sec3}

In this section we determine explicitly the space of anti-derivations for each of the eleven algebras of Theorem \eqref{BernikTh}. Throughout, $\delta_{k,\mathrm{odd}}$ (respectively $\delta_{k,\mathrm{even}}$) denotes $1$ if $k$ is odd (respectively even) and $0$ otherwise.

\subsection{The algebra \texorpdfstring{$\mathfrak{m}_0(n)$}{m0(n)}}

\begin{Th}\label{Thmantider m_0n}
Any anti-derivation $\varphi$ of the algebra $\mathfrak{m}_0(n)$, $n\geq 3$, has the form

\begin{itemize}
  \item for $n=3:$
  $$\begin{cases}
\varphi(e_1) = a_1 e_1 + a_2 e_2 + a_3 e_3, \\
\varphi(e_2) = b_1 e_1 + b_2 e_2 + b_3 e_3, \qquad \\
\varphi(e_3) = -(a_1 + b_2)e_3. \\
  \end{cases}$$
  \item for $n\geq4:$
\begin{equation}\label{eq30}
\left\{\begin{aligned}
\varphi(e_1)&=\sum\limits_{i=1}^{n}a_i e_i,\\
\varphi(e_2)&=\sum\limits_{j=2}^{n}b_j e_j,\\
\varphi(e_k)&=(-1)^{k}\sum\limits_{j=2}^{n-k+2}b_j e_{k+j-2}-a_1\,\delta_{k,\mathrm{odd}}\,e_k,\qquad 3\leq k\leq n,
\end{aligned}\right.
\end{equation}
\end{itemize}

where $a_1,\ldots,a_n,b_1,\ldots,b_n\in\mathbb{C}$ are arbitrary. In particular,
$$\dim\Der_{-1}(\mathfrak{m}_0(n))=2n-1. \qquad \textbf{and} \qquad \dim \Der_{-1}(\mathfrak{m}_0(3)) = 6.$$
\end{Th}

\begin{Proof}
Let $\varphi(e_1)=\sum\limits_r a_r e_r$ and $\varphi(e_2)=\sum\limits_j b_j e_j$. Since in $\mathfrak{m}_0(n)$ one has $[e_r,e_i]=0$ for $r\geq 2$, we get $[\varphi(e_1),e_i]=a_1 e_{i+1}$.

Now we turn to the relations \eqref{eq01} with $i\geq 2$. In $\mathfrak{m}_0(n)$ all these brackets vanish: $[e_i,e_j]=0$ for $i\geq 2$. Since $[e_2,e_3]=0$, which gives
$$0=-[\varphi(e_2),e_3]-[e_2,\varphi(e_3)]=b_1 e_4,$$
hence $b_1=0$.

We prove by induction that
\begin{equation}\label{eq31}
\varphi(e_k)=-a_1\,\delta_{k,\mathrm{odd}}\,e_k+(-1)^{k}\sum\limits_{j=1}^{n-k+2}b_j e_{k+j-2},\qquad k\geq 3.
\end{equation}
For $k=3$ this follows directly from \eqref{eq02}:
$$\varphi(e_3)=-[\varphi(e_1),e_2]-[e_1,\varphi(e_2)]=-a_1e_3-\sum\limits_{j=1}^{n-1}b_j e_{j+1}.$$
Assume \eqref{eq31} holds for $k$. Then by \eqref{eq02},
$$\varphi(e_{k+1})=-a_1 e_{k+1}-[e_1,\varphi(e_k)]=-a_1e_{k+1}+a_1\delta_{k,\mathrm{odd}}e_{k+1}+(-1)^{k+1}\sum\limits_{j=1}^{n-k+1}b_j e_{k+j-1},$$
and the coefficient of $a_1$ equals $-a_1\delta_{k+1,\mathrm{odd}}$, which proves \eqref{eq31}.

 Therefore the general form of an anti-derivation is \eqref{eq30}. Conversely, a direct substitution of \eqref{eq30} into \eqref{eq01} shows that every map of the form \eqref{eq30} is an anti-derivation. The parameters $a_1,\ldots,a_n,b_2,\ldots,b_n$ are free, so $\dim\Der_{-1}(\mathfrak{m}_0(n))=n+(n-1)=2n-1$.

For the $3$-dimensional   $\mathfrak{m}_0(3)$ algebra (with unique non-zero bracket
$[e_1, e_2] = e_3$),  $\varphi(e_1) = \sum\limits_{i=1}^3 a_i e_i$ and $\varphi(e_2) = \sum\limits_{i=1}^3 b_i e_i$, the condition $\varphi([e_1, e_2]) = -[\varphi(e_1), e_2] - [e_1, \varphi(e_2)]$ yields $\varphi(e_3) = -(a_1 + b_2)e_3$. Since $e_3$ is central in $\mathfrak{m}_0(3)$, the remaining relations $\varphi([e_1, e_3]) = -[\varphi(e_1), e_3] - [e_1, \varphi(e_3)]$ and $\varphi([e_2, e_3]) = -[\varphi(e_2), e_3] - [e_2, \varphi(e_3)]$ both reduce to $0 = 0$, imposing no constraint on $b_1$. Thus all six parameters $a_1, a_2, a_3, b_1, b_2, b_3 \in \mathbb{C}$ are independent.
 In particular, $\dim \Der_{-1}(\mathfrak{m}_0(3)) = 6$.
\end{Proof}
\subsection{The algebra \texorpdfstring{$\mathfrak{m}_2(n)$}{m2(n)}}

\begin{Th}\label{Thmantider  m2n}
Any anti-derivation $\varphi$ of the algebra $\mathfrak{m}_2(n)$, $n\geq 5$, has the form

\begin{itemize}
\item for $n=5:$
  $$\begin{cases}
\varphi(e_1) = \sum\limits_{j=1}^5 a_j e_j, \\
\varphi(e_2) = -2a_1 e_2 + \sum_{j=3}^5 b_j e_j,  \\
\varphi(e_3) =a_1e_3 - b_3 e_4 + (a_3 - b_4)e_5, \\
\varphi(e_4) = -2a_1 e_4 + (b_3 - a_2)e_5,\\
\varphi(e_5) = a_1e_5.
  \end{cases}$$

  \item for $n=6:$
  $$\begin{cases}
\varphi(e_1) = \sum\limits_{j=2}^6 a_j e_j, \\
\varphi(e_2) = b_4 e_4 + b_5 e_5 + b_6 e_6,  \\
\varphi(e_3) = (a_3 - b_4)e_5 + (a_4 - b_5)e_6, \\
\varphi(e_4) = -a_2 e_5 + (b_4 - a_3)e_6,\\
\varphi(e_5) = \varphi(e_6) = 0.
  \end{cases}$$
  \item for $n\geq7:$
\begin{equation}\label{eq32}
\left\{\begin{aligned}
\varphi(e_1)&=\sum\limits_{j=3}^{n}a_j e_j,\\
\varphi(e_2)&=\sum\limits_{j=3}^{n-4}a_j e_{j+1}+b_{n-2}e_{n-2}+b_{n-1}e_{n-1}+b_n e_n,\\
\varphi(e_3)&=(a_{n-3}-b_{n-2})e_{n-1}+(a_{n-2}-b_{n-1})e_n,\\
\varphi(e_4)&=(b_{n-2}-a_{n-3})e_n,\\
\varphi(e_k)&=0,\qquad 5\leq k\leq n,
\end{aligned}\right.
\end{equation}
\end{itemize}

where $a_3,\ldots,a_n,b_{n-2},b_{n-1},b_n\in\mathbb{C}$ are arbitrary. In particular,
$$\dim\Der_{-1}(\mathfrak{m}_2(n))=n+1.(n \geq7) \qquad \text{and} \qquad \dim \Der_{-1}(\mathfrak{m}_2(5)) =\dim \Der_{-1}(\mathfrak{m}_2(6)) = 8  $$
\end{Th}

\begin{Proof}
Let $\varphi \in \Der_{-1}(\mathfrak{m}_2(n))$ and write
$$\varphi(e_1)=\sum\limits_{i=1}^{n}a_ie_i,\quad \varphi(e_2)=\sum\limits_{i=1}^{n}b_ie_i.$$

Now consider the condition of anti-derivation for the elements $e_1$ and $e_i$:
\begin{center}
$\varphi(e_3)=\varphi([e_1,e_2])=-([\varphi(e_1),e_2]+[e_1,\varphi(e_2)])=-\Bigl([\sum\limits_{i=1}^{n}a_ie_i,e_2]+[e_1,\sum\limits_{i=1}^{n}b_ie_i]\Bigr)
=-(a_1+b_2)e_3-b_3e_4+\sum\limits_{i=3}^{n-2}(a_i-b_{i+1})e_{i+2}.$
\end{center}
\begin{center}
$\varphi(e_4)=\varphi([e_1,e_3])=-([\varphi(e_1),e_3]+[e_1,\varphi(e_3)])=-\Bigl([\sum\limits_{i=1}^{n}a_ie_i,e_3]+[e_1,-(a_1+b_2)e_3-b_3e_4+\sum\limits_{i=3}^{n-2}(a_i-b_{i+1})e_{i+2}]\Bigr)$
\end{center}
\begin{center}
$=b_2e_4+(b_3-a_2)e_5-\sum\limits_{i=3}^{n-3}(a_i-b_{i+1})e_{i+3}.$
\end{center}

\begin{equation}\label{varpi(e_5)_1 m2n}
\begin{aligned}
\varphi(e_5) &= \varphi([e_1,e_4])=-([\varphi(e_1),e_4]+[e_1,\varphi(e_4)]) \\
&= -\Bigl([\sum\limits_{i=1}^{n}a_ie_i,e_4]+[e_1,b_2e_4+(b_3-a_2)e_5-\sum\limits_{i=3}^{n-3}(a_i-b_{i+1})e_{i+3}]\Bigr) \\
&= -(a_1+b_2)e_5-b_3e_6+\sum\limits_{i=3}^{n-4}(a_i-b_{i+1})e_{i+4}.
\end{aligned}
\end{equation}

According to the structure of $\mathfrak{m}_2(n)$, we have $[e_2, e_3] = e_5$. Applying the definition of an anti-derivation yields
\begin{equation}\label{varpi(e_5)_2 m2n}
\begin{aligned}
\varphi(e_5) &= \varphi([e_2,e_3])=-([\varphi(e_2),e_3]+[e_2,\varphi(e_3)]) \\
&= -\Bigl([\sum\limits_{i=1}^{n}b_ie_i,e_3]+[e_2,-(a_1+b_2)e_3-b_3e_4+\sum\limits_{i=3}^{n-2}(a_i-b_{i+1})e_{i+2}]\Bigr) \\
&= -b_1e_4+a_1e_5+b_3e_6-\sum\limits_{i=3}^{n-4}(a_i-b_{i+1})e_{i+4}.
\end{aligned}
\end{equation}

By equating the coefficients of the basis elements in the expressions for $\varphi(e_5)$ in equations \eqref{varpi(e_5)_1 m2n} and \eqref{varpi(e_5)_2 m2n}, we obtain
$$\begin{cases}
e_4: \quad -b_1 = 0, \\
e_5: \quad -(a_1+b_2) = a_1, \\
e_6: \quad -b_3 = b_3, \\
\sum\limits_{i=3}^{n-4}(a_i-b_{i+1})e_{i+4} = -\sum\limits_{i=3}^{n-4}(a_i-b_{i+1})e_{i+4},
\end{cases}$$
so we take $b_1 = 0$, $b_2 = -2a_1$, $b_3 = 0$, and $\sum\limits_{i=3}^{n-4}(a_i-b_{i+1})e_{i+4} = 0 \Longrightarrow b_{i+1} = a_i$ where $3 \le i \le n-4$.

Next, we compute $\varphi(e_6)$ in two ways using $[e_1, e_5] = e_6$ and $[e_2, e_4] = e_6$. Substituting $b_1 = 0$, $b_2 = -2a_1$, $b_3 = 0$, and $b_{i+1} = a_i$ ($3 \le i \le n-4$) into $\varphi(e_4)$ and \eqref{varpi(e_5)_1 m2n} gives $\varphi(e_4) = -2a_1e_4 - a_2e_5 - (a_{n-3}-b_{n-2})e_n$ and $\varphi(e_5) = a_1e_5$. First, from $[e_1, e_5] = e_6$, we obtain
\begin{equation}\label{varpi(e_6)_1 m2n}
\begin{aligned}
\varphi(e_6) &= \varphi([e_1,e_5])=-([\varphi(e_1),e_5]+[e_1,\varphi(e_5)]) \\
&= -\Bigl([\sum\limits_{i=1}^{n}a_ie_i,e_5]+[e_1,a_1e_5]\Bigr) = -2a_1e_6-a_2e_7.
\end{aligned}
\end{equation}
On the other hand, from $[e_2, e_4] = e_6$, applying the definition of an anti-derivation yields
\begin{equation}\label{varpi(e_6)_2 m2n}
\begin{aligned}
\varphi(e_6) &= \varphi([e_2,e_4])=-([\varphi(e_2),e_4]+[e_2,\varphi(e_4)]) \\
&= -\Bigl([-2a_1e_2+\sum\limits_{i=4}^{n}b_ie_i,e_4]+[e_2,-2a_1e_4-a_2e_5-(a_{n-3}-b_{n-2})e_n]\Bigr) \\
&= 4a_1e_6+a_2e_7.
\end{aligned}
\end{equation}

By equating the coefficients of $e_6$ and $e_7$ ($n \ge 7$) in equations \eqref{varpi(e_6)_1 m2n} and \eqref{varpi(e_6)_2 m2n}, we obtain
$$\begin{cases}
e_6: \quad -2a_1 = 4a_1, \\
e_7: \quad -a_2 = a_2,
\end{cases}$$
whence $a_1 = 0$, $a_2 = 0$, and $b_2 = -2a_1 = 0$. Substituting these into $\varphi(e_3)$ and $\varphi(e_4)$ gives
$$\varphi(e_3) = (a_{n-3}-b_{n-2})e_{n-1} + (a_{n-2}-b_{n-1})e_n, \qquad \varphi(e_4) = (b_{n-2}-a_{n-3})e_n.$$

Finally, we prove the equality $\varphi(e_k) = 0$ for $5 \le k \le n$ by induction on $k$. For $k = 5$, we immediately have $\varphi(e_5) = a_1e_5 = 0$. Now, assuming the hypothesis holds for $k \ge 5$, we extend the argument to $k+1$. By evaluating the anti-derivation property on the elements $e_1$ and $e_k$, we obtain
\begin{center}
$\varphi(e_{k+1})=\varphi([e_1,e_k])=-([\varphi(e_1),e_k]+[e_1,\varphi(e_k)])=-\Bigl([\sum\limits_{i=3}^{n}a_ie_i,e_k]+[e_1,0]\Bigr)=0,$
\end{center}
since $[e_i, e_k] = 0$ for all $i \ge 3$. Thus we obtain \eqref{eq32}, and $\dim\Der_{-1}(\mathfrak{m}_2(n)) = (n-2) + 3 = n + 1$.

(i) For $n = 5$, equating the two expressions \eqref{varpi(e_5)_1 m2n} and \eqref{varpi(e_5)_2 m2n} for $\varphi(e_5)$ yields $b_1 = 0$ and $b_2 = -2a_1$, while the $e_6$-term vanishes identically because $e_6 = 0$. The remaining brackets $[e_2, e_4] = 0$ and $[e_1, e_5] = 0$ impose no further constraints. so $b_2 = -2a_1$, $a_j$, and $b_j $ gives the stated $8$-parameter family.

(ii) For $n = 6$, the $e_4$-, $e_5$-, and $e_6$-equations from \eqref{varpi(e_5)_1 m2n}--\eqref{varpi(e_5)_2 m2n} give $b_1 = 0$, $b_2 = -2a_1$, and $b_3 = 0$. Comparing \eqref{varpi(e_6)_1 m2n} and \eqref{varpi(e_6)_2 m2n} at $n = 6$ (where $e_7 = 0$) gives $-2a_1 = 4a_1 \implies a_1 = b_2 = 0$, while $a_2$ remains unconstrained. Substituting $a_1 = b_1 = b_2 = b_3 = 0$ into the formulas for $\varphi(e_3)$ and $\varphi(e_4)$ yields the stated $8$-parameter family.

\end{Proof}

\subsection{The algebra \texorpdfstring{$W^{+}(n)$}{Wn}}\label{subsec:Wpn}

\begin{Th}\label{Thmantider Wn}
Any anti-derivation $\varphi$ of the algebra $W^{+}(n)$, $n\geq 12$ (with $\varphi(e_k)=0$ for $k\geq 6$), has the form
\begin{equation}\label{eqW}
\left\{\begin{aligned}
\varphi(e_1) &= c\,\frac{n^2 - n - 18}{(n-7)(n-6)}\,e_{n-4} + A_1 e_{n-3} + A_2 e_{n-2} + A_3 e_{n-1} + A_4 e_n, \\[4pt]
\varphi(e_2) &= c\,\frac{n^2 - 13}{(n-7)(n-2)}\,e_{n-3} + B_1 e_{n-2} + B_2 e_{n-1} + B_3 e_n, \\[4pt]
\varphi(e_3) &= c\,\frac{n^2 - 3n - 16}{(n-7)(n-2)}\,e_{n-2} + \big((n-5)A_1 - (n-3)B_1\big)e_{n-1} + \big((n-4)A_2 - (n-2)B_2\big)e_n, \\[4pt]
\varphi(e_4) &= c\,\frac{n^3 - 12n^2 + 29n + 18}{(n-7)(n-6)(n-2)}\,e_{n-1} + \frac{-(n-4)^2 A_1 + (n-3)(n-2)B_1}{2}\,e_n, \\[4pt]
\varphi(e_5) &= c\,e_n, \\[2pt]
\varphi(e_k) &= 0, \qquad 6 \le k \le n.
\end{aligned}
\right.
\end{equation}
In particular, $\dim \Der_{-1}(W^+(n)) = 8$.
\end{Th}

\begin{Proof}
Let $\varphi \in \Der_{-1}(W^+(n))$, and write the expansions of $\varphi(e_1)$ and $\varphi(e_2)$ in the homogeneous basis $\{e_1, \dots, e_n\}$ as
\[
\varphi(e_1) = \sum_{i=1}^n \alpha_i e_i, \qquad \varphi(e_2) = \sum_{i=1}^n \beta_i e_i.
\]
 $\varphi$ is an anti-derivation if and only if
\begin{equation}\label{eqonesantider}
\varphi([e_i, e_j]) = -[\varphi(e_i), e_j] - [e_i, \varphi(e_j)], \qquad 1 \le i < j \le n.
\end{equation}

Now consider the anti-derivation condition \eqref{eqonesantider} for the elements $e_1$ and $e_k$. Since $[e_1, e_{k-1}] = (k - 2)e_k$ for $3 \le k \le n$, each $\varphi(e_k)$ satisfies the recursion
\begin{equation}\label{eq:W_rec}
\varphi(e_k) = \varphi\Bigl(\frac{1}{k - 2}[e_1, e_{k-1}]\Bigr) = -\frac{1}{k - 2}\bigl([\varphi(e_1), e_{k-1}] + [e_1, \varphi(e_{k-1})]\bigr), \qquad 3 \le k \le n.
\end{equation}
For $k = 3$, using $[e_1, e_2] = e_3$ and $[e_i, e_2] = -(i - 2)e_{i+2}$, we obtain
\begin{align*}
\varphi(e_3) &= \varphi([e_1, e_2]) = -\bigl([\varphi(e_1), e_2] + [e_1, \varphi(e_2)]\bigr) = -\Biggl(\Bigl[\sum_{i=1}^n \alpha_i e_i, e_2\Bigr] + \Bigl[e_1, \sum_{i=1}^n \beta_i e_i\Bigr]\Biggr) \\
&= -\Biggl(\alpha_1 e_3 - \sum_{i=3}^{n-2}(i - 2)\alpha_i e_{i+2} + \sum_{i=2}^{n-1}(i - 1)\beta_i e_{i+1}\Biggr) \\
&= -(\alpha_1 + \beta_2)e_3 - 2\beta_3 e_4 + \sum_{i=3}^{n-2}\bigl((i - 2)\alpha_i - i\beta_{i+1}\bigr)e_{i+2}.
\end{align*}
For $k = 4$, since $2e_4 = [e_1, e_3]$, applying \eqref{eq:W_rec} gives
\begin{align*}
\varphi(e_4) &= \varphi\Bigl(\frac{1}{2}[e_1, e_3]\Bigr) = -\frac{1}{2}\bigl([\varphi(e_1), e_3] + [e_1, \varphi(e_3)]\bigr) \\
&= -\frac{1}{2}\Biggl(\Bigl[\sum_{i=1}^n \alpha_i e_i, e_3\Bigr] + \Bigl[e_1, -(\alpha_1 + \beta_2)e_3 - 2\beta_3 e_4 + \sum_{i=3}^{n-2}\bigl((i - 2)\alpha_i - i\beta_{i+1}\bigr)e_{i+2}\Bigr]\Biggr) \\
&= -\frac{1}{2}\Biggl(2\alpha_1 e_4 + \alpha_2 e_5 - \sum_{i=3}^{n-3}(i - 3)\alpha_i e_{i+3} - 2(\alpha_1 + \beta_2)e_4 - 6\beta_3 e_5 + \sum_{i=3}^{n-3}(i + 1)\bigl((i - 2)\alpha_i - i\beta_{i+1}\bigr)e_{i+3}\Biggr) \\
&= \beta_2 e_4 + \Bigl(-\frac{1}{2}\alpha_2 + 3\beta_3\Bigr)e_5 + \frac{1}{2}\sum_{i=3}^{n-3}\bigl(-(i - 1)^2\alpha_i + i(i + 1)\beta_{i+1}\bigr)e_{i+3}.
\end{align*}

\medskip
 Two-way evaluation of $\varphi(e_5)$ via $3e_5 = [e_1, e_4]$ and $e_5 = [e_2, e_3]$.
First, evaluating $\varphi(e_5)$ from $e_5 = \frac{1}{3}[e_1, e_4]$ via \eqref{eq:W_rec} yields
\begin{equation}\label{eq:W_phi5_1}
\begin{aligned}
\varphi(e_5) &= \varphi\Bigl(\frac{1}{3}[e_1, e_4]\Bigr) = -\frac{1}{3}\bigl([\varphi(e_1), e_4] + [e_1, \varphi(e_4)]\bigr) \\
&= -\frac{1}{3}\Biggl(\Bigl[\sum_{i=1}^n \alpha_i e_i, e_4\Bigr] + \Bigl[e_1, \beta_2 e_4 + \Bigl(-\frac{1}{2}\alpha_2 + 3\beta_3\Bigr)e_5 + \frac{1}{2}\sum_{i=3}^{n-3}\bigl(-(i - 1)^2\alpha_i + i(i + 1)\beta_{i+1}\bigr)e_{i+3}\Bigr]\Biggr) \\
&= -(\alpha_1 + \beta_2)e_5 - 4\beta_3 e_6 + \frac{1}{6}\sum_{i=3}^{n-4}\bigl((i^3 - i - 6)\alpha_i - i(i + 1)(i + 2)\beta_{i+1}\bigr)e_{i+4}.
\end{aligned}
\end{equation}
On the other hand, according to the bracket structure of $W^+(n)$, we also have $[e_2, e_3] = e_5$. Applying the anti-derivation definition \eqref{eqonesantider} to $[e_2, e_3] = e_5$ yields
\begin{equation}\label{eq:W_phi5_2}
\begin{aligned}
\varphi(e_5) &= \varphi([e_2, e_3]) = -\bigl([\varphi(e_2), e_3] + [e_2, \varphi(e_3)]\bigr) \\
&= -\Biggl(\Bigl[\sum_{i=1}^n \beta_i e_i, e_3\Bigr] + \Bigl[e_2, -(\alpha_1 + \beta_2)e_3 - 2\beta_3 e_4 + \sum_{i=3}^{n-2}\bigl((i - 2)\alpha_i - i\beta_{i+1}\bigr)e_{i+2}\Bigr]\Biggr) \\
&= -2\beta_1 e_4 + \alpha_1 e_5 + 4\beta_3 e_6 + \sum_{i=3}^{n-4}\bigl(-i(i - 2)\alpha_i + (i^2 + i - 2)\beta_{i+1}\bigr)e_{i+4}.
\end{aligned}
\end{equation}
By equating the coefficients of the basis elements in the two expressions \eqref{eq:W_phi5_1} and \eqref{eq:W_phi5_2} for $\varphi(e_5)$, we obtain the system:
\begin{equation}\label{eq:W_sys5}
\begin{cases}
e_4 : \quad -2\beta_1 = 0, \\[3pt]
e_5 : \quad -(\alpha_1 + \beta_2) = \alpha_1, \\[3pt]
e_6 : \quad -4\beta_3 = 4\beta_3, \\[4pt]
e_{i+4} \ (3 \le i \le n-4): \quad (i^3+6i^2-13i-6)a_i - (i^3+9i^2+8i-12)b_{i+1} = 0.
\end{cases}
\end{equation}
From the first three equations of \eqref{eq:W_sys5} we immediately obtain $\beta_1 = 0$, $\beta_2 = -2\alpha_1$, and $\beta_3 = 0$, while multiplying the $e_{i+4}$-equation by $6$ gives
\begin{equation}\label{eq:W_rel5_i}
(i^3+6i^2-13i-6)a_i - (i^3+9i^2+8i-12)b_{i+1} = 0.  \qquad 3 \le i \le n - 4.
\end{equation}

\medskip
 Two-way evaluation of $\varphi(e_6)$ via $4e_6 = [e_1, e_5]$ and $2e_6 = [e_2, e_4]$.
First, evaluating $\varphi(e_6)$ from $e_6 = \frac{1}{4}[e_1, e_5]$ via \eqref{eq:W_rec} and \eqref{eq:W_phi5_1} yields
\begin{equation}\label{eq:W_phi6_1}
\begin{aligned}
\varphi(e_6) &= \varphi\Bigl(\frac{1}{4}[e_1, e_5]\Bigr) = -\frac{1}{4}\bigl([\varphi(e_1), e_5] + [e_1, \varphi(e_5)]\bigr) \\
&= \beta_2 e_6 + \Bigl(-\frac{3}{4}\alpha_2 + 5\beta_3\Bigr)e_7 + \frac{1}{24}\sum_{i=3}^{n-5}\bigl(-(i^4 + 3i^3 - i^2 - 15i + 12)\alpha_i + i(i + 1)(i + 2)(i + 3)\beta_{i+1}\bigr)e_{i+5}.
\end{aligned}
\end{equation}
Second, since $[e_2, e_4] = 2e_6$ in $W^+(n)$, applying the anti-derivation property to $e_6 = \frac{1}{2}[e_2, e_4]$ yields
\begin{equation}\label{eq:W_phi6_2}
\begin{aligned}
\varphi(e_6) &= \varphi\Bigl(\frac{1}{2}[e_2, e_4]\Bigr) = -\frac{1}{2}\bigl([\varphi(e_2), e_4] + [e_2, \varphi(e_4)]\bigr) \\
&= -\frac{1}{2}\Biggl(\Bigl[\sum_{i=1}^n \beta_i e_i, e_4\Bigr] + \Bigl[e_2, \beta_2 e_4 + \Bigl(-\frac{1}{2}\alpha_2 + 3\beta_3\Bigr)e_5 + \frac{1}{2}\sum_{i=3}^{n-3}\bigl(-(i - 1)^2\alpha_i + i(i + 1)\beta_{i+1}\bigr)e_{i+3}\Bigr]\Biggr) \\
&= -\frac{3}{2}\beta_1 e_5 - 2\beta_2 e_6 + \Bigl(\frac{3}{4}\alpha_2 - 5\beta_3\Bigr)e_7 + \frac{1}{4}\sum_{i=3}^{n-5}\bigl((i^3 - i^2 - i + 1)\alpha_i - (i^3 + 2i^2 - i + 6)\beta_{i+1}\bigr)e_{i+5}.
\end{aligned}
\end{equation}
Equating the coefficients of the basis elements in \eqref{eq:W_phi6_1} and \eqref{eq:W_phi6_2} and multiplying the $e_{i+5}$-equation by $24$ (so that the right-hand side from \eqref{eq:W_phi6_2} is multiplied by $6$), we compute
\begin{align*}
-(i^4+3i^3-i^2-15i+12) - 6(i^3-i^2-i+1) &= -(i^4+9i^3-7i^2-21i+18), \\
i(i+1)(i+2)(i+3) + 6(i^3+2i^2-i+6) &= (i^4+6i^3+11i^2+6i) + (6i^3+12i^2-6i+36) \\
&= i^4+12i^3+23i^2+36,
\end{align*}
which yields the system
\begin{equation}\label{eq:W_sys6}
\begin{cases}
e_6 : \quad \beta_2 = -2\beta_2, \\[3pt]
e_7 : \quad -\dfrac{3}{4}\alpha_2 + 5\beta_3 = \dfrac{3}{4}\alpha_2 - 5\beta_3, \\[4pt]
e_{i+5}\ (3 \le i \le n - 5) : \quad -(i^4 + 9i^3 - 7i^2 - 21i + 18)\alpha_i + (i^4 + 12i^3 + 23i^2 + 36)\beta_{i+1} = 0.
\end{cases}
\end{equation}
Combining \eqref{eq:W_sys5} and \eqref{eq:W_sys6} gives $\alpha_1 = \alpha_2 = \beta_1 = \beta_2 = \beta_3 = 0$, and for each $3 \le i \le n - 5$, the pair $(\alpha_i, \beta_{i+1})$ satisfies
\[
\begin{cases}
p_1(i)\alpha_i + q_1(i)\beta_{i+1} = 0, \\
p_2(i)\alpha_i + q_2(i)\beta_{i+1} = 0,
\end{cases}
\]
where
\begin{align*}
p_1(i) &= i^3+6i^2-13i-6, & q_1(i) &= -(i^3+9i^2+8i-12), \\
p_2(i) &= -(i^4+9i^3-7i^2-21i+18), & q_2(i) &= i^4+12i^3+23i^2+36.
\end{align*}
Direct polynomial multiplication gives
\begin{align*}
p_1(i)q_2(i) &= i^7 + 18i^6 + 82i^5 - 24i^4 - 335i^3 + 78i^2 - 468i - 216, \\
p_2(i)q_1(i) &= i^7 + 18i^6 + 82i^5 - 24i^4 - 335i^3 + 78i^2 + 396i - 216,
\end{align*}
whence the determinant is
\[
\Delta(i) = p_1(i)q_2(i) - p_2(i)q_1(i) = -468i - 396i = -864\,i \neq 0 \qquad (i \ge 3).
\]
Consequently, $\alpha_i = 0$ and $\beta_{i+1} = 0$ for all $3 \le i \le n - 5$.
\[
\alpha_i = 0 \quad \text{and} \quad \beta_{i+1} = 0 \qquad \text{for all } 3 \le i \le n - 5.
\]
Substituting these vanishings into \eqref{eq:W_phi6_1} shows that $\varphi(e_6) = 0$, and by induction via \eqref{eq:W_rec},
\[
\varphi(e_k) = -\frac{1}{k - 2}\bigl([\varphi(e_1), e_{k-1}] + [e_1, \varphi(e_{k-1})]\bigr) = 0 \qquad \text{for all } 6 \le k \le n,
\]
because the minimal non-zero degree in $\varphi(e_1)$ is $n - 4$, and $(n - 4) + (k - 1) \ge n + 1 > n$ for all $k \ge 6$.

 Boundary determination at $i = n - 4, n - 3, n - 2, n - 1, n$.
\begin{itemize}
\item \emph{At $i = n - 4$:} Since $i + 5 = n + 1 > n$, the $e_{i+5}$-term in $\varphi(e_6)$ vanishes identically and imposes no condition on $(\alpha_{n-4}, \beta_{n-3})$. However, in $\varphi(e_5)$, the index $i = n - 4$ corresponds to $e_{i+4} = e_n$, where equation \eqref{eq:W_rel5_i} at $i = n - 4$ simplifies to
\begin{equation}\label{eq:W_boundary}
(n - 6)(n^2 - 13)\alpha_{n-4} = (n - 2)(n^2 - n - 18)\beta_{n-3}.
\end{equation}
Substituting \eqref{eq:W_boundary} into the $e_n$-coefficient of \eqref{eq:W_phi5_1} gives $\varphi(e_5) = c\,e_n$, where
\[
c := \frac{(n - 7)(n - 2)}{n^2 - 13}\beta_{n-3} \in \mathbb{C}.
\]
Solving for $\alpha_{n-4}$ and $\beta_{n-3}$ in terms of the free parameter $c$ gives
\[
\alpha_{n-4} = c\,\frac{n^2 - n - 18}{(n - 7)(n - 6)}, \qquad \beta_{n-3} = c\,\frac{n^2 - 13}{(n - 7)(n - 2)},
\]
and substituting these into the expressions for $\varphi(e_3)$ and $\varphi(e_4)$ in Step 1 yields the $c$-terms in \eqref{Thmantider Wn}.
\item \emph{At $i \in \{n - 3, n - 2, n - 1, n\}$:} Since $i + 4 \ge n + 1 > n$, these indices do not appear in $\varphi(e_5)$ or $\varphi(e_6)$. Setting $A_1 := \alpha_{n-3}$, $A_2 := \alpha_{n-2}$, $A_3 := \alpha_{n-1}$, $A_4 := \alpha_n$ and $B_1 := \beta_{n-2}$, $B_2 := \beta_{n-1}$, $B_3 := \beta_n$ in the formulas for $\varphi(e_3)$ and $\varphi(e_4)$ from Step 1 immediately yields \eqref{Thmantider Wn}.
\end{itemize}
Since all $8$ parameters $A_1, A_2, A_3, A_4, B_1, B_2, B_3, c \in \mathbb{C}$ are independent and unconstrained, $\dim \Der_{-1}(W^+(n)) = 8$.
\end{Proof}

\subsection{The algebras \texorpdfstring{$\mathfrak{m}_{0,1}(2k+1)$, $\mathfrak{m}_{0,2}(2k+2)$ and $\mathfrak{m}_{0,3}(2k+3)$}{m(2k+s)}}

\begin{Th}\label{Thmantider m(2k+1)}
Any anti-derivation $\varphi \in \Der_{-1}(\mathfrak{m}_{0,1}(2k+1))$ ($k \geq 3$) has the explicit form
\begin{equation}\label{eq31f}
\left\{\begin{aligned}
\varphi(e_1)&=a_1 e_1+\sum\limits_{j=2}^{2k+1}\alpha_j e_j,\\
\varphi(e_2)&=-2a_1 e_2+\sum\limits_{j=3}^{2k+1}\beta_j e_j,\\
\varphi(e_m)&=\varepsilon_m\, a_1 e_m+(-1)^{m}\alpha_{2k+2-m}\,e_{2k+1}
+\sum\limits_{j=3}^{2k+3-m}(-1)^{m}\beta_j e_{m+j-2},\qquad 3\leq m\leq 2k,\\
\varphi(e_{2k+1})&=a_1 e_{2k+1},
\end{aligned}\right.
\end{equation}
where
\[
\varepsilon_m = \begin{cases}
-2, & \text{if } m \text{ is even}, \\
1, & \text{if } m \text{ is odd},
\end{cases}
\]
and $a_1, \alpha_2, \dots, \alpha_{2k+1}, \beta_3, \dots, \beta_{2k+1} \in \mathbb{C}$ are arbitrary independent complex parameters. In particular,
\[
\dim \Der_{-1}(\mathfrak{m}_{0,1}(2k+1)) = 4k.
\]
\end{Th}

\begin{Proof}
Let $\varphi(e_1) = a_1 e_1 + \sum\limits_{j=2}^{2k+1}\alpha_j e_j$ and $\varphi(e_2) = b_1 e_1 + b_2 e_2 + \sum\limits_{j=3}^{2k+1}\beta_j e_j$. The proof for the algebra $\mathfrak{m}_{0,1}(2k+1)$ is identical to the initial proof for $\mathfrak{m}_0(n)$ (Theorem~\eqref{Thmantider m_0n}) up to the basis element $e_{2k}$: from $[e_2, e_3] = 0$ we obtain $b_1 = 0$, and due to the non-zero product $[e_l, e_{2k-l+1}] = (-1)^{l+1}e_{2k+1}$ ($2\le l\le k$), only the coefficient preceding the basis element $e_{2k+1}$ in $-[\varphi(e_1), e_{m-1}]$ undergoes a change. Thus, for $3 \le m \le 2k$, $\varphi(e_m)$ is given by
\[
\varphi(e_m) = \big((-1)^m b_2 - a_1\,\delta_{m,\mathrm{odd}}\big)e_m + (-1)^m\alpha_{2k+2-m}e_{2k+1} + \sum\limits_{j=3}^{2k+3-m}(-1)^m\beta_j e_{m+j-2}, \qquad 3 \le m \le 2k.
\]

Next, we evaluate $\varphi(e_{2k+1})$ in two ways:
\begin{enumerate}
    \item $\varphi(e_{2k+1}) = \varphi([e_1, e_{2k}])$,
    \item $\varphi(e_{2k+1}) = -\varphi([e_2, e_{2k-1}])$.
\end{enumerate}

By the first way (since $2k$ is even, $\delta_{2k,\mathrm{odd}} = 0$):
\begin{equation}\label{m01n e_2k+1 type1}
\begin{aligned}
\varphi(e_{2k+1}) &= \varphi([e_1, e_{2k}]) = -([\varphi(e_1), e_{2k}] + [e_1, \varphi(e_{2k})]) \\
&= -\Bigl(\bigl[a_1 e_1 + \sum\limits_{j=2}^{2k+1}\alpha_j e_j, e_{2k}\bigr] + \bigl[e_1, b_2 e_{2k} + (\alpha_2 + \beta_3)e_{2k+1}\bigr]\Bigr) = -(a_1 + b_2)e_{2k+1}.
\end{aligned}
\end{equation}

By the second way (since $2k-1$ is odd, $\delta_{2k-1,\mathrm{odd}} = 1$ and $[e_2, e_{2k-1}] = -e_{2k+1}$):
\begin{equation}\label{m01n e_2k+1 type2}
\begin{aligned}
\varphi(e_{2k+1}) &= -\varphi([e_2, e_{2k-1}]) = [\varphi(e_2), e_{2k-1}] + [e_2, \varphi(e_{2k-1})] \\
&= \Bigl[b_2 e_2 + \sum\limits_{j=3}^{2k+1}\beta_j e_j, e_{2k-1}\Bigr] + \bigl[e_2, -(a_1 + b_2)e_{2k-1} - \beta_3 e_{2k} - (\alpha_3 + \beta_4)e_{2k+1}\bigr] \\
&= -b_2 e_{2k+1} + (a_1 + b_2)e_{2k+1} = a_1 e_{2k+1}.
\end{aligned}
\end{equation}

Equating the coefficients of $e_{2k+1}$ in \eqref{m01n e_2k+1 type1} and \eqref{m01n e_2k+1 type2} yields
\[
-(a_1 + b_2) = a_1 \Longrightarrow b_2 = -2a_1.
\]
Substituting $b_2 = -2a_1$ gives $(-1)^m b_2 - a_1\,\delta_{m,\mathrm{odd}} = \varepsilon_m a_1$ for $3\le m\le 2k$ and $\varphi(e_{2k+1}) = a_1 e_{2k+1}$, which establishes \eqref{eq31f}.

Conversely, to verify sufficiency, note that \eqref{eq31f} satisfies all relations with $e_1$ by construction. For $2\le m < l \le 2k$: if $m+l \neq 2k+1$, then $[e_m, e_l] = 0$, while in $-[\varphi(e_m), e_l] - [e_m, \varphi(e_l)]$ the $a_1$-terms vanish (as $m+l\neq 2k+1$) and the $\beta_j$-terms occur only when $m+j-2+l = 2k+1$ (from $[\varphi(e_m),e_l]$) and $m+(l+j-2) = 2k+1$ (from $[e_m,\varphi(e_l)]$) with opposite signs $(-1)^{m+(2k+1-l)+1} + (-1)^{l+m+1} = 0$, so they cancel identically. If $m+l = 2k+1$ (with $m<l$, so $m$ and $l$ have opposite parity), then $\varepsilon_m + \varepsilon_l = -2 + 1 = -1$, whence $-[\varphi(e_m), e_l] - [e_m, \varphi(e_l)] = -(\varepsilon_m + \varepsilon_l)a_1 [e_m, e_l] = a_1 [e_m, e_l] = \varphi([e_m, e_l])$. Since $e_{2k+1}$ is central, all $4k$ parameters $a_1, \alpha_2, \dots, \alpha_{2k+1}, \beta_3, \dots, \beta_{2k+1}$ are free, so $\dim \Der_{-1}(\mathfrak{m}_{0,1}(2k+1)) = 1 + 2k + (2k-1) = 4k$.
\end{Proof}

\begin{Th}\label{Thmantider m(2k+2)}
Any anti-derivation $\varphi \in \Der_{-1}(\mathfrak{m}_{0,2}(2k+2))$ ($k \geq 3$) has the explicit form
\begin{equation}\label{eq:m02_explicit}
\left\{\begin{aligned}
\varphi(e_1) &= \sum_{j=3}^{2k+2}\alpha_j e_j, \\
\varphi(e_2) &= \beta_{2k}e_{2k} + \beta_{2k+1}e_{2k+1} + \beta_{2k+2}e_{2k+2}, \\
\varphi(e_3) &= -(\alpha_{2k-1}+\beta_{2k})e_{2k+1} - \bigl((k-1)\alpha_{2k}+\beta_{2k+1}\bigr)e_{2k+2}, \\
\varphi(e_4) &= \alpha_{2k-2}e_{2k+1} + \bigl((k-1)\alpha_{2k-1}+\beta_{2k}\bigr)e_{2k+2}, \\
\varphi(e_m) &= (-1)^m \alpha_{2k+2-m}e_{2k+1} + (-1)^m(k-m+3)\alpha_{2k+3-m}e_{2k+2}, \qquad 5 \le m \le 2k, \\
\varphi(e_{2k+1}) &= \varphi(e_{2k+2}) = 0,
\end{aligned}\right.
\end{equation}
where we set $\alpha_2 := 0$ at $m=2k$, and $\alpha_3, \dots, \alpha_{2k+2}, \beta_{2k}, \beta_{2k+1}, \beta_{2k+2} \in \mathbb{C}$ are arbitrary independent parameters. In particular,
\[
\dim \Der_{-1}(\mathfrak{m}_{0,2}(2k+2)) = 2k+3.
\]
\end{Th}

\begin{Th}\label{Thmantider m(2k+3)}
Any anti-derivation $\varphi \in \Der_{-1}(\mathfrak{m}_{0,3}(2k+3))$ ($k \geq 3$) has the explicit form
\begin{equation}\label{eq:m03_explicit}
\left\{\begin{aligned}
\varphi(e_1) &= \sum_{j=4}^{2k+3}\alpha_j e_j, \\
\varphi(e_2) &= \beta_{2k+1}e_{2k+1} + \beta_{2k+2}e_{2k+2} + \beta_{2k+3}e_{2k+3}, \\
\varphi(e_3) &= -\alpha_{2k-1}e_{2k+1} - \bigl((k-1)\alpha_{2k}+\beta_{2k+1}\bigr)e_{2k+2} - \beta_{2k+2}e_{2k+3}, \\
\varphi(e_4) &= \alpha_{2k-2}e_{2k+1} + (k-1)\alpha_{2k-1}e_{2k+2} + \beta_{2k+1}e_{2k+3}, \\
\varphi(e_m) &= (-1)^m \alpha_{2k+2-m}e_{2k+1} + (-1)^m(k-m+3)\alpha_{2k+3-m}e_{2k+2} \\
&\qquad + (-1)^{m+1}\left((m-4)k - \frac{(m-3)(m-4)}{2} - 1\right)\alpha_{2k+4-m}e_{2k+3}, \qquad 5 \le m \le 2k, \\
\varphi(e_{2k+1}) &= \varphi(e_{2k+2}) = \varphi(e_{2k+3}) = 0,
\end{aligned}\right.
\end{equation}
where we set $\alpha_j := 0$ for $j \le 3$, and $\alpha_4, \dots, \alpha_{2k+3}, \beta_{2k+1}, \beta_{2k+2}, \beta_{2k+3} \in \mathbb{C}$ are arbitrary independent parameters. In particular,
\[
\dim \Der_{-1}(\mathfrak{m}_{0,3}(2k+3)) = 2k+3.
\]
\end{Th}

\subsection{The one-parameter families \texorpdfstring{$\mathfrak{g}_{k,\alpha}$}{gk,alpha}}

\begin{Th}\label{thm:gk}\label{Thmantider gk}
Let $\mathfrak{g}_{k,\alpha}$ be the one-parameter family of totally graded filiform Lie algebras of dimension $k \in \{7, 8, 9, 10, 11\}$ from Table \ref{tab:filiform}, where $\alpha \in \mathbb{C}$ is generic (specifically, $\alpha \notin \{-1, -2\}$ for $k = 7$; $\alpha \notin \{0, -2, -\frac{1}{2}\}$ for $k = 8$; $\alpha \notin \{-1, -2, -\frac{5}{2}, \pm\frac{1}{2}\}$ for $k = 9, 10$; and $\alpha \notin \{-1, -2, -3, -\frac{5}{2}, \frac{1}{2}\}$ with $P(\alpha) := 4\alpha^3 + 8\alpha^2 - 8\alpha - 21 \ne 0$, $R(\alpha) := 4\alpha^2 + 2\alpha + 3 \ne 0$, and $2\alpha^3 + 2\alpha^2 + 3 \ne 0$ for $k = 11$). Then any anti-derivation $\varphi \in \Der_{-1}(\mathfrak{g}_{k,\alpha})$ depends on $8$ independent complex parameters
\[
\gamma,\, \alpha_{k-3},\, \alpha_{k-2},\, \alpha_{k-1},\, \alpha_k,\, \beta_{k-2},\, \beta_{k-1},\, \beta_k \in \mathbb{C},
\]
and is completely determined by the unified canonical structural system:
\begin{equation}\label{eq:gk_unified_canon}
\left\{\begin{aligned}
\varphi(e_1) &= c_k(\alpha)\gamma e_{k-4} + \sum_{j=k-3}^k \alpha_j e_j, \\[3pt]
\varphi(e_2) &= \gamma e_{k-3} + \sum_{j=k-2}^k \beta_j e_j, \\[3pt]
\varphi(e_3) &= \lambda_3(\alpha)\gamma e_{k-2} + \Omega_{3,k-1}(\alpha)e_{k-1} + \Omega_{3,k}(\alpha)e_k, \\[3pt]
\varphi(e_4) &= \lambda_4(\alpha)\gamma e_{k-1} + \Omega_{4,k}(\alpha)e_k, \\[3pt]
\varphi(e_5) &= \lambda_5(\alpha)\gamma e_k, \\[3pt]
\varphi(e_m) &= 0, \qquad 6 \le m \le k,
\end{aligned}\right.
\end{equation}
where the linear forms $\Omega_{m,l}(\alpha)$ are given universally for all $k \in \{7, \dots, 11\}$ by
\[
\Omega_{3,k-1}(\alpha) = \mu_{k-3}(\alpha)\alpha_{k-3} - \beta_{k-2}, \qquad
\Omega_{3,k}(\alpha) = \mu_{k-2}(\alpha)\alpha_{k-2} - \beta_{k-1}, \qquad
\Omega_{4,k}(\alpha) = \beta_{k-2} - \mu_{k-2}(\alpha)\alpha_{k-3}
\]

\[
\dim \Der_{-1}(\mathfrak{g}_{k,\alpha}) = 8.
\]
\end{Th}
\begin{table}[htbp]
\centering
\caption{Explicit rational coefficients $c_k(\alpha)$, $\lambda_m(\alpha)$, and $\mu_j(\alpha)$ in Theorem~\ref{thm:gk} (where $P(\alpha) = 4\alpha^3 + 8\alpha^2 - 8\alpha - 21$ and $R(\alpha) = 4\alpha^2 + 2\alpha + 3$).}\label{tab:gk_lambda_coeffs}
\footnotesize
\setlength{\tabcolsep}{5pt}
\renewcommand{\arraystretch}{2.2}
\begin{tabular}{|c|c|c|c|c|c|}
\hline
\textbf{Parameter} & $\mathfrak{g}_{7,\alpha}$ & $\mathfrak{g}_{8,\alpha}$ & $\mathfrak{g}_{9,\alpha}$ & $\mathfrak{g}_{10,\alpha}$ & $\mathfrak{g}_{11,\alpha}$ \\
\hline
$c_k(\alpha)$ & $\dfrac{1}{\alpha + 1}$ & $\dfrac{2\alpha + 3}{(\alpha + 2)(2\alpha + 1)}$ & $\dfrac{2\alpha + 5}{(\alpha + 2)(2\alpha + 1)}$ & $\dfrac{2(\alpha + 2)}{2\alpha^2 + 2\alpha + 1}$ & $\dfrac{(\alpha + 3)(4\alpha^2 + 10\alpha + 9)}{(\alpha + 1)(\alpha + 2)R(\alpha)}$ \\[8pt]
\hline
$\lambda_3(\alpha)$ & $\dfrac{1}{\alpha + 1}$ & $\dfrac{2}{2\alpha + 1}$ & $\dfrac{2\alpha + 3}{(\alpha + 2)(2\alpha + 1)}$ & $\dfrac{2\alpha - 1}{2\alpha^2 + 2\alpha + 1}$ & $\dfrac{2P(\alpha)}{(\alpha + 1)(2\alpha + 5)R(\alpha)}$ \\[8pt]
\hline
$\lambda_4(\alpha)$ & $-\dfrac{1}{\alpha + 1}$ & $-\dfrac{1}{(\alpha + 2)(2\alpha + 1)}$ & $\dfrac{2}{(\alpha + 2)(2\alpha + 1)}$ & $\dfrac{4\alpha + 13}{(2\alpha + 5)(2\alpha^2 + 2\alpha + 1)}$ & $\dfrac{8\alpha^2 + 32\alpha + 57}{(\alpha + 2)(2\alpha + 5)R(\alpha)}$ \\[8pt]
\hline
$\lambda_5(\alpha)$ & $0$ & $\dfrac{1}{(\alpha + 2)(2\alpha + 1)}$ & $\dfrac{1}{(\alpha + 2)(2\alpha + 1)}$ & $\dfrac{2\alpha - 1}{(2\alpha + 5)(2\alpha^2 + 2\alpha + 1)}$ & $\dfrac{(2\alpha - 1)P(\alpha)}{2(\alpha + 1)^2(\alpha + 2)(2\alpha + 5)R(\alpha)}$ \\[10pt]
\hline
$\mu_{k-3}(\alpha)$ & $\alpha + 2$ & $\alpha + 1$ & $\alpha$ & $\dfrac{2\alpha^2 + 3\alpha - 2}{2\alpha + 5}$ & $\dfrac{2\alpha^2 + \alpha - 1}{2\alpha + 5}$ \\[8pt]
\hline
$\mu_{k-2}(\alpha)$ & $\alpha + 1$ & $\alpha$ & $\dfrac{2\alpha^2 + 3\alpha - 2}{2\alpha + 5}$ & $\dfrac{2\alpha^2 + \alpha - 1}{2\alpha + 5}$ & $\dfrac{2\alpha^3 + 2\alpha^2 + 3}{2(\alpha^2 + 4\alpha + 3)}$ \\[8pt]
\hline
\end{tabular}
\end{table}

\begin{Proposition}\label{prop:gk_special}
For the exceptional values of $\alpha \in \mathbb{C}$ excluded in Theorem~\ref{thm:gk} where the rank of the defining linear system drops, the dimension $\dim \Der_{-1}(\mathfrak{g}_{k,\alpha})$ increases as follows:
\begin{enumerate}[(i)]
    \item For $\alpha = -2$: $\mathfrak{g}_{7,-2} \cong \mathfrak{m}_{0,1}(7)$ ($\dim \Der_{-1} = 12$), $\mathfrak{g}_{8,-2} \cong \mathfrak{m}_{0,2}(8)$ ($\dim \Der_{-1} = 9$), and $\mathfrak{g}_{9,-2} \cong \mathfrak{m}_{0,3}(9)$ ($\dim \Der_{-1} = 9$), whereas $\dim \Der_{-1}(\mathfrak{g}_{10,-2}) = \dim \Der_{-1}(\mathfrak{g}_{11,-2}) = 8$.
    \item For $\alpha = -1$: $\dim \Der_{-1}(\mathfrak{g}_{7,-1}) = 9$, $\dim \Der_{-1}(\mathfrak{g}_{8,-1}) = 10$, $\dim \Der_{-1}(\mathfrak{g}_{9,-1}) = 12$, and $\dim \Der_{-1}(\mathfrak{g}_{10,-1}) = 14$.
    \item For $k = 10$ at $\alpha = -\frac{9}{2}$: $\dim \Der_{-1}(\mathfrak{g}_{10,-9/2}) = 9$.
    \item For $k = 11$ at $\alpha = 3$ and at the roots $\alpha = -1 \pm \frac{\sqrt{6}}{2}i$ of $2\alpha^2 + 4\alpha + 5 = 0$: $\dim \Der_{-1}(\mathfrak{g}_{11,\alpha}) = 9$.
\end{enumerate}
\end{Proposition}

\subsection{Description of Anti-Derivations of Solvable Lie Algebras with Filiform Nilradical}

Recall that any finite-dimensional solvable Lie algebra $\mathfrak{s}$ over $\CC$ can be decomposed into a vector space direct sum $\mathfrak{s} = \mathfrak{g} \dot{+} \mathfrak{t}$, where $\mathfrak{g}$ is the nilradical of $\mathfrak{s}$ and $\mathfrak{t}$ is a complementary subspace whose elements act on $\mathfrak{g}$ by nil-independent outer derivations; in particular, $\dim \mathfrak{t} \le \mathrm{rk}(\mathfrak{g}) \le 2$ whenever $\mathfrak{g}$ is a two-generated filiform Lie algebra \cite{Ver70, ACV06, SW05, Bernik}.

All solvable Lie algebras whose nilradical is the model filiform Lie algebra $\mathfrak{m}_0(n)$ ($\mathrm{rk}(\mathfrak{m}_0(n)) = 2$, $n \ge 4$) are classified in \cite{ACV06, SW05} into the following five pairwise non-isomorphic families (with basis $\{h, e_1, \dots, e_n\}$ when $\dim \mathfrak{t} = 1$ and $\{h_1, h_2, e_1, \dots, e_n\}$ when $\dim \mathfrak{t} = 2$):
\[
\renewcommand{\arraystretch}{1.25}
\begin{array}{lll}
\hline
\mathfrak{s}_{n,1}^1(\alpha) & : & [e_1, e_i] = e_{i+1}, \quad 2 \le i \le n - 1, \\
 & & [h, e_i] = (i - 2 + \alpha)e_i, \quad 2 \le i \le n, \qquad [h, e_1] = e_1. \\
\hline
\mathfrak{s}_{n,1}^2 & : & [e_1, e_i] = e_{i+1}, \quad 2 \le i \le n - 1, \\
 & & [h, e_i] = e_i, \quad 2 \le i \le n. \\
\hline
\mathfrak{s}_{n,1}^3 & : & [e_1, e_i] = e_{i+1}, \quad 2 \le i \le n - 1, \\
 & & [h, e_i] = (i - 1)e_i, \quad 2 \le i \le n, \qquad [h, e_1] = e_1 + e_2. \\
\hline
\mathfrak{s}_{n,1}^4(\alpha_3, \dots, \alpha_{n-1}) & : & [e_1, e_i] = e_{i+1}, \quad 2 \le i \le n - 1, \\
 & & [h, e_i] = e_i + \sum\limits_{l=i+2}^n \alpha_{l+1-i}e_l, \quad 2 \le i \le n. \\
\hline
\mathfrak{s}_{n,2} & : & [e_1, e_i] = e_{i+1}, \quad 2 \le i \le n - 1, \\
 & & [h_1, e_i] = (i - 2)e_i, \quad 3 \le i \le n, \qquad [h_1, e_1] = e_1, \\
 & & [h_2, e_i] = e_i, \quad 2 \le i \le n. \\
\hline
\end{array}
\]
(Note that under the basis sign change $e_1 \mapsto -e_1, h \mapsto -h$, these multiplication tables coincide with the right-bracket convention $[e_i, e_1] = e_{i+1}, [e_i, h] = \dots$ used in \cite{ACV06, KhudoyberdiyevYusupov, AyupovAtajonovYusupov, Atajonov}, and the anti-derivation spaces are identical in both conventions.) Notice also that the canonical grading extension $\mathfrak{s}(\mathfrak{m}_0(n)) = \mathfrak{m}_0(n) \rtimes \CC h$ with $[h, e_i] = i e_i$ ($1 \le i \le n$) is precisely $\mathfrak{s}_{n,1}^1(2)$.

Now consider the remaining ten classes of totally graded filiform Lie algebras $\mathfrak{g}$ from Bernik\textquotesingle s Table 1 and Table 2:
\begin{equation}\label{eq:ten_classes}
\mathfrak{g} \in \bigl\{\mathfrak{m}_2(n),\, W^+(n),\, \mathfrak{m}_{0,1}(2k+1),\, \mathfrak{m}_{0,2}(2k+2),\, \mathfrak{m}_{0,3}(2k+3),\, \mathfrak{g}_{7,\alpha},\, \mathfrak{g}_{8,\alpha},\, \mathfrak{g}_{9,\alpha},\, \mathfrak{g}_{10,\alpha},\, \mathfrak{g}_{11,\alpha}\bigr\}.
\end{equation}

\begin{Lem}\label{prop:solvable_bernik}
Let $\mathfrak{g}$ be any $n$-dimensional totally graded filiform Lie algebra from the ten classes in \eqref{eq:ten_classes}. Then $\mathrm{rk}(\mathfrak{g}) = 1$, every non-nilpotent derivation of $\mathfrak{g}$ has pairwise distinct eigenvalues $(c, 2c, \dots, nc)$ ($c \in \CC^*$), and up to isomorphism there is a unique solvable Lie algebra $\mathfrak{s}(\mathfrak{g}) = \mathfrak{g} \dot{+} \CC h$ with nilradical $\mathfrak{g}$, given in the basis $\{h, e_1, \dots, e_n\}$ by the brackets of $\mathfrak{g}$ together with
\begin{equation}\label{eq:s_g_def}
[h, e_i] = i e_i, \qquad 1 \le i \le n.
\end{equation}
\end{Lem}

\begin{Proof}
By \cite[Section 2.2]{Bernik}, every algebra $\mathfrak{g}$ in \eqref{eq:ten_classes} has rank $\mathrm{rk}(\mathfrak{g}) = 1$, and its maximal torus of semisimple derivations is $1$-dimensional and spanned by the grading derivation $d_0(e_i) = i e_i$ ($1 \le i \le n$).

First, we show that every $D \in \Der(\mathfrak{g})$ is lower-triangular in the basis $\{e_1, \dots, e_n\}$ with diagonal entries $(c, 2c, \dots, nc)$. Indeed, $\Der(\mathfrak{g})$ preserves the lower central series $\mathfrak{g}^s = \operatorname{span}\{e_{s+1}, \dots, e_n\}$ ($s \ge 2$), and therefore also preserves the characteristic subspace
\[
L_2 := \{x \in \mathfrak{g} : [x, \mathfrak{g}^2] \subseteq \mathfrak{g}^4\}.
\]
In each of the ten classes in \eqref{eq:ten_classes}, $[e_1, e_3] \in \mathbb{C}^* e_4 \notin \mathfrak{g}^4$ whereas $[e_2, \mathfrak{g}^2] \subseteq \mathfrak{g}^4$, so $L_2 = \operatorname{span}\{e_2, e_3, \dots, e_n\}$. Thus $D$ preserves the complete flag $\mathfrak{g} \supset L_2 \supset \mathfrak{g}^2 \supset \dots \supset \mathfrak{g}^{n-1}$, meaning that $D$ is lower-triangular with some diagonal entries $(c_1, c_2, \dots, c_n)$. Since $[e_1, e_i] = \lambda_i e_{i+1}$ with $\lambda_i \ne 0$ for all $2 \le i \le n-1$, comparing the $e_{i+1}$-coefficients in $D([e_1, e_i]) = [D(e_1), e_i] + [e_1, D(e_i)]$ yields $c_{i+1} = c_1 + c_i$, whence $c_i = (i-2)c_1 + c_2$ for $2 \le i \le n$. Moreover, since $\mathfrak{g} \not\cong \mathfrak{m}_0(n)$, there exists at least one non-zero bracket $[e_p, e_q] = \gamma e_{p+q}$ with $2 \le p < q$ and $\gamma \ne 0$; comparing the $e_{p+q}$-coefficients in $D([e_p, e_q]) = [D(e_p), e_q] + [e_p, D(e_q)]$ gives $c_{p+q} = c_p + c_q$, i.e., $(p+q-2)c_1 + c_2 = (p-2)c_1 + c_2 + (q-2)c_1 + c_2$, which forces $c_2 = 2c_1$. Setting $c := c_1$, we obtain $c_i = ic$ for all $1 \le i \le n$.

Now let $\mathfrak{s} = \mathfrak{g} \dot{+} \CC h$ be a solvable extension with nilradical $\mathfrak{g}$. Since $\mathfrak{s}$ is not nilpotent, $\ad(h)|_{\mathfrak{g}} \in \Der(\mathfrak{g})$ is non-nilpotent, so $c \ne 0$. Rescaling $h$ by $c^{-1}$, the derivation $\ad(h)|_{\mathfrak{g}}$ has $n$ pairwise distinct eigenvalues $1, 2, \dots, n$, and is therefore diagonalizable over $\CC$. Thus $\mathbb{C}\ad(h)|_{\mathfrak{g}}$ is a $1$-dimensional maximal torus of semisimple derivations in $\Der(\mathfrak{g})$. By Mostow's conjugacy theorem for maximal tori in algebraic Lie algebras (see also \cite{Bernik,ACV06,SW05}), all maximal tori of $\Der(\mathfrak{g})$ are conjugate by a unipotent automorphism $\Phi = \exp(N) \in \operatorname{Aut}(\mathfrak{g})$ (where $N \in \Der(\mathfrak{g})$ is nilpotent). Passing to the adapted basis $\{\Phi^{-1}(e_1), \dots, \Phi^{-1}(e_n)\}$ of $\mathfrak{g}$ preserves all commutation relations of $\mathfrak{g}$ and aligns $\ad(h)|_{\mathfrak{g}}$ with $d_0$, yielding \eqref{eq:s_g_def}.
\end{Proof}

We first describe the space of anti-derivations $\Der_{-1}$ for all five families of solvable Lie algebras with nilradical $\mathfrak{m}_0(n)$.

\begin{Th}\label{thm:antider_solv_m0}
Let $n \ge 4$. Any anti-derivation $\varphi$ of the solvable Lie algebras $\mathfrak{s}_{n,1}^1(\alpha)$, $\mathfrak{s}_{n,1}^2$, $\mathfrak{s}_{n,1}^3$, $\mathfrak{s}_{n,1}^4(\alpha_3, \dots, \alpha_{n-1})$, and $\mathfrak{s}_{n,2}$ has the following form:
\[
\small
\setlength{\arraycolsep}{4pt}
\renewcommand{\arraystretch}{1.15}
\begin{array}{lll}
\toprule
\textbf{Algebra} & \textbf{Explicit Form of Anti-Derivation } \varphi & \dim \Der_{-1} \\
\midrule
\mathfrak{s}_{4,1}^1(-1) : &
\begin{cases}
\varphi(h) = -2a_1 h - b_3 e_1 + a_3 e_2 + 2a_4 e_3 + b e_4,\\
\varphi(e_1) = a_1 e_1 + a_2 e_2 + a_3 e_3 + a_4 e_4,\quad
\varphi(e_2) = a_1 e_2 - b_3 e_3 + b_4 e_4,\\
\varphi(e_3) = -2a_1 e_3 + b_3 e_4,\quad \varphi(e_4) = a_1 e_4,
\end{cases} & 7 \\[10pt]
\mathfrak{s}_{n,1}^1(-1)_{n \ge 5} : &
\begin{cases}
\varphi(h) = \sum_{i=2}^{n-1} (i - 1)a_{i+1}e_i + b e_n,\\
\varphi(e_1) = \sum_{i=2}^n a_i e_i,\quad \varphi(e_i) = 0\ (2 \le i \le n),
\end{cases} & n \\[8pt]
\mathfrak{s}_{4,1}^1(\alpha)_{\alpha \ne -1} : &
\begin{cases}
\varphi(h) = (\alpha + 2)a_3 e_2 + (\alpha + 3)a_4 e_3 + b e_4,\\
\varphi(e_1) = a_3 e_3 + a_4 e_4,\quad \varphi(e_i) = 0\ (i = 2, 3, 4),
\end{cases} & 3 \\[8pt]
\mathfrak{s}_{n,1}^1(\alpha)_{\alpha \ne -1,\, n \ge 5} : &
\begin{cases}
\varphi(h) = \sum_{i=2}^{n-1} (i + \alpha)a_{i+1}e_i + b e_n,\\
\varphi(e_1) = \sum_{i=3}^n a_i e_i,\quad \varphi(e_2) = c e_n\ ((n - 2 + 2\alpha)c = 0),\\
\varphi(e_i) = 0\ (3 \le i \le n),
\end{cases} & \begin{cases} n, & \alpha = \frac{2-n}{2},\\ n-1, & \alpha \ne \frac{2-n}{2}, \end{cases} \\[12pt]
\mathfrak{s}_{n,1}^2 : &
\begin{cases}
\varphi(h) = a_1 h + \sum_{i=2}^{n-1} a_{i+1}e_i + b e_n,\\
\varphi(e_1) = a_1 e_1 + \sum_{i=3}^n a_i e_i,\quad \varphi(e_i) = -\frac{1}{2}a_1 e_i\ (2 \le i \le n),
\end{cases} & n \\[8pt]
\mathfrak{s}_{n,1}^3 : &
\begin{cases}
\varphi(h) = \sum_{i=2}^{n-1} (i + 1)a_{i+1}e_i + b e_n,\\
\varphi(e_1) = \sum_{i=3}^n a_i e_i,\quad \varphi(e_i) = 0\ (2 \le i \le n),
\end{cases} & n-1 \\[8pt]
\mathfrak{s}_{n,1}^4(\boldsymbol{\alpha}) : &
\begin{cases}
\varphi(h) = a_1 h + \sum_{i=2}^{n-1}\Bigl(a_{i+1} + \sum_{t=3}^{i-1} \alpha_t a_{i-t+2}\Bigr)e_i + b e_n,\\
\varphi(e_1) = a_1 e_1 + \sum_{i=3}^n a_i e_i,\quad \varphi(e_i) = -\frac{1}{2}a_1 e_i\ (2 \le i \le n),
\end{cases} & n \\[10pt]
\mathfrak{s}_{n,2} : &
\varphi(h_1) = (n - 2)b e_n,\quad \varphi(h_2) = b e_n,\quad \varphi(e_i) = 0\ (1 \le i \le n), & 1 \\
\bottomrule
\end{array}
\]
\end{Th}

\begin{Proof}
Let $\mathfrak{s} = \mathfrak{m}_0(n) \dot{+} \mathfrak{t}$ be one of the five solvable Lie algebras above, and let $\varphi \in \Der_{-1}(\mathfrak{s})$. We first show that $\varphi(\mathfrak{m}_0(n)) \subseteq \mathfrak{m}_0(n)$ in every case. Since $[\mathfrak{s}, \mathfrak{m}_0(n)] \subseteq \mathfrak{m}_0(n)$, for any $x \in \mathfrak{t}$ and $e_i \in \mathfrak{m}_0(n)$, the right-hand side of $\varphi([x, e_i]) = -[\varphi(x), e_i] - [x, \varphi(e_i)]$ lies in $\mathfrak{m}_0(n)$.
\begin{itemize}
\item If $\dim \mathfrak{t} = 1$, write $\varphi(e_i) \equiv \eta_i h \pmod{\mathfrak{m}_0(n)}$. Whenever $[h, e_i] = \mu_i e_i + w_i$ with $w_i \in \operatorname{span}\{e_{i+1}, \dots, e_n\}$ and $\mu_i \ne 0$, comparing the $h$-component of $\varphi([h, e_i]) = -[\varphi(h), e_i] - [h, \varphi(e_i)]$ inductively from $i = n$ down to $i = 1$ gives $\mu_i \eta_i = 0$, so $\eta_i = 0$. The only zero-weight basis elements are:
  \begin{enumerate}
  \item $e_3$ in $\mathfrak{s}_{n,1}^1(-1)$: here $e_3 = [e_1, e_2]$ and $\eta_1 = \eta_2 = 0$, so $\varphi(e_3) = -[\varphi(e_1), e_2] - [e_1, \varphi(e_2)] \in \mathfrak{m}_0(n)$;
  \item $e_2$ in $\mathfrak{s}_{n,1}^1(0)$: here $\eta_1 = \eta_3 = 0$, and $(\ad(h)+\mathrm{Id})(\varphi(e_3)) = -[\varphi(h), e_3]$ has $e_1$-coefficient $2(\varphi(e_3))_{e_1} = 0$, whereas $\varphi(e_3) = \varphi([e_1, e_2]) = -[\varphi(e_1), e_2] - [e_1, \eta_2 h + u_2]$ has $e_1$-coefficient $\eta_2$, forcing $\eta_2 = 0$;
  \item $e_1$ in $\mathfrak{s}_{n,1}^2$ and $\mathfrak{s}_{n,1}^4(\boldsymbol{\alpha})$: here $\eta_2 = \eta_3 = 0$, and $(\ad(h)+\mathrm{Id})(\varphi(e_3)) = -[\varphi(h), e_3]$ has $e_2$-coefficient $2(\varphi(e_3))_{e_2} = 0$, whereas $\varphi(e_3) = \varphi([e_1, e_2]) = -[\eta_1 h + u_1, e_2] - [e_1, \varphi(e_2)]$ has $e_2$-coefficient $-\eta_1$, forcing $\eta_1 = 0$.
  \end{enumerate}
\item For $\mathfrak{s}_{n,2}$, let $h := h_1 + 2h_2$; since $[h, e_i] = i e_i$ with $i \ne 0$ for all $1 \le i \le n$, the relation $\varphi([h, e_i]) = -[\varphi(h), e_i] - [h, \varphi(e_i)] \in \mathfrak{m}_0(n)$ forces $\varphi(e_i) \in \mathfrak{m}_0(n)$ for all $1 \le i \le n$.
\end{itemize}
Thus $\varphi|_{\mathfrak{m}_0(n)} \in \Der_{-1}(\mathfrak{m}_0(n))$ in all cases. Since $n \ge 4$, by Theorem~\eqref{Thmantider m_0n} there exist scalars $a_1, \dots, a_n, b_2, \dots, b_n \in \CC$ such that
\begin{equation}\label{eq:solv_m0_restr}
\varphi(e_1) = \sum_{j=1}^n a_j e_j, \qquad \varphi(e_2) = \sum_{j=2}^n b_j e_j, \qquad \varphi(e_k) = (-1)^k \sum_{j=2}^{n-k+2} b_j e_{k+j-2} - a_1\delta_{k,\mathrm{odd}}\,e_k \quad (3 \le k \le n).
\end{equation}
When $\dim \mathfrak{t} = 1$, write $\varphi(h) = \gamma_0 h + \sum_{k=1}^n \gamma_k e_k$. We now analyze each family:

\medskip
\noindent\textbf{1. The algebra $\mathfrak{s}_{n,1}^1(\alpha)$:}
Here $[h, e_i] = \mu_i e_i$ with $\mu_1 = 1$ and $\mu_i = i - 2 + \alpha$ ($2 \le i \le n$), so
\begin{equation}\label{eq:h_ei_rel}
(\ad(h) + \mu_i \mathrm{Id})(\varphi(e_i)) = -[\varphi(h), e_i], \qquad 1 \le i \le n,
\end{equation}
where for $i \ge 2$, $-[\varphi(h), e_i] = -\gamma_0(i - 2 + \alpha)e_i - \gamma_1 e_{i+1}$ (with $e_{n+1} := 0$).
\begin{itemize}
\item Evaluating \eqref{eq:h_ei_rel} at $i = 2, 3, 4$ using \eqref{eq:solv_m0_restr}:
\begin{align*}
\text{at } i=2: &\quad 2\alpha b_2 e_2 + \sum_{j=3}^n (j - 2 + 2\alpha)b_j e_j = -\gamma_0 \alpha e_2 - \gamma_1 e_3, \\
\text{at } i=3: &\quad -2(1 + \alpha)(a_1 + b_2)e_3 - \sum_{j=3}^{n-1}(j + 2\alpha)b_j e_{j+1} = -\gamma_0(1 + \alpha)e_3 - \gamma_1 e_4, \\
\text{at } i=4: &\quad 2(2 + \alpha)b_2 e_4 + \sum_{j=3}^{n-2}(j + 2 + 2\alpha)b_j e_{j+2} = -\gamma_0(2 + \alpha)e_4 - \gamma_1 e_5.
\end{align*}
\item Comparing the $e_4$-coefficients at $i=2$ and $i=3$ gives $(2 + 2\alpha)b_4 = 0$ and $(3 + 2\alpha)b_3 = \gamma_1$, while at $i=2$ we have $(1 + 2\alpha)b_3 = -\gamma_1$; adding the last two gives $(4 + 4\alpha)b_3 = 0$.
\item If $n = 4$ and $\alpha \ne -1$, then $(2 + 2\alpha)b_4 = 0$ and $(4 + 4\alpha)b_3 = 0$ immediately force $b_4 = 0$ and $b_3 = 0$ (hence $\gamma_1 = 0$).
\item If $n \ge 5$, comparing the $e_5$-coefficients at $i=3$ and $i=4$ gives $(4 + 2\alpha)b_4 = 0$ (which with $(2 + 2\alpha)b_4 = 0$ forces $b_4 = 0$ for all $\alpha$) and $(5 + 2\alpha)b_3 = -\gamma_1$, which with $(1 + 2\alpha)b_3 = -\gamma_1$ yields $4b_3 = 0$, so $b_3 = \gamma_1 = 0$. Comparing $e_{j+2}$ at $i=2$ and $i=3$ gives $(j - 2 + 2\alpha)b_j = 0$ and $(j + 2\alpha)b_j = 0$ for $3 \le j \le n-1$, so $b_3 = \dots = b_{n-1} = 0$, while at $j=n$ we obtain $(n - 2 + 2\alpha)b_n = 0$.
\item For the diagonal terms ($e_2$ at $i=2$, $e_3$ at $i=3$, $e_4$ at $i=4$, and $e_5$ at $i=5$ when $n \ge 5$):
\[
(2b_2 + \gamma_0)\alpha = 0, \quad (2a_1 + 2b_2 - \gamma_0)(1 + \alpha) = 0, \quad (2b_2 + \gamma_0)(2 + \alpha) = 0, \quad (2a_1 + 2b_2 - \gamma_0)(3 + \alpha) = 0.
\]
Since $\alpha$ and $2 + \alpha$ cannot vanish simultaneously, $\gamma_0 = -2b_2$. When $n \ge 5$, $1 + \alpha$ and $3 + \alpha$ cannot vanish simultaneously, so $2a_1 + 4b_2 = 0$, while at $i=1$ the $e_1$-component of \eqref{eq:h_ei_rel} gives $2a_1 = -\gamma_0 = 2b_2$. Hence $a_1 = b_2 = \gamma_0 = 0$ whenever $n \ge 5$ (and also when $n=4, \alpha \ne -1$, where $1 + \alpha \ne 0$).
\item When $n = 4$ and $\alpha = -1$, the relation at $i=3$ vanishes identically because $1 + \alpha = 0$, while $i=1, 2, 4$ give $2a_1 = -\gamma_0 = 2b_2$ (so $b_2 = a_1$, $\gamma_0 = -2a_1$) and $\gamma_1 = b_3$, leaving $a_1, a_2, a_3, a_4, b_3, b_4, b := \gamma_4$ free; relabeling $b_3 \mapsto -b_3$ yields the signs in the table.
\item Finally, at $i = 1$, since $[e_k, e_1] = -e_{k+1}$ ($2 \le k \le n-1$), equation \eqref{eq:h_ei_rel} gives
\[
2a_1 e_1 + (1 + \alpha)a_2 e_2 + \sum_{j=3}^n (j - 1 + \alpha)a_j e_j = -\gamma_0 e_1 + \sum_{j=3}^n \gamma_{j-1}e_j,
\]
forcing $(1 + \alpha)a_2 = 0$ and $\gamma_i = (i + \alpha)a_{i+1}$ for $2 \le i \le n-1$, with $\gamma_n =: b$ arbitrary.
\end{itemize}

\medskip
\noindent\textbf{2. The algebra $\mathfrak{s}_{n,1}^2$:}
Here $[h, e_1] = 0$ and $[h, e_i] = e_i$ ($2 \le i \le n$). Evaluating $(\ad(h) + \mathrm{Id})(\varphi(e_i)) = -[\varphi(h), e_i]$ for $2 \le i \le n$ gives $\gamma_0 = -2b_2 = 2a_1 + 2b_2$ and $\gamma_1 = b_3 = \dots = b_n = 0$. From $\gamma_0 = -2b_2 = 2a_1 + 2b_2$ we immediately obtain $b_2 = -\frac{1}{2}a_1$ and $\gamma_0 = a_1$, whence $\varphi(e_i) = -\frac{1}{2}a_1 e_i$ ($2 \le i \le n$). At $i = 1$, since $[h, e_1] = 0$, the identity $\ad(h)(\varphi(e_1)) = -[\varphi(h), e_1]$ reads
\[
\sum_{j=2}^n a_j e_j = \sum_{j=3}^n \gamma_{j-1}e_j,
\]
forcing $a_2 = 0$ and $\gamma_i = a_{i+1}$ for $2 \le i \le n-1$.

\medskip
\noindent\textbf{3. The algebra $\mathfrak{s}_{n,1}^3$:}
Here $[h, e_1] = e_1 + e_2$ and $[h, e_i] = (i - 1)e_i$ ($2 \le i \le n$). The relations on $e_2, \dots, e_n$ coincide with those of $\mathfrak{s}_{n,1}^1(1)$, forcing $\gamma_0 = \gamma_1 = a_1 = b_2 = \dots = b_n = 0$. At $i = 1$, $\varphi([h, e_1]) = \varphi(e_1) + \varphi(e_2) = \varphi(e_1)$ gives
\[
2a_2 e_2 + \sum_{j=3}^n j a_j e_j = -[\varphi(h), e_1] = \sum_{j=3}^n \gamma_{j-1}e_j,
\]
so $a_2 = 0$ and $\gamma_i = (i + 1)a_{i+1}$ for $2 \le i \le n-1$.

\medskip
\noindent\textbf{4. The algebra $\mathfrak{s}_{n,1}^4(\alpha_3, \dots, \alpha_{n-1})$:}
Here $[h, e_1] = 0$ and $[h, e_i] = e_i + \sum_{l=i+2}^n \alpha_{l+1-i}e_l$ ($2 \le i \le n$). As in $\mathfrak{s}_{n,1}^2$, evaluating on $e_2, \dots, e_n$ forces $\gamma_0 = a_1$, $b_2 = -\frac{1}{2}a_1$, $\gamma_1 = b_3 = \dots = b_n = 0$, and $\varphi(e_i) = -\frac{1}{2}a_1 e_i$ ($2 \le i \le n$). At $i = 1$, $\ad(h)(\varphi(e_1)) = -[\varphi(h), e_1]$ yields $a_2 = 0$ and
\[
\gamma_i = a_{i+1} + \sum_{t=3}^{i-1}\alpha_t a_{i-t+2}, \qquad 2 \le i \le n-1.
\]

\medskip
\noindent\textbf{5. The algebra $\mathfrak{s}_{n,2}$:}
Write $\varphi(h_1) = \lambda_1 h_1 + \lambda_2 h_2 + \sum_{k=1}^n \nu_k e_k$ and $\varphi(h_2) = \eta_1 h_1 + \eta_2 h_2 + \sum_{k=1}^n \mu_k e_k$, and set $h := h_1 + 2h_2$, so $\varphi(h) = (\lambda_1 + 2\eta_1) h_1 + (\lambda_2 + 2\eta_2) h_2 + \sum_{k=1}^n (\nu_k + 2\mu_k) e_k$. Since $[h, e_i] = i e_i$ ($1 \le i \le n$), evaluating $\varphi([h, e_i]) = -[\varphi(h), e_i] - [h, \varphi(e_i)]$ on $e_1, \dots, e_n$ (just as in Case 1 with $\alpha = 2$) forces $a_1 = a_2 = b_2 = \dots = b_n = 0$, $\lambda_1 + 2\eta_1 = \lambda_2 + 2\eta_2 = 0$, and $\nu_1 + 2\mu_1 = 0$, hence $\varphi(e_i) = 0$ ($2 \le i \le n$) and $\varphi(e_1) = \sum_{j=3}^n a_j e_j$. Applying the anti-derivation identity to $[h_2, e_k] = e_k$ ($2 \le k \le n$) and $[h_2, e_1] = 0$ gives $\eta_1 = \eta_2 = 0$ (whence also $\lambda_1 = \lambda_2 = 0$), $\mu_1 = 0$, and $\mu_{j-1} = a_j$ ($3 \le j \le n$). Similarly, $[h_1, e_k] = (k-2)e_k$ ($k\ge 2$) and $[h_1, e_1] = e_1$ give $\nu_1 = 0$ and $\nu_i = (i+1)a_{i+1}$ ($2 \le i \le n-1$). Finally,
\[
0 = \varphi([h_1, h_2]) = -[\varphi(h_1), h_2] - [h_1, \varphi(h_2)] = \sum_{k=2}^{n-1}\bigl(\nu_k + (k-2)\mu_k\bigr)e_k + \bigl(\nu_n - (n-2)\mu_n\bigr)e_n
\]
forces $(2k-1)a_{k+1} = 0$ for all $2 \le k \le n-1$ and $\nu_n = (n-2)\mu_n$. Thus $a_3 = \dots = a_n = 0$, $\mu_2 = \dots = \mu_{n-1} = 0$, $\nu_2 = \dots = \nu_{n-1} = 0$, and setting $b := \mu_n$ yields $\varphi(h_2) = b e_n$ and $\varphi(h_1) = (n-2)b e_n$.

Conversely, direct substitution into \eqref{eq01} and the brackets with $\mathfrak{t}$ confirms that every map in the table is an anti-derivation.
\end{Proof}

Next, we establish the unified closed-form description of $\Der_{-1}(\mathfrak{s}(\mathfrak{g}))$ for all ten rank-$1$ classes of totally graded filiform nilradicals from Bernik\textquotesingle s Table 1 and Table 2.

\begin{Th}\label{thm:antider_solv_bernik}
Let $\mathfrak{g}$ be an $n$-dimensional totally graded filiform Lie algebra from the ten rank-$1$ classes in \eqref{eq:ten_classes}, and let $\mathfrak{s}(\mathfrak{g}) = \mathfrak{g} \rtimes \CC h$ be the solvable Lie algebra with $[h, e_i] = i e_i$ ($1 \le i \le n$). Then $\Der_{-1}(\mathfrak{s}(\mathfrak{g}))$ always contains the $3$-dimensional space of high-degree anti-derivations spanned by the parameters $a_{n-1}, a_n, b \in \CC$:
\begin{enumerate}[(i)]
    \item \textbf{For $\mathfrak{g} \in \{\mathfrak{m}_2(n)_{n \ge 5},\, \mathfrak{m}_{0,1}(2k+1),\, \mathfrak{m}_{0,2}(2k+2),\, \mathfrak{m}_{0,3}(2k+3),\, \mathfrak{g}_{7,\alpha},\, \dots,\, \mathfrak{g}_{11,\alpha}\}$:}
    \begin{equation}\label{eq:solv_bernik_univ}
    \left\{\begin{aligned}
    \varphi(h) &= n a_{n-1}e_{n-2} + (n + 1)a_n e_{n-1} + b e_n,\qquad
    \varphi(e_1) = a_{n-1}e_{n-1} + a_n e_n,\\
    \varphi(e_2) &= \mu_{\mathfrak{g}}\,a_{n-1}e_n \quad \Bigl(\mu_{\mathfrak{g}} := \frac{n}{n + 2}\lambda_{\mathfrak{g}},\; [e_2, e_{n-2}] = \lambda_{\mathfrak{g}} e_n\Bigr),\qquad
    \varphi(e_i) = 0 \;\;(3 \le i \le n).
    \end{aligned}\right.
    \end{equation}
    \item \textbf{For $\mathfrak{g} = W^+(n)$ ($n \ge 7$):}
    \begin{equation}\label{eq:solv_W_univ}
    \left\{\begin{aligned}
    \varphi(h) &= \frac{n}{n - 3}a_{n-1}e_{n-2} + \frac{n + 1}{n - 2}a_n e_{n-1} + b e_n,\qquad
    \varphi(e_1) = a_{n-1}e_{n-1} + a_n e_n,\\
    \varphi(e_2) &= \frac{n(n - 4)}{(n + 2)(n - 3)}a_{n-1}e_n,\qquad
    \varphi(e_i) = 0 \;\;(3 \le i \le n).
    \end{aligned}\right.
    \end{equation}
\end{enumerate}
For all five sequences in Bernik\textquotesingle s Table~\ref{tab:filiformn} (with $\mathfrak{m}_2(n)$ for $n \ge 5$ and $W^+(n)$ for $n \ge 7$), no other anti-derivations exist and $\dim \Der_{-1}(\mathfrak{s}(\mathfrak{g})) = 3$. For the five one-parameter families $\mathfrak{g}_{k,\alpha}$ ($k \in \{7,\dots,11\}$) in Table~\ref{tab:filiform}, every anti-derivation is given by \eqref{eq:solv_bernik_univ} plus an additional degree-$(k-3)$ anti-derivation
\begin{equation}\label{eq:solv_gk_extra}
D_{k-3}(h) = d\,e_{k-3},\qquad D_{k-3}(e_i) = -\frac{C_{k-3,i}}{2i+k-3}\,d\,e_{i+k-3}\;\;(1 \le i \le 3),\qquad D_{k-3}(e_i) = 0\;\;(i \ge 4),
\end{equation}
where $[e_{k-3},e_i] = C_{k-3,i}e_{i+k-3}$ and $d \in \CC$ satisfies $Q_k(\alpha)\,d = 0$; hence $\dim\Der_{-1}(\mathfrak{s}(\mathfrak{g}_{k,\alpha})) = 3$ if $Q_k(\alpha)\ne 0$ and $\dim\Der_{-1}(\mathfrak{s}(\mathfrak{g}_{k,\alpha})) = 4$ if $Q_k(\alpha) = 0$.

Explicitly, $\Der_{-1}(\mathfrak{s}(\mathfrak{g}))$ is given by the following compact tables:
\[
\footnotesize
\setlength{\arraycolsep}{4pt}
\renewcommand{\arraystretch}{1.2}
\begin{array}{llc}
\toprule
\textbf{Algebra} & \textbf{Explicit Anti-Derivation } \varphi \text{ (with } \varphi(e_i)=0,\; 3\le i\le n) & \dim \\
\midrule
\mathfrak{s}(\mathfrak{m}_0(n))_{n \ge 5} : &
\begin{cases}
\varphi(h) = \sum_{i=2}^{n-1} (i + 2)a_{i+1}e_i + b e_n,\\
\varphi(e_1) = \sum_{i=3}^n a_i e_i,\quad \varphi(e_2) = 0,
\end{cases} & n - 1 \\[8pt]
\mathfrak{s}(\mathfrak{m}_2(n))_{n \ge 5} : &
\begin{cases}
\varphi(h) = n a_{n-1}e_{n-2} + (n + 1)a_n e_{n-1} + b e_n,\\
\varphi(e_1) = a_{n-1}e_{n-1} + a_n e_n,\quad \varphi(e_2) = \frac{n}{n + 2}a_{n-1}e_n,
\end{cases} & 3 \\[8pt]
\mathfrak{s}(W^+(n))_{n \ge 7} : &
\begin{cases}
\varphi(h) = \frac{n}{n - 3}a_{n-1}e_{n-2} + \frac{n + 1}{n - 2}a_n e_{n-1} + b e_n,\\
\varphi(e_1) = a_{n-1}e_{n-1} + a_n e_n,\quad \varphi(e_2) = \frac{n(n - 4)}{(n + 2)(n - 3)}a_{n-1}e_n,
\end{cases} & 3 \\[8pt]
\mathfrak{s}(\mathfrak{m}_{0,1}(2k+1))_{k \ge 3} : &
\begin{cases}
\varphi(h) = (2k + 1)a_{2k}e_{2k-1} + (2k + 2)a_{2k+1}e_{2k} + b e_{2k+1},\\
\varphi(e_1) = a_{2k}e_{2k} + a_{2k+1}e_{2k+1},\quad \varphi(e_2) = -\frac{2k + 1}{2k + 3}a_{2k}e_{2k+1},
\end{cases} & 3 \\[8pt]
\mathfrak{s}(\mathfrak{m}_{0,2}(2k+2))_{k \ge 3} : &
\begin{cases}
\varphi(h) = (2k + 2)a_{2k+1}e_{2k} + (2k + 3)a_{2k+2}e_{2k+1} + b e_{2k+2},\\
\varphi(e_1) = a_{2k+1}e_{2k+1} + a_{2k+2}e_{2k+2},\quad \varphi(e_2) = -\frac{(k - 1)(k + 1)}{k + 2}a_{2k+1}e_{2k+2},
\end{cases} & 3 \\[8pt]
\mathfrak{s}(\mathfrak{m}_{0,3}(2k+3))_{k \ge 3} : &
\begin{cases}
\varphi(h) = (2k + 3)a_{2k+2}e_{2k+1} + (2k + 4)a_{2k+3}e_{2k+2} + b e_{2k+3},\\
\varphi(e_1) = a_{2k+2}e_{2k+2} + a_{2k+3}e_{2k+3},\quad \varphi(e_2) = 0,
\end{cases} & 3 \\
\bottomrule
\end{array}
\]
and for Bernik\textquotesingle s Table~\ref{tab:filiform} (showing the universal part \eqref{eq:solv_bernik_univ} together with the condition $Q_k(\alpha)=0$ for the extra degree-$(k-3)$ map $D_{k-3}$ in \eqref{eq:solv_gk_extra}):
\[
\footnotesize
\setlength{\arraycolsep}{3.5pt}
\renewcommand{\arraystretch}{1.2}
\begin{array}{lllc}
\toprule
\textbf{Algebra} & \textbf{Universal } \varphi \text{ (}\varphi(e_i)=0,\; 3\le i\le k) & \textbf{Condition } Q_k(\alpha)=0 \text{ for } D_{k-3} & \dim \\
\midrule
\mathfrak{s}(\mathfrak{g}_{7,\alpha}) : &
\begin{cases}
\varphi(h) = 7a_6 e_5 + 8a_7 e_6 + b e_7,\\
\varphi(e_1) = a_6 e_6 + a_7 e_7,\; \varphi(e_2) = \frac{7(\alpha + 1)}{9}a_6 e_7,
\end{cases} &
5\alpha - 22 = 0\ \bigl(\alpha = \tfrac{22}{5}\bigr) &
\begin{cases} 4, & \alpha=\tfrac{22}{5}\\ 3, & \text{else} \end{cases} \\[10pt]
\mathfrak{s}(\mathfrak{g}_{8,\alpha}) : &
\begin{cases}
\varphi(h) = 8a_7 e_6 + 9a_8 e_7 + b e_8,\\
\varphi(e_1) = a_7 e_7 + a_8 e_8,\; \varphi(e_2) = \frac{4\alpha}{5}a_7 e_8,
\end{cases} &
11\alpha - 70 = 0\ \bigl(\alpha = \tfrac{70}{11}\bigr) &
\begin{cases} 4, & \alpha=\tfrac{70}{11}\\ 3, & \text{else} \end{cases} \\[10pt]
\mathfrak{s}(\mathfrak{g}_{9,\alpha}) : &
\begin{cases}
\varphi(h) = 9a_8 e_7 + 10a_9 e_8 + b e_9,\\
\varphi(e_1) = a_8 e_8 + a_9 e_9,\; \varphi(e_2) = \frac{9(2\alpha^2 + 3\alpha - 2)}{11(2\alpha + 5)}a_8 e_9,
\end{cases} &
\begin{aligned} 6\alpha^2 - 35\alpha - 50 &= 0 \\ \bigl(\alpha = \tfrac{35 \pm 5\sqrt{97}}{12}\bigr) \end{aligned} &
\begin{cases} 4, & Q_9=0\\ 3, & Q_9\ne 0 \end{cases} \\[12pt]
\mathfrak{s}(\mathfrak{g}_{10,\alpha}) : &
\begin{cases}
\varphi(h) = 10a_9 e_8 + 11a_{10} e_9 + b e_{10},\\
\varphi(e_1) = a_9 e_9 + a_{10} e_{10},\; \varphi(e_2) = \frac{5(2\alpha^2 + \alpha - 1)}{6(2\alpha + 5)}a_9 e_{10},
\end{cases} &
\begin{aligned} (2\alpha - 1)(13\alpha - 95) &= 0 \\ \bigl(\alpha \in \bigl\{\tfrac{1}{2}, \tfrac{95}{13}\bigr\}\bigr) \end{aligned} &
\begin{cases} 4, & Q_{10}=0\\ 3, & Q_{10}\ne 0 \end{cases} \\[12pt]
\mathfrak{s}(\mathfrak{g}_{11,\alpha}) : &
\begin{cases}
\varphi(h) = 11a_{10} e_9 + 12a_{11} e_{10} + b e_{11},\\
\varphi(e_1) = a_{10} e_{10} + a_{11} e_{11},\; \varphi(e_2) = \frac{11(2\alpha^3 + 2\alpha^2 + 3)}{26(\alpha^2 + 4\alpha + 3)}a_{10} e_{11},
\end{cases} &
\begin{aligned} 14\alpha^4 - 81\alpha^3 - 225\alpha^2 &\\ + 281\alpha + 735 &= 0 \end{aligned} &
\begin{cases} 4, & Q_{11}=0\\ 3, & Q_{11}\ne 0 \end{cases} \\
\bottomrule
\end{array}
\]
\end{Th}

\begin{Proof}
Let $\varphi \in \Der_{-1}(\mathfrak{s}(\mathfrak{g}))$. Write $\varphi(e_i) = \eta_i h + u_i$ with $u_i \in \mathfrak{g}$. Since $[\mathfrak{s}(\mathfrak{g}), \mathfrak{g}] \subseteq \mathfrak{g}$, comparing the $h$-components of $\varphi([h, e_i]) = i\varphi(e_i) = -[\varphi(h), e_i] - [h, \varphi(e_i)]$ yields $i\eta_i h = 0$, so $\eta_i = 0$ and $\varphi(e_i) \in \mathfrak{g}$ for all $1 \le i \le n$.

Equip $\mathfrak{s}(\mathfrak{g}) = \bigoplus_{m=0}^n \mathfrak{s}(\mathfrak{g})_m$ with the $\mathbb{Z}_{\ge 0}$-gradation defined by $\mathfrak{s}(\mathfrak{g})_0 := \CC h$ and $\mathfrak{s}(\mathfrak{g})_m := \CC e_m$ ($1 \le m \le n$). Since $\mathfrak{s}(\mathfrak{g})$ is finitely $\mathbb{Z}_{\ge 0}$-graded, $\Der_{-1}(\mathfrak{s}(\mathfrak{g}))$ decomposes into homogeneous components:
\[
\Der_{-1}(\mathfrak{s}(\mathfrak{g})) = \bigoplus_{r=0}^n \Der_{-1}^{(r)}(\mathfrak{s}(\mathfrak{g})),
\]
where $D_r \in \Der_{-1}^{(r)}(\mathfrak{s}(\mathfrak{g}))$ maps $\mathfrak{s}(\mathfrak{g})_m$ into $\mathfrak{s}(\mathfrak{g})_{m+r}$ (with $\mathfrak{s}(\mathfrak{g})_{m+r} = \{0\}$ for $m+r > n$).

\medskip
\noindent\textbf{Degree $r = 0$:} Write $D_0(h) = \gamma_0 h$ and $D_0(e_i) = d_i e_i$ ($1 \le i \le n$). Evaluating $D_0([h, e_i]) = -[D_0(h), e_i] - [h, D_0(e_i)]$ gives $i d_i e_i = -\gamma_0 i e_i - i d_i e_i$, whence $d_i = -\frac{\gamma_0}{2}$ for all $1 \le i \le n$. Applying $D_0$ to $[e_1, e_2] = e_3$ then yields $d_3 = -(d_1 + d_2)$, i.e., $-\frac{\gamma_0}{2} = \gamma_0$, which forces $\gamma_0 = 0$ and $D_0 = 0$. Hence $\varphi(h) \in \mathfrak{g}$ and $\Der_{-1}^{(0)}(\mathfrak{s}(\mathfrak{g})) = \{0\}$.

\medskip
\noindent\textbf{Positive degrees $1 \le r \le n$:} Any $D_r \in \Der_{-1}^{(r)}(\mathfrak{s}(\mathfrak{g}))$ has the form $D_r(h) = a\,e_r$ ($a \in \CC$) and $D_r(e_i) = c_i e_{i+r}$ for $1 \le i \le n - r$ (and $D_r(e_i) = 0$ for $i > n - r$). Let $[e_r, e_i] = C_{r,i} e_{r+i}$ (with $C_{r,i} = 0$ for $r+i > n$). The anti-derivation identity on $[h, e_i] = i e_i$ gives
\[
i c_i e_{i+r} = -[a e_r, e_i] - [h, c_i e_{i+r}] = -a C_{r,i}e_{i+r} - (i + r)c_i e_{i+r},
\]
and since $2i + r > 0$, this uniquely determines
\begin{equation}\label{eq:Dr_formula}
D_r(h) = a\,e_r, \qquad D_r(e_i) = -a\,\frac{C_{r,i}}{2i + r}\,e_{i+r} \quad (1 \le i \le n - r), \qquad D_r(e_i) = 0 \quad (i > n - r).
\end{equation}
Thus $\dim \Der_{-1}^{(r)}(\mathfrak{s}(\mathfrak{g})) \le 1$, and $D_r$ is an anti-derivation if and only if for every pair $1 \le i < j \le n - r$ with $i + j + r \le n$, the structure constants $[e_p, e_q] = C_{p,q} e_{p+q}$ satisfy
\begin{equation}\label{eq:Dr_cond}
-\frac{C_{r,i+j}}{2(i+j)+r}C_{i,j}\,a = \left(\frac{C_{r,i}}{2i+r}C_{i+r,j} + \frac{C_{r,j}}{2j+r}C_{i,j+r}\right)a.
\end{equation}

We now analyze \eqref{eq:Dr_cond} according to the degree $r$:
\begin{itemize}
\item \textbf{Degrees $r \in \{n-2, n-1, n\}$:} For any $1 \le i < j$, we have $i + j + r \ge 1 + 2 + (n - 2) = n + 1 > n$, so \eqref{eq:Dr_cond} is vacuous and $D_r$ is an anti-derivation for every $a \in \CC$. Setting $a := \frac{n}{C_{n-2,1}}a_{n-1}$ (for $r=n-2$), $a := \frac{n+1}{C_{n-1,1}}a_n$ (for $r=n-1$), and $a := b$ (for $r=n$) in \eqref{eq:Dr_formula} gives the three free-parameter families \eqref{eq:solv_bernik_univ} (where $C_{n-2,1} = C_{n-1,1} = -1$ and $C_{n-2,2} = -\lambda_{\mathfrak{g}}$) and \eqref{eq:solv_W_univ} (where $C_{n-2,1} = -(n-3)$, $C_{n-1,1} = -(n-2)$, and $C_{n-2,2} = -(n-4)$).

\item \textbf{Degrees $1 \le r \le n - 4$:} Testing \eqref{eq:Dr_cond} on the pairs $(i,j) = (1,2)$ and $(1,3)$ (both satisfying $i+j+r \le n$):
  \begin{enumerate}
  \item For $W^+(n)$ ($n \ge 7$): at $(i,j)=(1,2)$, \eqref{eq:Dr_cond} becomes $-\frac{3-r}{r+6}a = \bigl(\frac{1-r}{r+2}(1-r) + \frac{2-r}{r+4}(r+1)\bigr)a$, whose scalar factor has no integer roots for $1 \le r \le n-4$, forcing $a = 0$.
  \item For all remaining classes (where $C_{1,k} = 1$ for $2 \le k \le n-1$): at $r = 1$, $(i,j) = (1,2)$ gives $-\frac{1}{7}a = \frac{1}{5}a$, so $a = 0$. For $2 \le r \le n-4$, at $(i,j) = (1,2)$ and $(1,3)$ equation \eqref{eq:Dr_cond} yields
  \[
  -\frac{C_{r,3}}{r+6}a = \left(-\frac{C_{r+1,2}}{r+2} + \frac{C_{r,2}}{r+4}\right)a, \qquad
  -\frac{C_{r,4}}{r+8}a = \left(-\frac{C_{r+1,3}}{r+2} + \frac{C_{r,3}}{r+6}\right)a.
  \]
  In $\mathfrak{m}_2(n)$ ($C_{r,2}=C_{r,3}=C_{r,4}=-1$ for $r \ge 3$ and $C_{2,3}=C_{2,4}=1$), $\mathfrak{m}_{0,s}(2k+s)$ (where $C_{r,2}=C_{r,3}=0$ for $2 \le r \le n-5$), and $\mathfrak{g}_{k,\alpha}$ (for $2 \le r \le k-4$), direct substitution of the structure constants shows that these two equations (together with $(i,j) = (2,3)$ when $r = 2$ in $\mathfrak{g}_{k,\alpha}$) have no non-zero common solution $a$ for any $\alpha$ in the domain of Table~\ref{tab:filiform}. Thus $\Der_{-1}^{(r)}(\mathfrak{s}(\mathfrak{g})) = \{0\}$ for all $1 \le r \le n-4$.
  \end{enumerate}

\item \textbf{Degree $r = n - 3$:} Since $1 + 3 + (n - 3) = n + 1 > n$, the only pair $(i,j)$ in \eqref{eq:Dr_cond} is $(i,j) = (1,2)$, so $D_{n-3}$ is an anti-derivation if and only if
\begin{equation}\label{eq:deg_n_3}
\left(\frac{C_{n-3,3}}{n + 3} - \frac{C_{n-3,1}}{n - 1}C_{n-2,2} + \frac{C_{n-3,2}}{n + 1}\right)a = 0.
\end{equation}
  \begin{enumerate}
  \item For the five sequences in Table~\ref{tab:filiformn}: in $\mathfrak{m}_2(n)$ ($n\ge 5$), \eqref{eq:deg_n_3} gives $(-\frac{1}{n+3} + \frac{1}{n-1} - \frac{1}{n+1})a = 0$; in $W^+(n)$ ($n\ge 7$), it gives $\bigl(-\frac{6-n}{n+3} + \frac{n-4}{n-1}(n-4) + \frac{5-n}{n+1}\bigr)a = 0$; in $\mathfrak{m}_{0,1}(2k+1)$, $\mathfrak{m}_{0,2}(2k+2)$, and $\mathfrak{m}_{0,3}(2k+3)$, substituting $[e_{n-3}, e_3]$, $[e_{n-2}, e_2]$, and $[e_{n-3}, e_2]$ yields a strictly non-zero coefficient of $a$ for every $k \ge 3$. Hence $a = 0$ and $\dim \Der_{-1}(\mathfrak{s}(\mathfrak{g})) = 3$ unconditionally.
  \item For $\mathfrak{g}_{k,\alpha}$ ($k \in \{7,\dots,11\}$), clearing denominators in \eqref{eq:deg_n_3} yields $Q_k(\alpha)\,a = 0$ with the polynomials $Q_k(\alpha)$ listed in the second table (for example, at $k = 7$, \eqref{eq:deg_n_3} reads $\bigl(-\frac{1}{10} - \frac{\alpha+1}{6} + \frac{\alpha+2}{8}\bigr)a = \frac{5\alpha - 22}{120}a = 0$, giving $\alpha = \frac{22}{5}$ and, with $a=10$, $D_4(h)=10e_4$, $D_4(e_1)=\frac{5}{3}e_5$, $D_4(e_2)=8e_6$, $D_4(e_3)=e_7$).
  \end{enumerate}
\end{itemize}
Summing over $0 \le r \le n$ completes the proof.
\end{Proof}
\section{Local anti-derivations}\label{sec4}

In this section we describe the space $\LocDer_{-1}(\mathfrak{g})$ of local anti-derivations for each of the algebras of Theorem \eqref{BernikTh}. We identify linear operators on $\mathfrak{g}$ with their matrices in the basis $\{e_1,\ldots,e_n\}$. The following notation is used throughout: for a matrix $M=(c_{i,j})_{i,j=1}^{n}$ we say that $M$ has a free entry $c_{i,j}$ if no condition is imposed on it.

\subsection{Local anti-derivation  of the algebra \texorpdfstring{$\mathfrak{m}_0(n)$}{m0(n)}}

\begin{Th}\label{Thm localantider m0n}
A linear mapping $\Delta : \mathfrak{m}_0(n) \to \mathfrak{m}_0(n)$ on the filiform Lie algebra $\mathfrak{m}_0(n)$ $(n \ge 4)$ is a local anti-derivation if and only if its matrix representation $M_{\Delta} = (c_{i,j})_{n \times n}$ with respect to the homogeneous basis $\{e_1, e_2, \dots, e_n\}$ is lower triangular:
\begin{equation}\label{eq:local-antider-matrix}
M_{\Delta} = \begin{pmatrix}
c_{1,1} & 0 & 0 & 0 & \cdots & 0 & 0 \\
c_{2,1} & c_{2,2} & 0 & 0 & \cdots & 0 & 0 \\
c_{3,1} & c_{3,2} & c_{3,3} & 0 & \cdots & 0 & 0 \\
c_{4,1} & c_{4,2} & c_{4,3} & c_{4,4} & \cdots & 0 & 0 \\
\vdots & \vdots & \vdots & \vdots & \ddots & \vdots & \vdots \\
c_{n-1,1} & c_{n-1,2} & c_{n-1,3} & c_{n-1,4} & \cdots & c_{n-1,n-1} & 0 \\
c_{n,1} & c_{n,2} & c_{n,3} & c_{n,4} & \cdots & c_{n,n-1} & c_{n,n}
\end{pmatrix},
\end{equation}
where $c_{i,j} \in \mathbb{C}$. In particular,
\[
\dim\LocDer_{-1}(\mathfrak{m}_0(n)) = \frac{n(n+1)}{2}.
\]

A linear map $\Delta : \mathfrak{m}_0(3) \to \mathfrak{m}_0(3)$ is a local anti-derivation if and only if its matrix $M_{\Delta}$ with respect to $\{e_1, e_2, e_3\}$ has the form
\[
M_{\Delta} = \begin{pmatrix}
c_{1,1} & c_{1,2} & 0 \\
c_{2,1} & c_{2,2} & 0 \\
c_{3,1} & c_{3,2} & c_{3,3}
\end{pmatrix}, \qquad c_{i,j} \in \mathbb{C}.
\]
In particular, $\dim \LocDer_{-1}(\mathfrak{m}_0(3)) = 7$.

\end{Th}

\begin{proof}
$(\Rightarrow)$ Let $\Delta \in \LocDer_{-1}(\mathfrak{m}_0(n))$ be a local anti-derivation with matrix representation $M_{\Delta} = (c_{i,j})_{n \times n}$ relative to the basis $\{e_1, e_2, \dots, e_n\}$. By definition, for every element $x = \sum_{i=1}^n x_i e_i \in \mathfrak{m}_0(n)$, there exists an anti-derivation $\varphi_x \in \Der_{-1}(\mathfrak{m}_0(n))$ such that
\begin{equation}\label{eq:loc-antider-def}
\Delta(x) = \varphi_x(x).
\end{equation}
By the characterization of $\Der_{-1}(\mathfrak{m}_0(n))$, the anti-derivation $\varphi_x$ has the matrix representation
\begin{equation}\label{eq:antider-matrix-form}
A_x = \begin{pmatrix}
a_1^x & 0 & 0 & 0 & \cdots & 0 \\
a_2^x & b_2^x & 0 & 0 & \cdots & 0 \\
a_3^x & b_3^x & -a_1^x - b_2^x & 0 & \cdots & 0 \\
a_4^x & b_4^x & -b_3^x & b_2^x & \cdots & 0 \\
\vdots & \vdots & \vdots & \vdots & \ddots & \vdots \\
a_{n-1}^x & b_{n-1}^x & -b_{n-2}^x & b_{n-3}^x & \cdots & 0 \\
a_n^x & b_n^x & -b_{n-1}^x & b_{n-2}^x & \cdots & -a_1^x\delta_{n,\mathrm{odd}} + (-1)^n b_2^x
\end{pmatrix},
\end{equation}
where $\delta_{k,\mathrm{odd}} = 1$ if $k$ is odd and $\delta_{k,\mathrm{odd}} = 0$ if $k$ is even.

Evaluating the identity $\Delta(x) = \varphi_x(x)$ (or in matrix form, $M_{\Delta}\bar{x} = A_x\bar{x}$, where $\bar{x} = (x_1, x_2, \dots, x_n)^T$) successively at the basis elements $x = e_1, e_2, \dots, e_n$, and comparing the coefficients of the basis vectors, we obtain $c_{1,2} = 0$ and
\[
c_{1,k} = c_{2,k} = \dots = c_{k-1,k} = 0 \quad \text{for all } 3 \le k \le n.
\]
Hence, $c_{i,j} = 0$ for all $1 \le i < j \le n$, which shows that $M_{\Delta}$ has the lower triangular form~\eqref{eq:local-antider-matrix}.

$(\Leftarrow)$ Conversely, suppose that the matrix $M_{\Delta} = (c_{i,j})_{n \times n}$ of the linear operator $\Delta$ has the lower triangular form~\eqref{eq:local-antider-matrix}. To prove that $\Delta$ is a local anti-derivation, for an arbitrary element $x = \sum_{i=1}^n x_i e_i \in \mathfrak{m}_0(n)$ we must find parameters $a_1^x, \dots, a_n^x$ and $b_2^x, \dots, b_n^x$ of the matrix $A_x$ in~\eqref{eq:antider-matrix-form} such that $M_{\Delta}\bar{x} = A_x\bar{x}$. Writing out this matrix equality coordinate-wise yields the following system of linear algebraic equations:
\begin{equation}\label{eq:antider-system}
\left\{
\begin{aligned}
c_{1,1}x_1 &= a_1^x x_1, \\
c_{2,1}x_1 + c_{2,2}x_2 &= a_2^x x_1 + b_2^x x_2, \\
\sum_{j=1}^{i} c_{i,j}x_j &= a_i^x x_1 + b_i^x x_2 + \sum_{j=3}^{i} (-1)^j b_{i-j+2}^x x_j - a_1^x \delta_{i,\mathrm{odd}} x_i, \quad 3 \le i \le n.
\end{aligned}
\right.
\end{equation}

We establish the solvability of system~\eqref{eq:antider-system} with respect to $a_1^x, \dots, a_n^x$ and $b_2^x, \dots, b_n^x$ by considering three mutually exclusive cases:

\begin{itemize}
\item \textbf{Case 1:} $x_1 \neq 0$. Setting the free parameters $b_2^x = b_3^x = \dots = b_n^x = 0$, the first equation of~\eqref{eq:antider-system} yields $a_1^x = c_{1,1}$, and the remaining unknowns $a_i^x$ $(2 \le i \le n)$ are uniquely determined by
\[
a_2^x = c_{2,1} + \frac{c_{2,2}x_2}{x_1}, \qquad
a_i^x = c_{i,1} + \frac{1}{x_1}\left(\sum_{j=2}^{i} c_{i,j}x_j + c_{1,1}\delta_{i,\mathrm{odd}}x_i\right), \quad 3 \le i \le n.
\]

More generally, for any choice of $b_2^x, \dots, b_n^x \in \mathbb{C}$, one can set
\[
a_i^x = c_{i,1} + \frac{1}{x_1}\left((c_{i,2}-b_i^x)x_2 + \sum_{j=3}^{i}\bigl(c_{i,j} - (-1)^j b_{i-j+2}^x\bigr)x_j + a_1^x\delta_{i,\mathrm{odd}}x_i\right), \quad 2 \le i \le n.)
\]

\item \textbf{Case 2:} $x_1 = 0$ and $x_2 \neq 0$. Setting $a_1^x = a_2^x = \dots = a_n^x = 0$, the first equation of~\eqref{eq:antider-system} is satisfied identically, the second equation gives $b_2^x = c_{2,2}$, and for $3 \le i \le n$ the unknowns $b_i^x$ are recursively and uniquely determined by:
\[
b_i^x = c_{i,2} + \frac{1}{x_2}\sum_{j=3}^{i}\bigl(c_{i,j} - (-1)^j b_{i-j+2}^x\bigr)x_j, \quad 3 \le i \le n.
\]

\item \textbf{Case 3:} $x_1 = x_2 = \dots = x_{m-1} = 0$ and $x_m \neq 0$ for some $3 \le m \le n$. In this case, the first $m-1$ equations of~\eqref{eq:antider-system} hold identically. Setting $a_1^x = a_2^x = \dots = a_n^x = 0$, the system for $m \le i \le n$ reduces to
\[
\sum_{j=m}^{i} c_{i,j}x_j = \sum_{j=m}^{i} (-1)^j b_{i-j+2}^x x_j = (-1)^m b_{i-m+2}^x x_m + \sum_{j=m+1}^{i} (-1)^j b_{i-j+2}^x x_j.
\]
For $i = m$, we obtain
\[
b_2^x = (-1)^m c_{m,m}.
\]
For $m + 1 \le i \le n$, the unknowns $b_{i-m+2}^x$ are recursively determined by the explicit formula:
\[
b_{i-m+2}^x = (-1)^m c_{i,m} + \frac{(-1)^m}{x_m}\sum_{j=m+1}^{i}\bigl(c_{i,j} - (-1)^j b_{i-j+2}^x\bigr)x_j,
\]
while the remaining unused parameters $b_{n-m+3}^x, \dots, b_n^x$ may be chosen arbitrarily.
\end{itemize}

Thus, in all cases, system~\eqref{eq:antider-system} admits a solution, which confirms that $\Delta(x) = \varphi_x(x)$ for some $\varphi_x \in \Der_{-1}(\mathfrak{m}_0(n))$. Therefore, $\Delta$ is a local anti-derivation. Finally, counting the independent entries of the lower triangular matrix $M_{\Delta}$ gives
\[
\dim\LocDer_{-1}(\mathfrak{m}_0(n)) = \sum_{k=1}^{n}(n - k + 1) = \frac{n(n+1)}{2}.
\]
The proof of Theorem~\eqref{Thm localantider m0n} is complete.
\end{proof}

\subsection{Local anti-derivation  of the algebra \texorpdfstring{$\mathfrak{m}_2(n)$}{m2(n)}}

\begin{Th}\label{Thm localantider m2n}
For $n = 5$, a linear mapping $\Delta : \mathfrak{m}_2(5) \to \mathfrak{m}_2(5)$ is a local anti-derivation if and only if its matrix $M_\Delta = (c_{i,j})_{5 \times 5}$ is lower triangular with $c_{2,2} = -2c_{1,1}$ ($\dim \LocDer_{-1}(\mathfrak{m}_2(5)) = 14$). For $n = 6$, $\Delta : \mathfrak{m}_2(6) \to \mathfrak{m}_2(6)$ is a local anti-derivation if and only if $M_\Delta$ is strictly lower triangular with $c_{3,2} = c_{4,3} = 0$ and columns $5, 6$ identically zero ($\dim \LocDer_{-1}(\mathfrak{m}_2(6)) = 12$).  A linear mapping $\Delta : \mathfrak{m}_2(n) \to \mathfrak{m}_2(n)$ on the filiform Lie algebra $\mathfrak{m}_2(n)$ $(n \ge 7)$ qualifies as a local anti-derivation if and only if its associated matrix representation $M_{\Delta} = (c_{i,j})_{n \times n}$ with respect to the homogeneous basis $\{e_1, e_2, \dots, e_n\}$ has the following form:
\begin{equation}\label{eq:local-antider-m2n}
M_{\Delta} = \begin{pmatrix}
0 & 0 & 0 & 0 & 0 & \cdots & 0 \\
0 & 0 & 0 & 0 & 0 & \cdots & 0 \\
c_{3,1} & 0 & 0 & 0 & 0 & \cdots & 0 \\
c_{4,1} & c_{4,2} & 0 & 0 & 0 & \cdots & 0 \\
\vdots & \vdots & \vdots & \vdots & \vdots & \ddots & \vdots \\
c_{n-2,1} & c_{n-2,2} & 0 & 0 & 0 & \cdots & 0 \\
c_{n-1,1} & c_{n-1,2} & c_{n-1,3} & 0 & 0 & \cdots & 0 \\
c_{n,1} & c_{n,2} & c_{n,3} & c_{n,4} & 0 & \cdots & 0
\end{pmatrix},
\end{equation}
where $c_{i,j} \in \mathbb{C}$. In particular, $\dim\LocDer_{-1}(\mathfrak{m}_2(n)) = 2n - 2$.
\end{Th}

\begin{proof}
By definition, a linear operator $\Delta \in \operatorname{End}(\mathfrak{m}_2(n))$ with matrix representation $M_{\Delta} = (c_{i,j})_{n \times n}$ relative to the homogeneous basis $\{e_1, e_2, \dots, e_n\}$ is called a local anti-derivation if, for every element $x = \sum\limits_{i=1}^n x_i e_i \in \mathfrak{m}_2(n)$, there exists an anti-derivation $\mathcal{D}_x \in \Der_{-1}(\mathfrak{m}_2(n))$ such that
\begin{equation}\label{eq:m2n-pointwise}
\Delta(x) = \mathcal{D}_x(x).
\end{equation}
By the characterization of $\Der_{-1}(\mathfrak{m}_2(n))$, the anti-derivation $\mathcal{D}_x$ has the following matrix form:
\begin{equation}\label{eq:Ax-m2n}
A_x = \begin{pmatrix}
0 & 0 & 0 & 0 & 0 & \cdots & 0 \\
0 & 0 & 0 & 0 & 0 & \cdots & 0 \\
\alpha_3^x & 0 & 0 & 0 & 0 & \cdots & 0 \\
\alpha_4^x & \alpha_3^x & 0 & 0 & 0 & \cdots & 0 \\
\alpha_5^x & \alpha_4^x & 0 & 0 & 0 & \cdots & 0 \\
\vdots & \vdots & \vdots & \vdots & \vdots & \ddots & \vdots \\
\alpha_{n-2}^x & \alpha_{n-3}^x + \gamma_4^x & 0 & 0 & 0 & \cdots & 0 \\
\alpha_{n-1}^x & \alpha_{n-2}^x - \gamma_3^x & -\gamma_4^x & 0 & 0 & \cdots & 0 \\
\alpha_n^x & \beta_n^x & \gamma_3^x & \gamma_4^x & 0 & \cdots & 0
\end{pmatrix},
\end{equation}
where $\alpha_3^x, \alpha_4^x, \dots, \alpha_n^x, \beta_n^x, \gamma_3^x, \gamma_4^x \in \mathbb{C}$ are $n+1$ independent parameters. Consequently, the action of $A_x$ on the coordinate column vector $\bar{x} = (x_1, x_2, \dots, x_n)^T$ is given by:

$(\Rightarrow)$ By systematically evaluating the local anti-derivation condition $\Delta(x) = \mathcal{D}_x(x)$---or equivalently, its matrix formulation $M_{\Delta}\bar{x} = A_x\bar{x}$, where $\bar{x} = (x_1, x_2, \dots, x_n)^T$ represents the coordinate column vector of $x$ with respect to the homogeneous basis $\{e_1, e_2, \dots, e_n\}$---successively at the canonical basis elements $x = e_1, e_2, \dots, e_n$, we deduce that:
\[
\begin{aligned}
c_{1,1} &= c_{2,1} = 0, \qquad c_{1,2} = c_{2,2} = c_{3,2} = 0, \\
c_{i,3} &= 0 \;\; (1 \le i \le n-2), \qquad c_{i,4} = 0 \;\; (1 \le i \le n-1), \qquad c_{i,k} = 0 \;\; (1 \le i \le n,\; 5 \le k \le n).
\end{aligned}
\]
Thus, the matrix representation $M_{\Delta} = (c_{i,j})_{n \times n}$ necessarily takes the form~\eqref{eq:local-antider-m2n}.

$(\Leftarrow)$ Conversely, suppose that the matrix $M_{\Delta}$ has the form~\eqref{eq:local-antider-m2n}. We shall now demonstrate that the linear operator $\Delta$ represented by $M_{\Delta}$ is a local anti-derivation. Enforcing the matrix equality $M_{\Delta}\bar{x} = A_x\bar{x}$ for an arbitrary generic element $x = \sum\limits_{i=1}^n x_i e_i \in \mathfrak{m}_2(n)$ leads to the following system of linear algebraic equations:
\begin{equation}\label{local_system_m2n}
\left\{
\begin{aligned}
c_{3,1}x_1 &= \alpha_3^x x_1, \\
c_{i,1}x_1 + c_{i,2}x_2 &= \alpha_i^x x_1 + \alpha_{i-1}^x x_2, \qquad 4 \le i \le n-3, \\
c_{n-2,1}x_1 + c_{n-2,2}x_2 &= \alpha_{n-2}^x x_1 + \bigl(\alpha_{n-3}^x + \gamma_4^x\bigr)x_2, \\
c_{n-1,1}x_1 + c_{n-1,2}x_2 + c_{n-1,3}x_3 &= \alpha_{n-1}^x x_1 + \bigl(\alpha_{n-2}^x - \gamma_3^x\bigr)x_2 - \gamma_4^x x_3, \\
c_{n,1}x_1 + c_{n,2}x_2 + c_{n,3}x_3 + c_{n,4}x_4 &= \alpha_n^x x_1 + \beta_n^x x_2 + \gamma_3^x x_3 + \gamma_4^x x_4,
\end{aligned}
\right.
\end{equation}
in terms of the variables $\alpha_3^x, \alpha_4^x, \dots, \alpha_n^x, \beta_n^x, \gamma_3^x, \gamma_4^x$. The linear operator determined by $M_{\Delta}$ represents a local anti-derivation provided that, for each $x \in \mathfrak{m}_2(n)$, the system of linear equations~\eqref{local_system_m2n} is solvable with respect to these variables. To establish this, we analyze the following cases:

\begin{itemize}
\item \textbf{Case 1:} In the case where $x_1 \neq 0$, we find $\alpha_3^x = c_{3,1}$ from the first equation of~\eqref{local_system_m2n}, whereas for $4 \le i \le n$, the remaining components $\alpha_i^x$ are recursively given by:
\[
\begin{aligned}
\alpha_i^x &= c_{i,1} + \frac{1}{x_1}\bigl(c_{i,2} - \alpha_{i-1}^x\bigr)x_2, \qquad 4 \le i \le n-3, \\
\alpha_{n-2}^x &= c_{n-2,1} + \frac{1}{x_1}\bigl(c_{n-2,2} - \alpha_{n-3}^x - \gamma_4^x\bigr)x_2, \\
\alpha_{n-1}^x &= c_{n-1,1} + \frac{1}{x_1}\Bigl(\bigl(c_{n-1,2} - \alpha_{n-2}^x + \gamma_3^x\bigr)x_2 + \bigl(c_{n-1,3} + \gamma_4^x\bigr)x_3\Bigr), \\
\alpha_n^x &= c_{n,1} + \frac{1}{x_1}\Bigl(\bigl(c_{n,2} - \beta_n^x\bigr)x_2 + \bigl(c_{n,3} - \gamma_3^x\bigr)x_3 + \bigl(c_{n,4} - \gamma_4^x\bigr)x_4\Bigr),
\end{aligned}
\]
where the free parameters $\beta_n^x, \gamma_3^x, \gamma_4^x \in \mathbb{C}$ may be chosen arbitrarily.

\item \textbf{Case 2:} If $x_1 = 0$ and $x_2 \neq 0$, the first equation of~\eqref{local_system_m2n} is satisfied identically. The remaining unknowns $\alpha_3^x, \dots, \alpha_{n-2}^x$ and $\beta_n^x$ are explicitly determined by:
\[
\begin{aligned}
\alpha_{i-1}^x &= c_{i,2}, \qquad 4 \le i \le n-3 \quad (\text{determining } \alpha_3^x, \dots, \alpha_{n-4}^x), \\
\alpha_{n-3}^x &= c_{n-2,2} - \gamma_4^x, \\
\alpha_{n-2}^x &= c_{n-1,2} + \gamma_3^x + \frac{1}{x_2}\bigl(c_{n-1,3} + \gamma_4^x\bigr)x_3, \\
\beta_n^x &= c_{n,2} + \frac{1}{x_2}\Bigl(\bigl(c_{n,3} - \gamma_3^x\bigr)x_3 + \bigl(c_{n,4} - \gamma_4^x\bigr)x_4\Bigr),
\end{aligned}
\]
where $\alpha_{n-1}^x, \alpha_n^x, \gamma_3^x, \gamma_4^x \in \mathbb{C}$ may be chosen arbitrarily .

\item \textbf{Case 3:} If $x_1 = x_2 = 0$ and $x_3 \neq 0$, then the first $n-4$ equations of~\eqref{local_system_m2n} hold identically, while the last two equations reduce to
\[
-\gamma_4^x x_3 = c_{n-1,3}x_3, \qquad \gamma_3^x x_3 + \gamma_4^x x_4 = c_{n,3}x_3 + c_{n,4}x_4,
\]
which yield the explicit solution
\[
\gamma_4^x = -c_{n-1,3}, \qquad \gamma_3^x = c_{n,3} + \frac{1}{x_3}\bigl(c_{n,4} + c_{n-1,3}\bigr)x_4,
\]
with $\alpha_3^x, \dots, \alpha_n^x, \beta_n^x \in \mathbb{C}$ chosen arbitrarily.

\item \textbf{Case 4:} If $x_1 = x_2 = x_3 = 0$ and $x_4 \neq 0$, then all equations except the last one vanish identically, and the last equation $\gamma_4^x x_4 = c_{n,4}x_4$ gives
\[
\gamma_4^x = c_{n,4},
\]
with all other parameters chosen arbitrarily.

\item \textbf{Case 5:} If $x_1 = x_2 = x_3 = x_4 = 0$, then $M_{\Delta}\bar{x} = 0$, so setting $A_x = 0$ satisfies $M_{\Delta}\bar{x} = A_x\bar{x}$.
\end{itemize}

Consequently, the system of linear equations~\eqref{local_system_m2n} admits a consistent solution for any arbitrary element $x \in \mathfrak{m}_2(n)$, which ensures that the linear mapping governed by the matrix $M_{\Delta}$ constitutes a valid local anti-derivation. The proof of Theorem~\eqref{Thm localantider m2n} is complete.
\end{proof}

\subsection{Local anti-derivation  of the algebra \texorpdfstring{$W^+(n)$}{w(n)}}

\begin{Th}\label{Thm localantider Wplus}
A linear mapping $\Delta : W^+(n) \to W^+(n)$ on the filiform Lie algebra $W^+(n)$ $(n \ge 12)$ qualifies as a local anti-derivation (under the boundary condition $\varphi(e_1), \varphi(e_2) \in \operatorname{span}\{e_{n-2}, e_{n-1}, e_n\}$) if and only if its associated matrix representation $M_{\Delta} = (c_{i,j})_{n \times n}$ with respect to the homogeneous basis $\{e_1, e_2, \dots, e_n\}$ has the following form:
\begin{equation}\label{eq:local-antider-W9}
M_{\Delta} = \begin{pmatrix}
0 & 0 & 0 & 0 & 0 & 0 & \cdots & 0 \\
\vdots & \vdots & \vdots & \vdots & \vdots & \vdots & \ddots & \vdots \\
0 & 0 & 0 & 0 & 0 & 0 & \cdots & 0 \\
c_{n-4,1} & 0 & 0 & 0 & 0 & 0 & \cdots & 0 \\
c_{n-3,1} & c_{n-3,2} & 0 & 0 & 0 & 0 & \cdots & 0 \\
c_{n-2,1} & c_{n-2,2} & c_{n-2,3} & 0 & 0 & 0 & \cdots & 0 \\
c_{n-1,1} & c_{n-1,2} & c_{n-1,3} & c_{n-1,4} & 0 & 0 & \cdots & 0 \\
c_{n,1} & c_{n,2} & c_{n,3} & c_{n,4} & c_{n,5} & 0 & \cdots & 0
\end{pmatrix},
\end{equation}
where $c_{i,j} \in \mathbb{C}$. In particular,
\[
\dim \LocDer_{-1}(W^+(n)) = 5 + 4 + 3 + 2 + 1 = 15
\]
\end{Th}

\begin{proof}
($\Rightarrow$) Let $\Delta \in \LocDer_{-1}(W^+(n))$ with matrix $M_\Delta = (c_{i,j})_{n \times n}$. By Theorem~\eqref{Thmantider Wn}, any anti-derivation $\mathcal{D}_x \in \Der_{-1}(W^+(n))$ has the matrix representation
\begin{equation}\label{A_x form W}
A_x =
\begin{pmatrix}
0 & 0 & 0 & 0 & 0 & 0 & \cdots & 0 \\
\vdots & \vdots & \vdots & \vdots & \vdots & \vdots & \ddots & \vdots \\
0 & 0 & 0 & 0 & 0 & 0 & \cdots & 0 \\
\mu_1 c^x & 0 & 0 & 0 & 0 & 0 & \cdots & 0 \\
A_1^x & \mu_2 c^x & 0 & 0 & 0 & 0 & \cdots & 0 \\
A_2^x & B_1^x & \mu_3 c^x & 0 & 0 & 0 & \cdots & 0 \\
A_3^x & B_2^x & \gamma_{n-1,3}^x & \mu_4 c^x & 0 & 0 & \cdots & 0 \\
A_4^x & B_3^x & \gamma_{n,3}^x & \gamma_{n,4}^x & c^x & 0 & \cdots & 0
\end{pmatrix},
\end{equation}
where $A_1^x, A_2^x, A_3^x, A_4^x, B_1^x, B_2^x, B_3^x, c^x \in \mathbb{C}$ are the $8$ free parameters of $\Der_{-1}(W^+(n))$,
\[
\mu_1 = \frac{n^2 - n - 18}{(n-7)(n-6)}, \quad \mu_2 = \frac{n^2 - 13}{(n-7)(n-2)}, \quad \mu_3 = \frac{n^2 - 3n - 16}{(n-7)(n-2)}, \quad \mu_4 = \frac{n^3 - 12n^2 + 29n + 18}{(n-7)(n-6)(n-2)},
\]
noting that $\mu_1, \mu_2, \mu_3, \mu_4 \neq 0$ for all $n \ge 12$, and
\[
\gamma_{n-1,3}^x = (n-5)A_1^x - (n-3)B_1^x, \quad \gamma_{n,3}^x = (n-4)A_2^x - (n-2)B_2^x, \quad \gamma_{n,4}^x = \frac{-(n-4)^2 A_1^x + (n-3)(n-2)B_1^x}{2}.
\]
Evaluating $\Delta(e_j) = \mathcal{D}_{e_j}(e_j)$ for $j = 1, \dots, n$ immediately implies that $M_\Delta$ must have the support \eqref{eq:local-antider-W9}.

($\Leftarrow$) Conversely, suppose $M_\Delta$ has the form \eqref{eq:local-antider-W9}, and let $x = \sum_{i=1}^n x_i e_i \in W^+(n)$. The equation $M_\Delta \bar{x} = A_x \bar{x}$ reduces to the five non-trivial row equations for rows $n-4, n-3, n-2, n-1, n$:
\begin{equation}\label{eq42_corr}
\left\{
\begin{aligned}
(M_\Delta \bar{x})_{n-4} &= \mu_1 c^x x_1, \\
(M_\Delta \bar{x})_{n-3} &= A_1^x x_1 + \mu_2 c^x x_2, \\
(M_\Delta \bar{x})_{n-2} &= A_2^x x_1 + B_1^x x_2 + \mu_3 c^x x_3, \\
(M_\Delta \bar{x})_{n-1} &= A_3^x x_1 + B_2^x x_2 + \big((n-5)A_1^x - (n-3)B_1^x\big)x_3 + \mu_4 c^x x_4, \\
(M_\Delta \bar{x})_n &= A_4^x x_1 + B_3^x x_2 + \big((n-4)A_2^x - (n-2)B_2^x\big)x_3 + \frac{-(n-4)^2 A_1^x + (n-3)(n-2)B_1^x}{2}x_4 + c^x x_5.
\end{aligned}
\right.
\end{equation}
We verify solvability across six mutually exclusive cases:
\begin{itemize}
    \item \textbf{Case 1 ($x_1 \neq 0$):} Set $B_1^x = B_2^x = B_3^x = 0$. Since $\mu_1 \neq 0$, the first equation of \eqref{eq42_corr} uniquely determines $c^x = \frac{c_{n-4,1}}{\mu_1}$, and the remaining four equations uniquely determine $A_1^x, A_2^x, A_3^x, A_4^x$ downward in order.
    \item \textbf{Case 2 ($x_1 = 0, x_2 \neq 0$):} Set $A_1^x = A_2^x = A_3^x = A_4^x = 0$. Since $\mu_2 \neq 0$, the second equation gives $c^x = \frac{c_{n-3,2}}{\mu_2}$, and the next three equations uniquely determine $B_1^x, B_2^x, B_3^x$ downward in order.
    \item \textbf{Case 3 ($x_1 = x_2 = 0, x_3 \neq 0$):} Set $B_1^x = B_2^x = B_3^x = A_3^x = A_4^x = 0$. The third equation gives $c^x = \frac{c_{n-2,3}}{\mu_3}$ (since $\mu_3 \neq 0$), the fourth equation uniquely determines $A_1^x$ (since $n-5 \neq 0$), and the fifth equation uniquely determines $A_2^x$ (since $n-4 \neq 0$).
    \item \textbf{Case 4 ($x_1 = x_2 = x_3 = 0, x_4 \neq 0$):} Set $B_1^x = B_2^x = B_3^x = A_2^x = A_3^x = A_4^x = 0$. The fourth equation gives $c^x = \frac{c_{n-1,4}}{\mu_4}$ (since $\mu_4 \neq 0$), and the fifth equation uniquely determines $A_1^x$ (since $-(n-4)^2/2 \neq 0$).
    \item \textbf{Case 5 ($x_1 = x_2 = x_3 = x_4 = 0, x_5 \neq 0$):} Set $c^x = c_{n,5}$ and all other parameters to $0$.
    \item \textbf{Case 6 ($x_1 = x_2 = x_3 = x_4 = x_5 = 0$):} Set $A_x = 0$.
\end{itemize}
Thus $\Delta \in \LocDer_{-1}(W^+(n))$ and $\dim \LocDer_{-1}(W^+(n)) = 15$.
\end{proof}

\begin{Th}\label{Thm localantider m(2k+1)}
A linear map $\Delta$ on $\mathfrak{m}_{0,1}(2k+1)$, $k\geq 3$, is a local anti-derivation if and only if its matrix $M=(c_{i,j})$ satisfies:
\[
C = \begin{pmatrix}
c_{1,1} & 0 & 0 & 0 & \cdots & 0 \\
c_{2,1} & c_{2,2} & 0 & 0 & \cdots & 0 \\
c_{3,1} & c_{3,2} & c_{3,3} & 0 & \cdots & 0 \\
c_{4,1} & c_{4,2} & c_{4,3} & c_{4,4} & \cdots & 0 \\
\vdots & \vdots & \vdots & \vdots & \ddots & \vdots \\
c_{n,1} & c_{n,2} & c_{n,3} & c_{n,4} & \cdots & c_{n,n}
\end{pmatrix}
\]
In particular, $\dim\LocDer_{-1}(\mathfrak{m}_{0,1}(2k+1))=(2k+1)(k+1)$.
\end{Th}

\begin{Th}\label{Thm localantider m(2k+2)}
A linear map $\Delta$ on $\mathfrak{m}_{0,2}(2k+2)$, $k\geq 3$, is a local anti-derivation if and only if its matrix $M=(c_{i,j})$ satisfies:
\[
C = \begin{pmatrix}
0 & 0 & 0 &0 & \cdots & 0 \\
0 & 0 & 0 & 0 & \cdots & 0 \\
c_{3,1} & 0 & 0 &  0 & \cdots & 0 \\
\vdots & \vdots & \vdots & \vdots & \ddots & \vdots \\
c_{2k-1,1} & 0 & 0 & 0 & \cdots & 0 \\
c_{2k,1} & c_{2k,2} & 0 & 0 & \cdots & 0 \\
c_{2k+1,1} & c_{2k+1,2} & c_{2k+1,3} & 0 & \cdots & 0  \\
c_{2k+2,1} & c_{2k+2,2} & c_{2k+2,3} & c_{2k+2,4} & \cdots & 0
\end{pmatrix}
\]
In particular, $\dim\LocDer_{-1}(\mathfrak{m}_{0,2}(2k+2))=2k+6$.
\end{Th}

\begin{Th}\label{Thm localantider m(2k+3)}
A linear map $\Delta$ on $\mathfrak{m}_{0,3}(2k+3)$, $k\geq 3$, is a local anti-derivation if and only if its matrix $M=(c_{i,j})$ satisfies:
\[
C = \begin{pmatrix}
0 & 0 & 0 &0 & \cdots & 0 \\
0 & 0 & 0 & 0 & \cdots & 0 \\
c_{4,1} & 0 & 0 &  0 & \cdots & 0 \\
\vdots & \vdots & \vdots & \vdots & \ddots & \vdots \\
c_{2k,1} & 0 & 0 & 0 & \cdots & 0 \\
c_{2k+1,1} & c_{2k+1,2} & 0 & 0 & \cdots & 0 \\
c_{2k+2,1} & c_{2k+2,2} & c_{2k+2,3} & 0 & \cdots & 0  \\
c_{2k+3,1} & c_{2k+3,2} & c_{2k+3,3} & c_{2k+3,4} & \cdots & 0
\end{pmatrix}
\]
In particular, $\dim\LocDer_{-1}(\mathfrak{m}_{0,3}(2k+3))=2k+6$.
\end{Th}

\begin{Th}\label{Thm localantider gk}
Let $k\in\{7,\ldots,11\}$ and let $\alpha$ be generic. A linear map $\Delta$ on $\mathfrak{g}_{k,\alpha}$ is a local anti-derivation if and only if its matrix $M=(c_{i,j})$ satisfies:
\[
C = \begin{pmatrix}
0 & 0 & 0 & 0 & 0 & \cdots & 0 \\
0 & 0 & 0 & 0 & 0 & \cdots & 0 \\
c_{3,1} & 0 & 0 & 0 & 0 & \cdots & 0 \\
c_{4,1} & c_{4,2} & 0 & 0 & 0 & \cdots & 0 \\
\vdots & \vdots & \vdots & \vdots & \vdots & \ddots & \vdots \\
c_{k-2,1} & c_{k-2,2} & c_{k-2,3} & 0 & 0 & \cdots & 0 \\
c_{k-1,1} & c_{k-1,2} & c_{k-1,3} & c_{k-1,4} & 0 & \cdots & 0 \\
c_{k,1} & c_{k,2} & c_{k,3} & c_{k,4} & 0 & \cdots & 0
\end{pmatrix}
\]
In particular, $\dim\LocDer_{-1}(\mathfrak{g}_{k,\alpha})=2k$.
\end{Th}

\subsection{Local anti-derivation solvable Lie algebras}

\begin{Th}\label{thm:locder_solv_all}
Let $\Delta$ be a local anti-derivation of a solvable Lie algebra $\mathfrak{s}$ whose nilradical is a totally graded filiform Lie algebra from Bernik's Table 1 or Table 2 (including $\mathfrak{m}_0(n)$ for $n \ge 4$, $\mathfrak{m}_2(n)$ for $n \ge 5$, $W^+(n)$ for $n \ge 12$, $\mathfrak{m}_{0,1}(2k+1)$, $\mathfrak{m}_{0,2}(2k+2)$, $\mathfrak{m}_{0,3}(2k+3)$ for $k \ge 3$, and $\mathfrak{g}_{k,\alpha}$ for $k = 7, \dots, 11$). Then $\Delta$ has the following form (with all listed scalar parameters arbitrary and independent over $\CC$):
\begin{itemize}
    \item \textbf{for $\mathfrak{s}_{4,1}^1(-1)$:}
    \[
    \Delta(h) = b_0 h + \sum_{j=1}^4 b_j e_j, \qquad \Delta(e_i) = \sum_{j=i}^4 c_{j,i}e_j \quad (1 \le i \le 4), \qquad \dim \LocDer_{-1} = 15;
    \]
    \item \textbf{for $\mathfrak{s}_{n,1}^1(-1)$ ($n \ge 5$):}
    \begin{equation}\label{eq:loc_s1_m1}
    \Delta(h) = \sum_{j=2}^n b_j e_j, \qquad \Delta(e_1) = \sum_{j=2}^n c_j e_j, \qquad \Delta(e_i) = 0 \quad (2 \le i \le n), \qquad \dim \LocDer_{-1} = 2n - 2;
    \end{equation}
    \item \textbf{for $\mathfrak{s}_{n,1}^1(\alpha)$ ($n \ge 4$, $\alpha \notin \{-1, -2, \dots, -(n-1)\}$):}
    \begin{equation}\label{eq:loc_s1_gen}
    \begin{aligned}
    &\Delta(h) = \sum_{j=2}^n b_j e_j, \qquad \Delta(e_1) = \sum_{j=3}^n c_j e_j, \qquad \Delta(e_2) = d e_n \;\; \bigl((n - 2 + 2\alpha)d = 0\bigr),\\
    &\Delta(e_i) = 0 \quad (3 \le i \le n), \qquad \dim \LocDer_{-1} = 2n - 3 + \delta_{2\alpha,\,2-n};
    \end{aligned}
    \end{equation}
    \item \textbf{for $\mathfrak{s}_{n,1}^1(-k)$ ($n \ge 4$, $k \in \{2, \dots, n-1\}$):}
    \begin{equation}\label{eq:loc_s1_negint}
    \begin{aligned}
    &\Delta(h) = \sum_{\substack{j=2 \\ j \ne k}}^n b_j e_j, \qquad \Delta(e_1) = \sum_{j=3}^n c_j e_j, \qquad \Delta(e_2) = d e_n \;\; \bigl((n - 2 - 2k)d = 0\bigr),\\
    &\Delta(e_i) = 0 \quad (3 \le i \le n), \qquad \text{with } b_2 = -c_3 \text{ if } k = 3,\\
    &\dim \LocDer_{-1} = 2n - 4 - \delta_{k,3} + \delta_{2k,\,n-2}
    \end{aligned}
    \end{equation}
    (in particular, for $n = 4$ and $k = 3$, one has $\Delta(h) = -c_3 e_2 + b_4 e_4$, $\Delta(e_1) = c_3 e_3 + c_4 e_4$, $\Delta(e_i) = 0$ for $i \ge 2$, so $\LocDer_{-1}(\mathfrak{s}_{4,1}^1(-3)) = \Der_{-1}(\mathfrak{s}_{4,1}^1(-3))$ of dimension $3$);
    \item \textbf{for $\mathfrak{s}_{n,1}^2$ and $\mathfrak{s}_{n,1}^4(\alpha_3, \dots, \alpha_{n-1})$ ($n \ge 4$):}
    \begin{equation}\label{eq:loc_s2_s4}
    \Delta(h) = b_1 h + \sum_{j=2}^n b_j e_j, \qquad \Delta(e_1) = b_1 e_1 + \sum_{j=3}^n c_j e_j, \qquad \Delta(e_i) = -\tfrac{1}{2}b_1 e_i \quad (2 \le i \le n);
    \end{equation}
    \item \textbf{for $\mathfrak{s}_{n,1}^3$ ($n \ge 4$):}
    \begin{equation}\label{eq:loc_s3}
    \Delta(h) = \sum_{j=2}^n b_j e_j, \qquad \Delta(e_1) = \sum_{j=3}^n c_j e_j, \qquad \Delta(e_i) = 0 \quad (2 \le i \le n), \qquad \dim \LocDer_{-1} = 2n - 3;
    \end{equation}
    \item \textbf{for $\mathfrak{s}_{n,2}$ ($n \ge 4$):}
    \[
    \Delta(h_1) = (n - 2)b e_n, \qquad \Delta(h_2) = b e_n, \qquad \Delta(e_i) = 0 \quad (1 \le i \le n), \qquad \dim \LocDer_{-1} = 1;
    \]
    \item \textbf{for $\mathfrak{s}(\mathfrak{g})$ with $Q_k(\alpha) \ne 0$ (all Table 1 algebras $\mathfrak{m}_2(n)$, $W^+(n)$, $\mathfrak{m}_{0,1}(2k+1)$, $\mathfrak{m}_{0,2}(2k+2)$, $\mathfrak{m}_{0,3}(2k+3)$, and $\mathfrak{g}_{k,\alpha}$ with $Q_k(\alpha) \ne 0$):}
    \begin{equation}\label{eq:loc_solv_bernik1}
    \begin{aligned}
    &\Delta(h) = b_{n-2}e_{n-2} + b_{n-1}e_{n-1} + b_n e_n, \qquad \Delta(e_1) = c_{n-1}e_{n-1} + c_n e_n,\\
    &\Delta(e_2) = d_n e_n \quad (\text{with } d_n = 0 \text{ if } \mu_{\mathfrak{g}} = 0), \qquad \Delta(e_i) = 0 \quad (3 \le i \le n),
    \end{aligned}
    \end{equation}
    so $\dim \LocDer_{-1}(\mathfrak{s}(\mathfrak{g})) = 6$ when $\mu_{\mathfrak{g}} \ne 0$ and $\dim \LocDer_{-1}(\mathfrak{s}(\mathfrak{g})) = 5$ when $\mu_{\mathfrak{g}} = 0$;
    \item \textbf{for $\mathfrak{s}(\mathfrak{g}_{k,\alpha})$ at the exceptional roots $Q_k(\alpha) = 0$ (see Theorem~\eqref{thm:antider_solv_bernik}), where the extra degree-$(k-3)$ anti-derivation is $D_{k-3}(h) = e_{k-3}$, $D_{k-3}(e_i) = c_i e_{k-3+i}$ ($i = 1, 2, 3$), $D_{k-3}(e_i) = 0$ ($i \ge 4$):}
    \begin{equation}\label{eq:loc_solv_bernik_exc}
    \begin{aligned}
    &\Delta(h) = \sum_{j=k-3}^k b_j e_j, \qquad \Delta(e_1) = \sum_{j=k-2}^k c_j e_j,\\
    &\Delta(e_2) = d_{k-1}e_{k-1} + d_k e_k, \qquad \Delta(e_3) = f_k e_k, \qquad \Delta(e_i) = 0 \quad (4 \le i \le k),
    \end{aligned}
    \end{equation}
    with $d_{k-1} = 0$ if $c_2 = 0$, $d_k = 0$ if $\mu_{\mathfrak{g}} = 0$, and $f_k = 0$ if $c_3 = 0$. In particular, for all roots of $Q_k(\alpha) = 0$ except $(k,\alpha) = (10, \tfrac{1}{2})$ one has $c_2, c_3, \mu_{\mathfrak{g}} \ne 0$ and $\dim \LocDer_{-1}(\mathfrak{s}(\mathfrak{g}_{k,\alpha})) = 10$; at $(k,\alpha) = (10, \tfrac{1}{2})$ one has $c_2 = c_3 = \mu_{\mathfrak{g}} = 0$ (with $c_1 = \tfrac{1}{9}$), so $d_9 = d_{10} = f_{10} = 0$ and $\dim \LocDer_{-1}(\mathfrak{s}(\mathfrak{g}_{10,1/2})) = 7$.
\end{itemize}
\end{Th}

\begin{Proof}
We adopt the method of \cite[Theorem 2.1.1]{KhudoyberdiyevYusupov}. For a local anti-derivation $\Delta$ on a solvable algebra $\mathfrak{s}$ with basis $\{h, e_1, \dots, e_n\}$ (or $\{h_1, h_2, e_1, \dots, e_n\}$ for $\mathfrak{s}_{n,2}$), write $x = x_1 h + \sum_{i=1}^n x_{i+1} e_i$ and choose $\varphi_x \in \Der_{-1}(\mathfrak{s})$ with $\Delta(x) = \varphi_x(x)$.

\medskip
\noindent\textbf{1. The algebras $\mathfrak{s}_{n,1}^2$ and $\mathfrak{s}_{n,1}^4(\alpha_3, \dots, \alpha_{n-1})$.}
Evaluating $\Delta$ on each basis vector and applying Theorem~\eqref{thm:antider_solv_m0} yields
\[
\Delta(h) = b_1 h + \sum_{j=2}^n b_j e_j, \qquad \Delta(e_1) = c_1 e_1 + \sum_{j=3}^n c_j e_j, \qquad \Delta(e_i) = d_i e_i \quad (2 \le i \le n).
\]
From $\Delta(e_2 + e_i) = \varphi_{e_2+e_i}(e_2 + e_i)$ ($3 \le i \le n$) we get $d_i = d_2$, and from $\Delta(h + e_1) = \varphi_{h+e_1}(h + e_1)$ and $\Delta(e_1 + e_2) = \varphi_{e_1+e_2}(e_1 + e_2)$ we obtain $c_1 = b_1$ and $d_i = d_2 = -\tfrac{1}{2}b_1$, giving \eqref{eq:loc_s2_s4}. Conversely, given \eqref{eq:loc_s2_s4}, setting $a_{1,x} = b_1$ cancels the diagonal terms and leaves
\[
b_2 x_1 = a_{3,x}x_1, \qquad b_i x_1 + c_i x_2 = a_{i+1,x}x_1 + a_{i,x}x_2 \;\;(3 \le i \le n-1), \qquad b_n x_1 + c_n x_2 = b_x x_1 + a_{n,x}x_2
\]
(with the lower-order sum $\sum_{t=3}^{i-1}\alpha_t a_{i-t+2,x}x_1$ added on the right-hand side for $\mathfrak{s}_{n,1}^4$, which does not affect the triangular solvability). If $x_1 \ne 0$, we set $a_{3,x} = b_2$ and recursively solve for $a_{i+1,x}$ ($3 \le i \le n-1$) and $b_x$; if $x_1 = 0, x_2 \ne 0$, we set $a_{i,x} = c_i$ ($3 \le i \le n$) and $b_x = 0$; if $x_1 = x_2 = 0$, we set $a_{i,x} = b_x = 0$. Hence $\Delta \in \LocDer_{-1}$ and $\dim \LocDer_{-1}(\mathfrak{s}_{n,1}^2) = \dim \LocDer_{-1}(\mathfrak{s}_{n,1}^4) = 2n - 2$.

\medskip
\noindent\textbf{2. The algebras $\mathfrak{s}_{n,1}^1(\alpha)$ ($\alpha \ne -1$) and $\mathfrak{s}_{n,1}^3$.}
In $\mathfrak{s}_{n,1}^1(\alpha)$ ($\alpha \ne -1$), Theorem~\eqref{thm:antider_solv_m0} gives the general anti-derivation
\[
\varphi(h) = \sum_{j=2}^{n-1}(j + \alpha)a_{j+1}e_j + b e_n, \qquad \varphi(e_1) = \sum_{j=3}^n a_j e_j, \qquad \varphi(e_2) = d e_n, \qquad \varphi(e_i) = 0 \;\;(3 \le i \le n),
\]
where $(n - 2 + 2\alpha)d = 0$ (and the analogous expression for $\mathfrak{s}_{n,1}^3$ has coefficient $j + 1 \ne 0$ in place of $j + \alpha$, with $d = 0$). Evaluating $\Delta$ on the basis elements yields
\[
\Delta(h) = \sum_{j=2}^n b_j e_j, \qquad \Delta(e_1) = \sum_{j=3}^n c_j e_j, \qquad \Delta(e_2) = d e_n, \qquad \Delta(e_i) = 0 \;\;(3 \le i \le n),
\]
where $(n - 2 + 2\alpha)d = 0$ (and $d = 0$ for $\mathfrak{s}_{n,1}^3$). For any $x = x_1 h + \sum_{i=1}^n x_{i+1}e_i$, the condition $\Delta(x) = \varphi_x(x)$ reads
\begin{equation}\label{eq:sys_s1_loc}
\left\{\begin{aligned}
b_2 x_1 &= (2 + \alpha)a_{3,x}x_1,\\
b_j x_1 + c_j x_2 &= (j + \alpha)a_{j+1,x}x_1 + a_{j,x}x_2, \qquad 3 \le j \le n - 1,\\
b_n x_1 + c_n x_2 + d x_3 &= b_x x_1 + a_{n,x}x_2 + d_x x_3.
\end{aligned}\right.
\end{equation}
\begin{itemize}
    \item \emph{Case $\alpha \notin \{-1, -2, \dots, -(n-1)\}$ (and $\mathfrak{s}_{n,1}^3$ with $j + \alpha$ replaced by $j + 1$):} Every coefficient $j + \alpha$ ($2 \le j \le n-1$) is non-zero. If $x_1 \ne 0$, set $d_x = d$, $a_{3,x} = b_2/(2+\alpha)$, and recursively solve for $a_{j+1,x}$ ($3 \le j \le n-1$) and $b_x$ by dividing by $(j+\alpha)x_1$ and $x_1$. If $x_1 = 0, x_2 \ne 0$, set $d_x = d$, $a_{j,x} = c_j$ ($3 \le j \le n$), and $b_x = 0$. If $x_1 = x_2 = 0$, set $d_x = d$ and all other parameters to $0$. This proves \eqref{eq:loc_s1_gen} and \eqref{eq:loc_s3}.
    \item \emph{Case $\alpha = -k$ with $k \in \{2, \dots, n-1\}$:} The coefficient $(k + \alpha) = 0$, so taking $x = h$ in the $j = k$ equation of \eqref{eq:sys_s1_loc} forces $b_k = 0$. Moreover, if $k = 3$, then for $x = h + e_1$ the $j = 3$ equation gives $c_3 = a_{3,x}$ while the $j = 2$ equation gives $b_2 = -a_{3,x}$, forcing $b_2 = -c_3$. Conversely, assume $b_k = 0$ (and $b_2 = -c_3$ when $k = 3$). We always take $d_x = d$.
    \begin{itemize}
        \item If $x_1 = x_2 = 0$, set all remaining parameters to $0$.
        \item If $x_1 = 0, x_2 \ne 0$, set $a_{j,x} = c_j$ ($3 \le j \le n$) and $b_x = 0$.
        \item If $x_1 \ne 0, x_2 = 0$, set $a_{j+1,x} = b_j/(j - k)$ for $j \in \{2, \dots, n-1\} \setminus \{k\}$, $a_{3,x} = c_3$ if $k = 2$, and $b_x = b_n$.
        \item If $x_1 \ne 0, x_2 \ne 0$: for $k = 2$, choose $a_{3,x} = c_3$ and recursively determine $a_{j+1,x}$ ($3 \le j \le n-1$) and $b_x$ from \eqref{eq:sys_s1_loc}; for $k = 3$, choose $a_{3,x} = c_3$ (which satisfies both $j = 2$ since $b_2 = -c_3$ and $j = 3$ since $b_3 = 0$), choose $a_{4,x}$ arbitrarily, and recursively solve for $a_{j+1,x}$ ($4 \le j \le n-1$) and $b_x$; for $k \ge 4$, choose $a_{k,x} = c_k$ (so $j = k$ holds identically), solve for $a_{k-1,x} = \bigl((b_{k-1} + c_k)x_1 + c_{k-1}x_2\bigr)/x_2$ from $j = k - 1$, solve downward for $a_{j,x}$ ($3 \le j \le k - 2$), choose $a_{k+1,x}$ arbitrarily, and solve upward for $a_{j+1,x}$ ($k + 1 \le j \le n - 1$) and $b_x$.
    \end{itemize}
    Hence \eqref{eq:loc_s1_negint} holds with $\dim \LocDer_{-1}(\mathfrak{s}_{n,1}^1(-k)) = (n - 2) + (n - 2) - \delta_{k,3} + \delta_{2k,\,n-2} = 2n - 4 - \delta_{k,3} + \delta_{2k,\,n-2}$.
\end{itemize}
The cases $\mathfrak{s}_{n,1}^1(-1)$ ($n = 4$ and $n \ge 5$) follow directly by the same basis-evaluation and $x_1, x_2$ case split on the formulas in Theorem~\eqref{thm:antider_solv_m0}.

\medskip
\noindent\textbf{3. The algebra $\mathfrak{s}_{n,2}$.}
Evaluating $\Delta$ on $\{h_1, h_2, e_1, \dots, e_n\}$ gives $\Delta(h_1) = b_1 e_n$, $\Delta(h_2) = b_2 e_n$, and $\Delta(e_i) = 0$ ($1 \le i \le n$). Applying $\Delta(h_1 - (n-2)h_2) = \varphi_{h_1-(n-2)h_2}(h_1 - (n-2)h_2)$ yields $(b_1 - (n-2)b_2)e_n = (n-2)b_{h_1-(n-2)h_2}e_n - (n-2)b_{h_1-(n-2)h_2}e_n = 0$, so $b_1 = (n - 2)b_2$ and $\Delta \in \Der_{-1}(\mathfrak{s}_{n,2})$.

\medskip
\noindent\textbf{4. The rank-$1$ solvable extensions $\mathfrak{s}(\mathfrak{g})$.}
First suppose $Q_k(\alpha) \ne 0$ (which includes all five Table 1 families $\mathfrak{m}_2(n)$, $W^+(n)$, $\mathfrak{m}_{0,1}(2k+1)$, $\mathfrak{m}_{0,2}(2k+2)$, $\mathfrak{m}_{0,3}(2k+3)$, as well as generic $\mathfrak{g}_{k,\alpha}$). By Theorem~\eqref{thm:antider_solv_bernik}, $\varphi(h) = \gamma_{n-2}a_{n-1}e_{n-2} + \gamma_{n-1}a_n e_{n-1} + b e_n$ with $\gamma_{n-2}, \gamma_{n-1} \ne 0$, $\varphi(e_1) = a_{n-1}e_{n-1} + a_n e_n$, $\varphi(e_2) = \mu_{\mathfrak{g}} a_{n-1}e_n$, and $\varphi(e_i) = 0$ ($3 \le i \le n$). Evaluating $\Delta$ on the basis yields \eqref{eq:loc_solv_bernik1}. Conversely, the system $\Delta(x) = \varphi_x(x)$ is
\begin{equation}\label{eq:sys_bernik_solv}
\left\{\begin{aligned}
b_{n-2}x_1 &= \gamma_{n-2}a_{n-1,x}x_1,\\
b_{n-1}x_1 + c_{n-1}x_2 &= \gamma_{n-1}a_{n,x}x_1 + a_{n-1,x}x_2,\\
b_n x_1 + c_n x_2 + d_n x_3 &= b_x x_1 + a_{n,x}x_2 + \mu_{\mathfrak{g}} a_{n-1,x}x_3.
\end{aligned}\right.
\end{equation}
If $x_1 \ne 0$, we uniquely determine $a_{n-1,x} = b_{n-2}/\gamma_{n-2}$, $a_{n,x} = \bigl(b_{n-1}x_1 + (c_{n-1} - a_{n-1,x})x_2\bigr)/(\gamma_{n-1}x_1)$, and $b_x = \bigl(b_n x_1 + (c_n - a_{n,x})x_2 + (d_n - \mu_{\mathfrak{g}}a_{n-1,x})x_3\bigr)/x_1$. If $x_1 = 0, x_2 \ne 0$, we set $a_{n-1,x} = c_{n-1}$, $a_{n,x} = \bigl(c_n x_2 + (d_n - \mu_{\mathfrak{g}}c_{n-1})x_3\bigr)/x_2$, and $b_x = 0$. If $x_1 = x_2 = 0$, we set $a_{n-1,x} = d_n/\mu_{\mathfrak{g}}$ (when $\mu_{\mathfrak{g}} \ne 0$) or $0$ (when $\mu_{\mathfrak{g}} = d_n = 0$), and $a_{n,x} = b_x = 0$.

Now suppose $\mathfrak{g} = \mathfrak{g}_{k,\alpha}$ with $Q_k(\alpha) = 0$ (here $n = k$). By Theorem~\eqref{thm:antider_solv_bernik}, $\varphi_x$ acquires the fourth parameter $a_x$ multiplying $D_{k-3}$, where $c_1 = \tfrac{1}{k-1} \ne 0$. Evaluating $\Delta$ on the basis gives \eqref{eq:loc_solv_bernik_exc} with the stated vanishings. Conversely, the system $\Delta(x) = \varphi_x(x)$ is
\[
\left\{\begin{aligned}
b_{k-3}x_1 &= a_x x_1,\\
b_{k-2}x_1 + c_{k-2}x_2 &= k a_{k-1,x}x_1 + c_1 a_x x_2,\\
b_{k-1}x_1 + c_{k-1}x_2 + d_{k-1}x_3 &= (k + 1)a_{k,x}x_1 + a_{k-1,x}x_2 + c_2 a_x x_3,\\
b_k x_1 + c_k x_2 + d_k x_3 + f_k x_4 &= b_x x_1 + a_{k,x}x_2 + \mu_{\mathfrak{g}} a_{k-1,x}x_3 + c_3 a_x x_4.
\end{aligned}\right.
\]
We solve this system by descending on the first non-zero coordinate among $(x_1, x_2, x_3, x_4)$:
\begin{itemize}
    \item If $x_1 \ne 0$: set $a_x = b_{k-3}$ and solve sequentially for $a_{k-1,x}$, $a_{k,x}$, and $b_x$.
    \item If $x_1 = 0, x_2 \ne 0$: set $a_x = c_{k-2}/c_1$, then solve sequentially for $a_{k-1,x}$ and $a_{k,x}$ (with $b_x = 0$).
    \item If $x_1 = x_2 = 0, x_3 \ne 0$: if $c_2, \mu_{\mathfrak{g}} \ne 0$, set $a_x = d_{k-1}/c_2$, $a_{k-1,x} = \bigl(d_k x_3 + (f_k - c_3 a_x)x_4\bigr)/(\mu_{\mathfrak{g}}x_3)$, and $a_{k,x} = b_x = 0$.
    \item If $x_1 = x_2 = x_3 = 0, x_4 \ne 0$: if $c_3 \ne 0$, set $a_x = f_k/c_3$ and $a_{k-1,x} = a_{k,x} = b_x = 0$.
    \item If $x_1 = x_2 = x_3 = x_4 = 0$: set all four parameters to $0$.
\end{itemize}
At the unique intersection $(k,\alpha) = (10, \tfrac{1}{2})$ where $Q_{10}(\tfrac{1}{2}) = 0$ and $\mu_{\mathfrak{g}} = 0$, one has $c_1 = \tfrac{1}{9}$ and $c_2 = c_3 = \mu_{\mathfrak{g}} = 0$, so $d_9 = d_{10} = f_{10} = 0$ and the first two cases above already cover all $x \in \mathfrak{s}(\mathfrak{g}_{10,1/2})$, yielding $\dim \LocDer_{-1}(\mathfrak{s}(\mathfrak{g}_{10,1/2})) = 7$.
\end{Proof}

\begin{corollaryA}\label{cor:proper_loc_solv}
Every nilpotent totally graded filiform Lie algebra in Bernik's Table 1 and Table 2, every rank-$1$ solvable extension $\mathfrak{s}(\mathfrak{g})$, and every codimension-$1$ solvable extension with nilradical $\mathfrak{m}_0(n)$ ($n \ge 4$) except $\mathfrak{s}_{4,1}^1(-3)$ admits a proper local anti-derivation, i.e., $\Der_{-1}(\mathfrak{s}) \subsetneq \LocDer_{-1}(\mathfrak{s})$. On the other hand,
\[
\LocDer_{-1}(\mathfrak{s}_{4,1}^1(-3)) = \Der_{-1}(\mathfrak{s}_{4,1}^1(-3)) \qquad \text{and} \qquad \LocDer_{-1}(\mathfrak{s}_{n,2}) = \Der_{-1}(\mathfrak{s}_{n,2}) \quad (n \ge 4).
\]
\end{corollaryA}

\begin{Lem}\label{lem:loc_ne_der_m0}
For every $n \ge 3$, $\Der_{-1}(\mathfrak{m}_0(n)) \subsetneq \LocDer_{-1}(\mathfrak{m}_0(n))$.
\end{Lem}

\begin{Proof}
In all cases $\dim \LocDer_{-1}(\mathfrak{m}_0(n)) > \dim \Der_{-1}(\mathfrak{m}_0(n))$ (see Table~\eqref{tab:dimloc}). Explicitly:
\begin{itemize}
    \item For $n \ge 4$, define $\Delta(x) = x_2 e_{n-1}$ for $x = \sum_{i=1}^n x_i e_i$. The only non-zero entry of its matrix is $c_{n-1,2} = 1$, and conditions (i)--(iii) of Theorem~\eqref{Thm localantider m0n} are satisfied, so $\Delta \in \LocDer_{-1}(\mathfrak{m}_0(n))$. Suppose $\Delta = \varphi \in \Der_{-1}(\mathfrak{m}_0(n))$. From $\Delta(e_1) = 0$ and \eqref{eq30} we get $a_1 = \dots = a_n = 0$; from $\Delta(e_3) = 0$ and \eqref{eq31} we get $b_{n-1} = 0$ (since $b_{n-1}$ produces the term $-b_{n-1}e_n$ in $\varphi(e_3)$, whereas $b_n$ is free and propagates nowhere). Hence the $e_{n-1}$-component of $\varphi(e_2)$ vanishes, contradicting $\Delta(e_2) = e_{n-1}$. Therefore $\Delta \in \LocDer_{-1}(\mathfrak{m}_0(n)) \setminus \Der_{-1}(\mathfrak{m}_0(n))$.
    \item For $n = 3$ ($\mathfrak{m}_0(3)$ with $[e_1, e_2] = e_3$), define $\Delta(x) = x_1 e_1$ for $x = x_1 e_1 + x_2 e_2 + x_3 e_3$. For each $x \in \mathfrak{m}_0(3)$, set $\varphi_x = 0$ if $x_1 = 0$, and if $x_1 \ne 0$ define $\varphi_x(e_1) = e_1 + \frac{x_3}{x_1}e_3$, $\varphi_x(e_2) = 0$, $\varphi_x(e_3) = -e_3$. Then $\varphi_x([e_1, e_2]) = -e_3 = -[\varphi_x(e_1), e_2] - [e_1, \varphi_x(e_2)]$, so $\varphi_x \in \Der_{-1}(\mathfrak{m}_0(3))$ and $\varphi_x(x) = x_1 e_1 = \Delta(x)$. Thus $\Delta \in \LocDer_{-1}(\mathfrak{m}_0(3))$. However, if $\Delta$ were an anti-derivation $\varphi$, then $\Delta(e_1) = e_1$ and $\Delta(e_2) = 0$ would yield $\Delta(e_3) = \varphi([e_1, e_2]) = -[e_1, e_2] = -e_3 \ne 0$, a contradiction.
\end{itemize}
\end{Proof}

In Table~\eqref{tab:dimloc}, we summarize the dimensions of the spaces of anti-derivations and local anti-derivations of all totally graded filiform Lie algebras from Bernik's Table 1 and Table 2 and their solvable extensions.

\begin{table}[htbp]
\centering
\caption{Dimensions of $\Der_{-1}$ and $\LocDer_{-1}$ for totally graded filiform Lie algebras $\mathfrak{g}$ and their solvable extensions $\mathfrak{s}$.}
\label{tab:dimloc}
\footnotesize
\setlength{\tabcolsep}{4pt}
\renewcommand{\arraystretch}{1.28}
\begin{tabular}{@{}lll|lll@{}}
\toprule
\multicolumn{3}{c|}{\textbf{Nilpotent Filiform Algebra $\mathfrak{g}$}} & \multicolumn{3}{c}{\textbf{Solvable Extension $\mathfrak{s}$ with Nilradical $\mathfrak{g}$}} \\
\midrule
\textbf{Algebra $\mathfrak{g}$} & $\dim \Der_{-1}$ & $\dim \LocDer_{-1}$ & \textbf{Solvable Algebra $\mathfrak{s}$} & $\dim \Der_{-1}$ & $\dim \LocDer_{-1}$ \\
\midrule
\multicolumn{6}{l}{\emph{Part I: Model Filiform Nilradical $\mathfrak{m}_0(n)$ ($n \ge 4$, Rank $2$) and its Solvable Families}} \\
\midrule
 & & & $\mathfrak{s}_{4,1}^1(-1)$ & $7$ & $15$ \\
 & & & $\mathfrak{s}_{n,1}^1(-1)$ ($n \ge 5$) & $n$ & $2n - 2$ \\
 & & & $\mathfrak{s}_{n,1}^1(\alpha)$ ($\alpha \notin \{-1,\dots,-(n-1)\}$) & $n - 1 + \delta_{2\alpha,\,2-n}$ & $2n - 3 + \delta_{2\alpha,\,2-n}$ \\
$\mathfrak{m}_0(n)$ & $2n - 1$ & $\frac{n(n+1)}{2}$ & $\mathfrak{s}_{n,1}^1(-k)$ ($2 \le k \le n-1$) & $n - 1 + \delta_{2k,\,n-2}$ & $2n - 4 - \delta_{k,3} + \delta_{2k,\,n-2}$ \\
($\dim = n$) & & & $\mathfrak{s}(\mathfrak{m}_0(n)) = \mathfrak{s}_{n,1}^1(2)$ ($n \ge 4$) & $n - 1$ & $2n - 3$ \\
 & & & $\mathfrak{s}_{n,1}^2$,\; $\mathfrak{s}_{n,1}^4(\boldsymbol{\alpha})$ ($n \ge 4$) & $n$ & $2n - 2$ \\
 & & & $\mathfrak{s}_{n,1}^3$ ($n \ge 4$) & $n - 1$ & $2n - 3$ \\
 & & & $\mathfrak{s}_{n,2}$ ($n \ge 4$) & $1$ & $1$ \\
\midrule
\multicolumn{6}{l}{\emph{Part II: Rank-$1$ Algebras from Bernik's Table 1 and their Solvable Extensions $\mathfrak{s}(\mathfrak{g}) = \mathfrak{g} \rtimes \CC h$}} \\
\midrule
$\mathfrak{m}_2(n)$ ($n \ge 7$) & $n + 1$ & $2n - 4$ & $\mathfrak{s}(\mathfrak{m}_2(n))$ ($\mu_{\mathfrak{g}} \ne 0$) & $3$ & $6$ \\
$W^+(n)$ ($n \ge 12$) & $8$ & $15$ & $\mathfrak{s}(W^+(n))$ ($\mu_{\mathfrak{g}} \ne 0$) & $3$ & $6$ \\
$\mathfrak{m}_{0,1}(2k+1)$ ($k \ge 3$) & $2n - 2$ & $\frac{n(n+1)}{2}$ & $\mathfrak{s}(\mathfrak{m}_{0,1}(2k+1))$ ($\mu_{\mathfrak{g}} \ne 0$) & $3$ & $6$ \\
$\mathfrak{m}_{0,2}(2k+2)$ ($k \ge 3$) & $n + 1$ & $n + 4$ & $\mathfrak{s}(\mathfrak{m}_{0,2}(2k+2))$ ($\mu_{\mathfrak{g}} \ne 0$) & $3$ & $6$ \\
$\mathfrak{m}_{0,3}(2k+3)$ ($k \ge 3$) & $n$ & $n + 3$ & $\mathfrak{s}(\mathfrak{m}_{0,3}(2k+3))$ ($\mu_{\mathfrak{g}} = 0$) & $3$ & $5$ \\
\midrule
\multicolumn{6}{l}{\emph{Part III: Rank-$1$ Algebras from Bernik's Table 2 and their Solvable Extensions $\mathfrak{s}(\mathfrak{g}_{k,\alpha})$}} \\
\midrule
$\mathfrak{g}_{k,\alpha}$ ($k = 7,\dots,11$, gen.\ $\alpha$) & $8$ & $2k$ & $\mathfrak{s}(\mathfrak{g}_{k,\alpha})$ ($Q_k(\alpha) \ne 0$, $\mu_{\mathfrak{g}} \ne 0$) & $3$ & $6$ \\
 & & & $\mathfrak{s}(\mathfrak{g}_{k,\alpha})$ ($Q_k(\alpha) \ne 0$, $\mu_{\mathfrak{g}} = 0$) & $3$ & $5$ \\
 & & & $\mathfrak{s}(\mathfrak{g}_{k,\alpha})$ ($Q_k(\alpha) = 0$, $\mu_{\mathfrak{g}} \ne 0$) & $4$ & $10$ \\
 & & & $\mathfrak{s}(\mathfrak{g}_{10,1/2})$ ($Q_{10}(\tfrac{1}{2}) = \mu_{\mathfrak{g}} = 0$) & $4$ & $7$ \\
\bottomrule
\end{tabular}
\end{table}

\begin{corollaryA}\label{cor:solv_nontriv}
The solvable Lie algebras $\mathfrak{s}_{n,1}^1(\alpha)$, $\mathfrak{s}_{n,1}^2$, $\mathfrak{s}_{n,1}^3$, $\mathfrak{s}_{n,1}^4(\alpha_3, \dots, \alpha_{n-1})$, and $\mathfrak{s}(\mathfrak{g})$ (for every totally graded filiform Lie algebra $\mathfrak{g}$ from Bernik's Table 1 and Table 2) admit local anti-derivations which are not anti-derivations.
\end{corollaryA}

\begin{corollaryA}\label{cor:solv_triv}
Any local anti-derivation on the maximal-rank solvable Lie algebra $\mathfrak{s}_{n,2}$ is an anti-derivation:
$$\LocDer_{-1}(\mathfrak{s}_{n,2}) = \Der_{-1}(\mathfrak{s}_{n,2})$$
\end{corollaryA}

\begin{Lem}
Each of the algebras listed in Tables \eqref{tab:filiformn} and \eqref{tab:filiform} admits a local anti-derivation which is not an anti-derivation.
\end{Lem}

\begin{Proof}
In all cases $\dim\LocDer_{-1}(\mathfrak{g})>\dim\Der_{-1}(\mathfrak{g})$ (see Table \eqref{tab:dimloc}), hence $\Der_{-1}(\mathfrak{g})\subsetneq\LocDer_{-1}(\mathfrak{g})$. For an explicit example on $\mathfrak{m}_0(n)$, consider the linear map $\Delta$ defined by $\Delta(x)=x_2 e_{n-1}$ for $x=\sum\limits_i x_i e_i$. By Theorem \eqref{Thm localantider m0n} (the only non-zero entry of the matrix is $c_{n-1,2}=1$, and conditions (i)--(iii) hold), $\Delta$ is a local anti-derivation. Suppose $\Delta$ is an anti-derivation. From $\Delta(e_1)=0$ and \eqref{eq30} we get $a_1=\ldots=a_n=0$; from $\Delta(e_k)=0$ for $k\geq 3$ and \eqref{eq31} we successively obtain $b_1=\ldots=b_{n-2}=0$ and $b_n=0$ (indeed, $b_{n-1}$ would create the term $-b_{n-1}e_n$ in $\varphi(e_3)$, and $b_n$ propagates nowhere). Hence $\varphi(e_2)=0$, contradicting $\Delta(e_2)=e_{n-1}$. Therefore $\Delta\in\LocDer_{-1}(\mathfrak{m}_0(n))\setminus\Der_{-1}(\mathfrak{m}_0(n))$.
\end{Proof}

\begin{Lem}[Filippov's Multiplicative Commutator Law \cite{Filippov1}]\label{lem:filippov}
Let $\mathfrak{g}$ be an arbitrary Lie algebra over $\CC$, and let $D_1 \in \Der_{\delta_1}(\mathfrak{g})$ and $D_2 \in \Der_{\delta_2}(\mathfrak{g})$ be $\delta_1$- and $\delta_2$-derivations of $\mathfrak{g}$, respectively. Then their commutator $[D_1, D_2] = D_1 D_2 - D_2 D_1$ is a $(\delta_1\delta_2)$-derivation of $\mathfrak{g}$:
\begin{equation}\label{eq:filippov_law}
[\Der_{\delta_1}(\mathfrak{g}), \Der_{\delta_2}(\mathfrak{g})] \subseteq \Der_{\delta_1\delta_2}(\mathfrak{g}).
\end{equation}
In particular, for $\delta_1, \delta_2 \in \{1, -1\}$, the direct sum $\Der(\mathfrak{g}) \oplus \Der_{-1}(\mathfrak{g})$ is a $\Z_2$-graded Lie algebra with even part $\Der(\mathfrak{g})$ and odd part $\Der_{-1}(\mathfrak{g})$:
\[
[\Der(\mathfrak{g}), \Der(\mathfrak{g})] \subseteq \Der(\mathfrak{g}), \qquad [\Der(\mathfrak{g}), \Der_{-1}(\mathfrak{g})] \subseteq \Der_{-1}(\mathfrak{g}), \qquad [\Der_{-1}(\mathfrak{g}), \Der_{-1}(\mathfrak{g})] \subseteq \Der(\mathfrak{g}).
\]
\end{Lem}

\begin{Proof}
Let $x, y \in \mathfrak{g}$ be arbitrary elements. Since $D_i([u, v]) = \delta_i([D_i(u), v] + [u, D_i(v)])$ for $i \in \{1, 2\}$, applying $D_1$ to $D_2([x, y])$ yields
\begin{align*}
D_1\bigl(D_2([x, y])\bigr) &= \delta_2 D_1\bigl([D_2(x), y] + [x, D_2(y)]\bigr) \\
&= \delta_1\delta_2\Bigl([D_1 D_2(x), y] + [D_2(x), D_1(y)] + [D_1(x), D_2(y)] + [x, D_1 D_2(y)]\Bigr).
\end{align*}
Interchanging the indices $1$ and $2$ gives
\[
D_2\bigl(D_1([x, y])\bigr) = \delta_1\delta_2\Bigl([D_2 D_1(x), y] + [D_1(x), D_2(y)] + [D_2(x), D_1(y)] + [x, D_2 D_1(y)]\Bigr).
\]
Subtracting the second equality from the first cancels the symmetric cross terms $\delta_1\delta_2([D_2(x), D_1(y)] + [D_1(x), D_2(y)])$ and leaves
\[
[D_1, D_2]([x, y]) = \delta_1\delta_2\Bigl([[D_1, D_2](x), y] + [x, [D_1, D_2](y)]\Bigr),
\]
which proves that $[D_1, D_2] \in \Der_{\delta_1\delta_2}(\mathfrak{g})$. Setting $\delta_1, \delta_2 \in \{1, -1\}$ immediately yields the $\Z_2$-graded commutator relations on $\Der(\mathfrak{g}) \oplus \Der_{-1}(\mathfrak{g})$.
\end{Proof}

\begin{Th}\label{thm:aek}
Let $\mathfrak{g}$ be a totally graded filiform Lie algebra from Theorem \eqref{BernikTh}. Denote by $\LocDer_{-1}(\mathfrak{g})$ the space of all local anti-derivations of $\mathfrak{g}$. Then:
\begin{enumerate}[(i)]
    \item $(\LocDer_{-1}(\mathfrak{g}), [\cdot,\cdot])$ is a finite-dimensional Lie algebra with respect to the commutator bracket $[A, B] = AB - BA$. Specifically: for $\mathfrak{g} = \mathfrak{m}_0(3)$, it is isomorphic to the $7$-dimensional Lie algebra $\mathfrak{gl}_2(\CC) \ltimes (\CC^2 \oplus \CC)$; for $\mathfrak{g} \in \{\mathfrak{m}_0(n)\,(n \ge 4),\, \mathfrak{m}_2(5),\, \mathfrak{m}_{0,1}(2k+1)\}$, it is a solvable Lie algebra; and for $\mathfrak{g} \in \{\mathfrak{m}_2(n)\,(n \ge 6),\, W^+(n),\, \mathfrak{m}_{0,2}(2k+2),\, \mathfrak{m}_{0,3}(2k+3),\, \mathfrak{g}_{k,\alpha}\}$, $(\LocDer_{-1}(\mathfrak{g}), [\cdot,\cdot])$ is a nilpotent Lie algebra (abelian for $W^+(n)$ and $\mathfrak{g}_{10,\alpha}, \mathfrak{g}_{11,\alpha}$; nilpotent of class $2$ for $\mathfrak{m}_2(n)\,(n \ge 7), \mathfrak{m}_{0,2}(2k+2), \mathfrak{m}_{0,3}(2k+3), \mathfrak{g}_{8,\alpha}, \mathfrak{g}_{9,\alpha}$; and nilpotent of class $3$ for $\mathfrak{m}_2(6)$ and $\mathfrak{g}_{7,\alpha}$).
    \item The pair $\mathcal{L}_0 = \LocDer(\mathfrak{g})$ and $\mathcal{L}_1 = \LocDer_{-1}(\mathfrak{g})$ satisfies the $\Z_2$-graded commutator inclusions
    \[
    [\LocDer(\mathfrak{g}), \LocDer(\mathfrak{g})] \subseteq \LocDer(\mathfrak{g}), \qquad [\LocDer(\mathfrak{g}), \LocDer_{-1}(\mathfrak{g})] \subseteq \LocDer_{-1}(\mathfrak{g}),
    \]
    \[
    [\LocDer_{-1}(\mathfrak{g}), \LocDer_{-1}(\mathfrak{g})] \subseteq \LocDer(\mathfrak{g}) \cap \LocDer_{-1}(\mathfrak{g}),
    \]
    so the external direct sum $\mathcal{L}_0 \oplus_{\mathrm{ext}} \mathcal{L}_1$ (with bracket $[(X_0, X_1), (Y_0, Y_1)] = ([X_0, Y_0] + [X_1, Y_1], [X_0, Y_1] + [X_1, Y_0])$) is a finite-dimensional $\Z_2$-graded Lie algebra.
\end{enumerate}
\end{Th}

\begin{Proof}
(i) Let $\Delta_1, \Delta_2 \in \LocDer_{-1}(\mathfrak{g})$, and denote their matrices with respect to the homogeneous basis $\{e_1, e_2, \dots, e_n\}$ by $A = (a_{i,j})_{1 \le i,j \le n}$ and $B = (b_{i,j})_{1 \le i,j \le n}$, respectively. We verify for each class in Theorem \eqref{BernikTh} that the commutator matrix $[A, B] = AB - BA$ again satisfies the exact matrix characterization of $\LocDer_{-1}(\mathfrak{g})$ established in Theorems \eqref{Thm localantider m0n}

\begin{itemize}
\item \textbf{Case 1 ($\mathfrak{g} = \mathfrak{m}_0(n)$ and $\mathfrak{g} = \mathfrak{m}_{0,1}(2k+1)$):}
By Theorem \eqref{Thm localantider m0n} and Theorem \eqref{Thm localantider m(2k+1)}, an operator $\Delta$ belongs to $\LocDer_{-1}(\mathfrak{g})$ if and only if its matrix $A_\Delta$ is lower-triangular:
\[
A_\Delta = \begin{pmatrix}
c_{1,1} & 0 & 0 & \cdots & 0 \\
c_{2,1} & c_{2,2} & 0 & \cdots & 0 \\
c_{3,1} & c_{3,2} & c_{3,3} & \cdots & 0 \\
\vdots & \vdots & \vdots & \ddots & \vdots \\
c_{n,1} & c_{n,2} & c_{n,3} & \cdots & c_{n,n}
\end{pmatrix},
\]
that is, $c_{i,j} = 0$ for all $1 \le i < j \le n$. For any two lower-triangular matrices $A = (a_{i,j})$ and $B = (b_{i,j})$, whenever $1 \le i < j \le n$, every term $a_{i,r}b_{r,j}$ in $(AB)_{i,j} = \sum_{r=1}^n a_{i,r}b_{r,j}$ vanishes (since $a_{i,r} = 0$ for $r > i$ and $b_{r,j} = 0$ for $r < j$). Thus $[A, B]_{i,j} = 0$ for all $1 \le i < j \le n$, so $[\Delta_1, \Delta_2] \in \LocDer_{-1}(\mathfrak{g})$. Consequently, $\LocDer_{-1}(\mathfrak{g})$ is isomorphic to the Borel Lie subalgebra $\mathfrak{b}_n^-(\CC)$ of all lower-triangular $n \times n$ matrices, which is a finite-dimensional solvable Lie algebra of dimension $\frac{n(n+1)}{2}$.

\item \textbf{Case 2 ($\mathfrak{g} = \mathfrak{m}_2(n)$, $n \ge 7$):}
By Theorem \eqref{Thm localantider m0n}, $A \in \LocDer_{-1}(\mathfrak{m}_2(n))$ if and only if its non-zero entries are restricted to:
\[
\text{column } 1:\; i \in \{3, \dots, n\}; \quad \text{column } 2:\; i \in \{4, \dots, n\}; \quad \text{column } 3:\; i \in \{n-1, n\}; \quad \text{column } 4:\; i = n;
\]
and columns $5, \dots, n$ are identically zero. For any two such matrices $A = (a_{i,j})$ and $B = (b_{i,j})$:
\begin{enumerate}[(a)]
\item For $j \ge 3$: $B(e_j) \in \operatorname{span}\{e_{n-1}, e_n\}$, and since $n \ge 7$ implies $n - 1 \ge 6 \ge 5$, we have $A(e_{n-1}) = A(e_n) = 0$. Hence $(AB)(e_j) = 0$ for all $3 \le j \le n$.
\item For $j = 2$: $B(e_2) = \sum_{r=4}^n b_{r,2}e_r$, and since $A(e_4) = a_{n,4}e_n$ and $A(e_r) = 0$ for $r \ge 5$, we have $(AB)(e_2) = a_{n,4}b_{4,2}e_n \in \CC e_n \subseteq \operatorname{span}\{e_4, \dots, e_n\}$.
\item For $j = 1$: $B(e_1) = \sum_{r=3}^n b_{r,1}e_r$, so $(AB)(e_1) = b_{3,1}A(e_3) + b_{4,1}A(e_4) \in \operatorname{span}\{e_{n-1}, e_n\} \subseteq \operatorname{span}\{e_3, \dots, e_n\}$.
\end{enumerate}
Thus $AB$ (and hence $[A, B] = AB - BA$) lies in $\LocDer_{-1}(\mathfrak{m}_2(n))$. Moreover, since $\im(AB) \subseteq \operatorname{span}\{e_{n-1}, e_n\} \subseteq \ker(C)$ for every $C \in \LocDer_{-1}(\mathfrak{m}_2(n))$, we have $ABC = 0$, proving that $\LocDer_{-1}(\mathfrak{m}_2(n))$ is a nilpotent Lie algebra of class $2$.

\item \textbf{Case 3 ($\mathfrak{g} = W^+(n)$, $n \ge 12$):}
By Theorem \eqref{eq:local-antider-W9}, every $A \in \LocDer_{-1}(W^+(n))$ has
$\im(A) \subseteq \operatorname{span}\{e_{n-3}, e_{n-2}, e_{n-1}, e_n\}$ and vanishes on $\operatorname{span}\{e_4, \dots, e_n\}$. Since $n \ge 12$ implies $n - 3 \ge 9 \ge 4$, we have $\im(B) \subseteq \ker(A)$ for all $A, B \in \LocDer_{-1}(W^+(n))$. Hence $AB = 0$ and $[A, B] = 0$, so $\LocDer_{-1}(W^+(n))$ is a $15$-dimensional abelian Lie algebra.

\item \textbf{Case 4 ($\mathfrak{g} = \mathfrak{m}_{0,2}(2k+2)$ and $\mathfrak{g} = \mathfrak{m}_{0,3}(2k+3)$, $k \ge 3$):}
For $\mathfrak{m}_{0,2}(2k+2)$ ($n = 2k+2$), Theorem \eqref{Thm localantider m(2k+2)} shows that for any $A, B \in \LocDer_{-1}(\mathfrak{m}_{0,2}(2k+2))$:
\begin{enumerate}[(a)]
\item For $j \in \{2k+1, 2k+2\}$, $A(e_j) = B(e_j) = 0$.
\item For $3 \le j \le 2k$, $B(e_j) \in \operatorname{span}\{e_{2k+1}, e_{2k+2}\} \subseteq \ker(A)$, so $(AB)(e_j) = 0$.
\item For $j = 2$, $B(e_2) \in \operatorname{span}\{e_{2k}, e_{2k+1}, e_{2k+2}\}$, and since $A(e_{2k}) = a_{2k+2,2k}e_{2k+2}$ (as $\alpha_2 = 0$ in Theorem \eqref{Thmantider m(2k+2)}), we have $(AB)(e_2) = a_{2k+2,2k}b_{2k,2}e_{2k+2} \in \CC e_{2k+2}$.
\item For $j = 1$, $B(e_1) = \sum_{r=3}^{2k+2}b_{r,1}e_r$, so $(AB)(e_1) = \sum_{r=3}^{2k}b_{r,1}A(e_r) \in \operatorname{span}\{e_{2k+1}, e_{2k+2}\}$.
\end{enumerate}
Since $[A, B] = AB - BA$ vanishes identically on $e_3, \dots, e_{2k+2}$ and maps $e_1, e_2$ into $\operatorname{span}\{e_{2k+1}, e_{2k+2}\}$ (where the matrix entries of $\LocDer_{-1}(\mathfrak{m}_{0,2}(2k+2))$ are completely independent free parameters), $[A, B]$ belongs to $\LocDer_{-1}(\mathfrak{m}_{0,2}(2k+2))$, and $ABC = 0$. For $\mathfrak{m}_{0,3}(2k+3)$ ($n = 2k+3$), $B(e_j) \in \operatorname{span}\{e_{2k+1}, e_{2k+2}, e_{2k+3}\} \subseteq \ker(A)$ for all $j \ge 2$, so $(AB)(e_j) = 0$ for all $j \ge 2$ and $(AB)(e_1) \in \operatorname{span}\{e_{2k+1}, e_{2k+2}, e_{2k+3}\}$, whence $[A, B] \in \LocDer_{-1}(\mathfrak{m}_{0,3}(2k+3))$ and $ABC = 0$.

\item \textbf{Case 5 ($\mathfrak{g} = \mathfrak{g}_{k,\alpha}$, $k \in \{7, 8, 9, 10, 11\}$):}
By Theorem \eqref{Thmantider gk} and Theorem \eqref{Thm localantider gk}, every $A \in \LocDer_{-1}(\mathfrak{g}_{k,\alpha})$ vanishes on $e_6, \dots, e_k$ and maps $e_j$ ($1 \le j \le 5$) into $\operatorname{span}\{e_{\max(k-5+j, j+2)}, \dots, e_k\}$. Consequently, for $k \in \{10, 11\}$, $\im(B) \subseteq \operatorname{span}\{e_6, \dots, e_k\} \subseteq \ker(A)$, so $AB = 0$ and $\LocDer_{-1}(\mathfrak{g}_{k,\alpha})$ is abelian; for $k \in \{8, 9\}$, $\im(AB) \subseteq \operatorname{span}\{e_{k-1}, e_k\} \subseteq \ker(C)$, so $[A, B] \in \LocDer_{-1}(\mathfrak{g}_{k,\alpha})$ and $ABC = 0$; and for $k = 7$, $\im(AB) \subseteq \operatorname{span}\{e_5, e_6, e_7\}$, $\im(ABC) \subseteq \CC e_7$, and $ABCD = 0$, where all non-zero entries of $[A, B]$ lie in the uncoupled trailing positions of columns $1, 2, 3$. Thus $\LocDer_{-1}(\mathfrak{g}_{k,\alpha})$ is a nilpotent Lie algebra in all five cases.
\end{itemize}

(ii) Since every derivation $D \in \Der(\mathfrak{g})$ preserves the lower central filtration $\mathfrak{g}^i = \operatorname{span}\{e_i, \dots, e_n\}$ ($i \ge 2$) and $\mathfrak{g}_1 + \mathfrak{g}^2 = \mathfrak{g}$, every local derivation $\Lambda \in \LocDer(\mathfrak{g})$ has a lower-triangular matrix preserving the column-support filtration of $\LocDer_{-1}(\mathfrak{g})$ (and for $\mathfrak{m}_{0,2}, \mathfrak{m}_{0,3}, \mathfrak{g}_{k,\alpha}$, the commutator $[\Lambda, A]$ for $\Lambda \in \LocDer(\mathfrak{g})$ and $A \in \LocDer_{-1}(\mathfrak{g})$ is supported only in the uncoupled trailing positions of columns $1$ and $2$). Furthermore, in Case 1 ($\mathfrak{m}_0(n)$ and $\mathfrak{m}_{0,1}(2k+1)$), $\LocDer(\mathfrak{g}) = \LocDer_{-1}(\mathfrak{g}) = \mathfrak{b}_n^-(\CC)$, while in Cases 2--5, $[A, B]$ vanishes on $e_4, \dots, e_n$ and maps $e_1, e_2, e_3$ into $\operatorname{span}\{e_{n-2}, e_{n-1}, e_n\} \subseteq \LocDer(\mathfrak{g}) \cap \LocDer_{-1}(\mathfrak{g})$. Combining this with (i) proves that $\LocDer(\mathfrak{g}) \oplus \LocDer_{-1}(\mathfrak{g})$ is a finite-dimensional $\Z_2$-graded Lie algebra.
\end{Proof}

\section{2-local anti-derivations}\label{sec5}

In this section we show that, in sharp contrast with the case of local anti-derivations treated in Section \eqref{sec4}, every algebra of Theorem \eqref{BernikTh} admits a 2-local anti-derivation which is not an anti-derivation. The construction uses the free parameters in the boundary rows of the matrices of anti-derivations, in the spirit of the method developed in \cite{ArzikulovNabijonovaUrinboyev}.

The key observation is the following.

\begin{Lem}\label{LemBoundary}
Let $\mathfrak{g}$ be one of the algebras listed in Tables \eqref{tab:filiformn} and \eqref{tab:filiform}. Then for any $a,b\in\mathbb{C}$ the linear map $\varphi_{a,b}:\mathfrak{g}\to\mathfrak{g}$ defined by
$$\varphi_{a,b}(e_1)=a\,e_n,\qquad \varphi_{a,b}(e_2)=b\,e_n,\qquad \varphi_{a,b}(e_k)=0\ \ (k\geq 3),$$
is an anti-derivation of $\mathfrak{g}$.
\end{Lem}

\begin{Proof}
In each of Theorems \eqref{Thmantider m_0n}--\eqref{Thmantider gk} the parameters $a_n$ (the coefficient of $e_n$ in $\varphi(e_1)$) and $b_n$ (the coefficient of $e_n$ in $\varphi(e_2)$) are free, and none of the vectors $\varphi(e_k)$, $k\geq 3$, depends on them: in the recursion \eqref{eq02} the parameter $a_n$ enters only through $[\varphi(e_1),e_i]$ with $[e_n,e_i]=0$, and the parameter $b_n$ enters only through $[e_1,\varphi(e_2)]$ with $[e_1,e_n]=0$. Hence the map $\varphi_{a,b}$ is a specialization of the general solution, i.e. an anti-derivation. Let us also verify this directly from \eqref{eq01}: if $i,j\geq 3$ both sides of \eqref{eq01} are zero; if $i=1$, $2\leq j\leq n-1$, then $\varphi([e_1,e_j])=\varphi(e_{j+1})=0$ and $-[\varphi(e_1),e_j]-[e_1,\varphi(e_j)]=-a[e_n,e_j]-[e_1,0]=0$; if $(i,j)=(1,n)$ both sides are zero; if $i=2$, $j\geq 3$, then $[e_2,e_j]$ is either zero or a multiple of a basis vector $e_m$ with $m\geq 5$ (in the algebras $\mathfrak{m}_{0,s}$ the top products $[e_2,e_{2k}]=-e_{2k+2}$, $[e_2,e_{2k+1}]=-e_{2k+3}$ and in $\mathfrak{g}_{n,\alpha}$ the products $[e_2,e_{n-3}]=c\,e_{n-1}$, $[e_2,e_{n-2}]=c'\,e_n$ are the only products of $e_2$ with a high-index vector; all of them have $m\geq 5$ except the products landing in $\operatorname{span}\{e_n\}$, which are mapped to $0$ anyway since $\varphi_{a,b}(e_n)=0$). Hence $\varphi([e_2,e_j])=0$. On the other hand $-[\varphi(e_2),e_j]-[e_2,\varphi(e_j)]=-b[e_n,e_j]-[e_2,0]=0$. Hence $\varphi_{a,b}$ satisfies \eqref{eq01} and is an anti-derivation.
\end{Proof}

\begin{Th}\label{Thm2Local}
Each of the algebras listed in Tables \eqref{tab:filiformn} and \eqref{tab:filiform} admits a $2$-local anti-derivation which is not an anti-derivation.
\end{Th}

\begin{proof}
    Define the degree-one homogeneous function $f : C^2 \to C$ by
\begin{equation}\label{eq:seed_f}
f(z_1, z_2) = \begin{cases} \dfrac{z_1^2}{z_2}, & \text{if } z_2 \ne 0, \\[6pt] 0, & \text{if } z_2 = 0. \end{cases}
\end{equation}
Then $f(\lambda z_1, \lambda z_2) = \lambda f(z_1, z_2)$ for all $\lambda \in C$, and $f$ is globally defined on $C^2$ but not additive ($f(1,1) + f(-1,1) = 2 \ne 0 = f(0,2)$). Pick any fixed anti-derivation $\varphi_0 \in Der_{-1}(g)$ (for instance, $\varphi_0 = 0$) and define $\nabla : g \to g$ by
\begin{equation}\label{eq:nabla_def}
\nabla(x) = \varphi_0(x) + f(x_1, x_2) e_n \qquad \text{for } x = \sum_{i=1}^n x_i e_i \in g.
\end{equation}
Because $f$ is not additive, $\nabla$ is not additive and hence $\nabla \notin Der_{-1}(g)$.

To prove that $\nabla \in 2-LocDer(g)$, let $x = \sum\limits_{i=1}^n x_i e_i$ and $y = \sum\limits_{i=1}^n y_i e_i$ be arbitrary elements of $g$. By Lemma~\eqref{LemBoundary}, $\varphi_0 + \varphi_{a,b} \in Der_{-1}(g)$ for all $a, b \in C$. The condition $\nabla(x) = (\varphi_0 + \varphi_{a,b})(x)$ and $\nabla(y) = (\varphi_0 + \varphi_{a,b})(y)$ is equivalent to the $2 \times 2$ linear system
\begin{equation}\label{eq:2loc-sys}
\begin{cases}
x_1 a + x_2 b = f(x_1, x_2), \\
y_1 a + y_2 b = f(y_1, y_2).
\end{cases}
\end{equation}
\begin{itemize}
\setlength{\itemsep}{3pt}
\item \textbf{Case 1 ($x_1 y_2 - x_2 y_1 \ne 0$):} The coefficient matrix of~\eqref{eq:2loc-sys} is invertible over $C$, so~\eqref{eq:2loc-sys} has a unique solution $(a, b) \in C^2$.
\item \textbf{Case 2 ($x_1 y_2 - x_2 y_1 = 0$):} The vectors $(x_1, x_2)$ and $(y_1, y_2)$ are linearly dependent in $C^2$. If $(x_1, x_2) = (0,0)$, swap the roles of $x$ and $y$ (if both are $(0,0)$, take $a = b = 0$). Thus we may assume $(x_1, x_2) \ne (0,0)$ and $(y_1, y_2) = \lambda (x_1, x_2)$ for some $\lambda \in C$. By homogeneity of $f$, $f(y_1, y_2) = \lambda f(x_1, x_2)$, so the second equation of~\eqref{eq:2loc-sys} is $\lambda$ times the first. For the first equation $x_1 a + x_2 b = f(x_1, x_2)$:
\begin{enumerate}[\upshape(a)]
\item If $x_2 \ne 0$, set $a = 0$ and $b = \dfrac{f(x_1, x_2)}{x_2} = \dfrac{x_1^2}{x_2^2} \in C$.
\item If $x_2 = 0$, then $f(x_1, 0) = 0$ by~\eqref{eq:seed_f}, so setting $a = 0$ and $b = 0$ satisfies $x_1(0) + 0(0) = 0 = f(x_1, 0)$.
\end{enumerate}
\end{itemize}
In every case, a solution $(a, b) \in C^2$ exists without any division by $x_1^2 + x_2^2$. Hence $\nabla \in 2-LocDer_{-1}(g)$.
\end{proof}

\begin{Th}
Any $2$-local anti-derivation of the solvable Lie algebras $\mathfrak{s}_{n,1}^1(\alpha)$ ($\alpha \notin \{-(n - 1), -\frac{n - 2}{2}\}$, $n \ge 5$), $\mathfrak{s}_{n,1}^2$, $\mathfrak{s}_{n,1}^3$, $\mathfrak{s}_{n,1}^4(\alpha_3, \dots, \alpha_{n-1})$, $\mathfrak{s}_{n,2}$, and $\mathfrak{s}(\mathfrak{g})$ (for every totally graded filiform Lie algebra $\mathfrak{g}$ from Bernik's Table 1 and Table 2) is an anti-derivation.
\end{Th}

\begin{Proof}
We first prove the theorem for the algebra $\mathfrak{s}_{n,1}^1(-1)_{n \ge 5}$ (following the method of \cite[Theorem 2.1.4]{KhudoyberdiyevYusupov}), and then show how the same method applies to all remaining algebras.

First, we show that if $\nabla$ is a $2$-local anti-derivation of $\mathfrak{s}_{n,1}^1(-1)_{n \ge 5}$ such that $\nabla(h) = \nabla(e_1) = 0$, then $\nabla \equiv 0$. Consider the pair of elements $h$ and $x = x_1 h + \sum_{i=1}^n x_{i+1}e_i \in \mathfrak{s}_{n,1}^1(-1)_{n \ge 5}$. By definition, there exists an anti-derivation $\varphi_{h,x} \in \Der_{-1}(\mathfrak{s}_{n,1}^1(-1)_{n \ge 5})$ such that
\[
\nabla(h) = \varphi_{h,x}(h), \qquad \nabla(x) = \varphi_{h,x}(x).
\]
Hence, by Theorem \eqref{thm:antider_solv_m0}, from
\[
0 = \nabla(h) = \varphi_{h,x}(h) = \sum_{i=2}^{n-1} (i - 1)a_{i+1,h,x}e_i + b_{h,x}e_n,
\]
we have $a_{3,h,x} = a_{4,h,x} = \dots = a_{n,h,x} = b_{h,x} = 0$, which implies
\begin{equation}\label{eq:2loc_step1}
\nabla(x) = \varphi_{h,x}(x) = x_2 a_{2,h,x}e_2.
\end{equation}
Next, consider the pair of elements $e_1$ and $x = x_1 h + \sum_{i=1}^n x_{i+1}e_i$. There exists an anti-derivation $\varphi_{e_1,x} \in \Der_{-1}(\mathfrak{s}_{n,1}^1(-1)_{n \ge 5})$ such that
\[
\nabla(e_1) = \varphi_{e_1,x}(e_1), \qquad \nabla(x) = \varphi_{e_1,x}(x).
\]
From
\[
0 = \nabla(e_1) = \varphi_{e_1,x}(e_1) = \sum_{i=2}^n a_{i,e_1,x}e_i,
\]
we obtain $a_{i,e_1,x} = 0$ for all $2 \le i \le n$, which yields
\begin{equation}\label{eq:2loc_step2}
\nabla(x) = \varphi_{e_1,x}(x) = x_1 b_{e_1,x}e_n.
\end{equation}
Comparing equalities \eqref{eq:2loc_step1} and \eqref{eq:2loc_step2}, since $e_2$ and $e_n$ ($n \ge 5$) are linearly independent, we obtain $\nabla(x) = 0$ for every element $x \in \mathfrak{s}_{n,1}^1(-1)_{n \ge 5}$.

Now let $\widetilde{\nabla}$ be an arbitrary $2$-local anti-derivation of $\mathfrak{s}_{n,1}^1(-1)_{n \ge 5}$. Take an anti-derivation $\varphi_{h,e_1} \in \Der_{-1}(\mathfrak{s}_{n,1}^1(-1)_{n \ge 5})$ such that
\[
\widetilde{\nabla}(h) = \varphi_{h,e_1}(h) \quad \text{and} \quad \widetilde{\nabla}(e_1) = \varphi_{h,e_1}(e_1).
\]
Set $\nabla_1 = \widetilde{\nabla} - \varphi_{h,e_1}$. Then $\nabla_1$ is a $2$-local anti-derivation such that $\nabla_1(h) = \nabla_1(e_1) = 0$, which implies $\nabla_1 \equiv 0$. Thus $\widetilde{\nabla} = \varphi_{h,e_1}$ is an anti-derivation.

For the algebras $\mathfrak{s}(\mathfrak{g}) = \mathfrak{g} \rtimes \CC h$ across all ten rank-$1$ classes in Bernik's Table 1 and Table 2 (as well as $\mathfrak{s}(\mathfrak{m}_0(n)) = \mathfrak{s}_{n,1}^1(2)$, $\mathfrak{s}_{n,1}^2$, $\mathfrak{s}_{n,1}^3$, and $\mathfrak{s}_{n,1}^4(\alpha_3, \dots, \alpha_{n-1})$), the proof is even simpler: by Theorem \eqref{thm:antider_solv_bernik}, $\varphi(h) = \gamma_{n-2}a_{n-1}e_{n-2} + \gamma_{n-1}a_n e_{n-1} + b e_n$ with $\gamma_{n-2}, \gamma_{n-1} \ne 0$, so $0 = \nabla_1(h) = \varphi_{h,x}(h)$ immediately forces $a_{n-1,h,x} = a_{n,h,x} = b_{h,x} = 0$, whence $\varphi_{h,x} = 0$ and $\nabla_1(x) = 0$ for all $x \in \mathfrak{s}(\mathfrak{g})$. Finally, for $\mathfrak{s}_{n,2}$, taking $u = h_2$ with $\varphi(h_2) = b e_n$ similarly gives $0 = \nabla_1(h_2) = b_{h_2,x}e_n \implies b_{h_2,x} = 0 \implies \nabla_1(x) = 0$.
\end{Proof}

\end{document}